\documentclass[11pt,reqno]{amsart}
\usepackage[T1]{fontenc}
\usepackage{lmodern,amsmath,amssymb,amsthm,mathtools}
\usepackage[expansion=false]{microtype}
\usepackage[letterpaper,hmargin=1.14in,vmargin=1.13in]{geometry}
\usepackage{graphicx,xcolor}
\usepackage[hidelinks]{hyperref}
\usepackage{tikz}
\usetikzlibrary{arrows.meta}
\definecolor{rzink}{RGB}{27,44,58}
\definecolor{rzocean}{RGB}{0,92,137}
\definecolor{rzrust}{RGB}{165,66,18}
\definecolor{rzgray}{RGB}{102,113,124}
\tikzset{
  rzpicture/.style={font=\footnotesize,draw=rzink,text=rzink,
    line width=.55pt,line cap=round,line join=round,inner sep=1.6pt},
  rzextend/.style={draw=rzgray,dash pattern=on 2.4pt off 2.1pt,line width=.55pt},
  rzgraph/.style={draw=rzink,line width=.85pt},
  rzroot/.style={draw=rzocean,line width=1.12pt},
  rzheight/.style={draw=rzrust,line width=.7pt},
  rzmeasure/.style={draw=rzgray,line width=.45pt,
    {Stealth[length=3.1pt,width=3.2pt]}-{Stealth[length=3.1pt,width=3.2pt]}}
}

\newtheorem{theorem}{Theorem}[section]
\newtheorem{proposition}[theorem]{Proposition}
\newtheorem{lemma}[theorem]{Lemma}

\theoremstyle{remark}
\newtheorem{remark}[theorem]{Remark}
\numberwithin{equation}{section}

\newcommand{\R}{\mathbb R}
\newcommand{\one}{\mathbf 1}
\newcommand{\cP}{\mathcal P}
\newcommand{\cD}{\mathcal D}
\newcommand{\cB}{\mathcal B}
\newcommand{\av}[1]{\langle #1\rangle}
\newcommand{\dist}{\operatorname{dist}}
\newcommand{\ch}{\operatorname{ch}}
\newcommand{\supp}{\operatorname{supp}}
\newcommand{\ran}{\operatorname{ran}}
\newcommand{\proofstep}[1]{%
  \par\medskip\noindent\emph{#1}\par\nobreak\smallskip\noindent\ignorespaces}
\allowdisplaybreaks[2]
\allowdisplaybreaks

\newcommand{\Pn}{\mathcal P_n}

\title[Two-weight $T1$ theorem for the Riesz transform]
{Two-weight $T1$ theorem for the Riesz transform}
\author[J. Li]{Ji Li}
\address{School of Mathematical and Physical Sciences, Macquarie University, NSW 2109, Australia}
\email{ji.li@mq.edu.au}
\author[C.-Y. Shen]{Chun-Yen Shen}
\address{Department of Mathematics, National Taiwan University, Taipei 106, Taiwan}
\email{cyshen@math.ntu.edu.tw}
\author[A. Volberg]{Alexander Volberg}
\address{Department of Mathematics, Michigan State University, East Lansing, MI 48824, USA}
\email{volberg@msu.edu}
\author[B. D. Wick]{Brett D. Wick}
\address{Department of Mathematics, Washington University in St. Louis, St. Louis, MO 63130, USA}
\email{bwick@wustl.edu}
\date{}
\hypersetup{pdftitle={The two-weight T1 theorem for the Riesz transform},
 pdfauthor={Ji Li, Chun-Yen Shen, Alexander Volberg, and Brett D. Wick},
 pdfsubject={Two-weight inequalities for the classical vector Riesz transform}}

\begin{document}
\begin{abstract}
We resolve the longstanding two-weight $T1$ conjecture for the
classical Riesz transform in arbitrary dimension.
More precisely, we show that uniform two-weight $L^2$ boundedness
of the truncations is characterized by two local testing conditions
on indicators of cubes.
The result holds for arbitrary positive Radon measures, including
those with common point masses.
We use higher order cancellation to reduce the problem to testing
on polynomials, and obtain these tests by induction on the dimension
of semialgebraic sets arising from the zeros of the polynomials and
their first derivatives.
In dimension one, our argument gives another proof of the
two-weight theorem for the Hilbert transform without energy reversal.
\end{abstract}
\maketitle

\section{Introduction}

In this paper, we prove the two-weight $T1$ theorem for the
classical Riesz transforms on $\mathbb R^n$, $n\geq 1$.
More precisely, the two-weight norm inequality for the vector
of Riesz transforms is characterized by the two local testing
conditions on indicators of cubes, where the two measures
are arbitrary positive Radon measures.

\subsection{The testing conditions and the main theorem}

Let $\sigma,w$ be positive Radon measures on $\R^n$, and fix
a smooth nondecreasing function $\chi$ on $[0,\infty)$ such that
$\chi=0$ on $[0,1]$ and $\chi=1$ on $[2,\infty)$.
With $K(z)=z/|z|^{n+1}$, for $\tau=(a,b)$, $0<a<b<\infty$,
we let
$$
 K_\tau(z)=\chi(|z|/a)\chi(b/|z|)K(z)\quad(z\ne0),\qquad
 T_\sigma^\tau f(x)=\int_{\R^n}K_\tau(x-y)f(y)\,d\sigma(y).
$$
We denote by $c_Q$ and
$\ell(Q)$ the center and side length of $Q$, respectively, and
by $\lambda Q$ the cube concentric with $Q$ having side length
$\lambda\ell(Q)$. Let
$$
 \mathfrak N=\sup_\tau\|T_\sigma^\tau\|_{L^2(\sigma)\to L^2(w)},
 \quad
 T_0=\sup_{\tau,Q}
 \frac{\|\one_Q T_\sigma^\tau\one_Q\|_{2,w}}{\sqrt{\sigma(Q)}},
 \quad
 T_0^*=\sup_{\tau,Q}
 \frac{\|\one_Q T_w^\tau\one_Q\|_{2,\sigma}}{\sqrt{w(Q)}},
$$
where we omit the cubes for which the denominators are zero.
We also define the two one-tailed Muckenhoupt constants with
holes by
$$
 A=\sup_Q w(Q)\int_{Q^c}
 \frac{d\sigma(y)}{(\ell(Q)+|y-c_Q|)^{2n}},
 \qquad
 A^*=\sup_Q \sigma(Q)\int_{Q^c}
 \frac{dw(x)}{(\ell(Q)+|x-c_Q|)^{2n}}.
$$

Our main result is the following.

\begin{theorem}\label{thm:main}
For every $n\ge1$ and every pair of positive Radon measures
$\sigma,w$ on $\R^n$, possibly with common point masses,
$\mathfrak N<\infty$ if and only if $T_0+T_0^*<\infty$. Moreover,
\begin{equation}\label{eq:main}
 \mathfrak N\sim T_0+T_0^*
 \sim T_0+T_0^*+\sqrt A+\sqrt{A^*}.
\end{equation}
The constants depend only on $n$ and $\chi$.
\end{theorem}

Note that, even if the two measures have common point masses,
the two one-tailed Muckenhoupt conditions with holes are
consequences of the two local testing conditions, a fact that
we prove directly in Lemma~\ref{tails}. As we show at the end of
Section~\ref{conclusion}, Theorem~\ref{thm:main} holds as well
if we use sharp truncations.

\medskip

\subsection{The two-weight problem.}

The celebrated theorem of Hunt, Muckenhoupt and Wheeden
\cite{HMW} characterizes the boundedness of the Hilbert
transform on $L^p(v)$, $1<p<\infty$, by the Muckenhoupt
condition $v\in A_p$. The analogous Muckenhoupt condition in
the two-weight setting, however, is no longer sufficient
for the boundedness of the Hilbert transform, as was shown
by Muckenhoupt and Wheeden \cite{MW}. The two-weight
characterizations in terms of testing conditions on
indicators of cubes were first established by Sawyer
\cite{SawyerMax,SawyerFrac} for the Hardy--Littlewood maximal
operator and for fractional and Poisson integrals.

In the setting of singular integrals, the $T1$ theorem of
David and Journ\'e \cite{DJ} suggests the question of whether
appropriate testing conditions suffice to characterize the
two-weight norm inequality. Nazarov, Treil and Volberg
\cite{NTVHaar} obtained such a characterization for Haar
multipliers. Many of the techniques used in the subsequent
study of two-weight estimates for singular integrals,
including random dyadic grids, good and bad intervals, and
corona decompositions, were developed in their work on the
nonhomogeneous $Tb$ theorem \cite{NTVTb} and the two-weight
Hilbert transform \cite{NTV}. In the latter paper they
proved the two-weight theorem for the Hilbert transform
under the side assumption that their pivotal condition
holds. We refer the reader to Conjecture~1.17 and
Remark~1.18 in the preprint \cite{LSUdoubling} of Lacey,
Sawyer and Uriarte-Tuero for the rather general question
of characterizing the two-weight norm inequalities in terms
of Muckenhoupt and testing conditions, where particular
attention was drawn to the Hilbert, Beurling and Riesz
transforms. Theorem~\ref{thm:main} answers this question
for the vector of classical Riesz transforms in the
$L^2$ setting, without any doubling assumption on the
measures or restriction on their supports.

For the Hilbert transform, Lacey, Sawyer and Uriarte-Tuero
\cite{LSUenergy} introduced the energy condition and
established a two-weight theorem under an energy hypothesis.
The conjecture of Nazarov, Treil and Volberg was subsequently
proved by Lacey, Sawyer, Shen and Uriarte-Tuero \cite{LSSU}
and Lacey \cite{Lacey}, in the case where the two measures
have no common point masses. This last restriction on the
measures was removed by Hyt\"onen \cite{Hyt}, who used the
two local testing conditions and the two one-tailed
Muckenhoupt conditions with holes. More recently, Sawyer
\cite{SawyerReprise} gave another proof of the two-weight
theorem, and in joint work with Wick reported there,
showed that the two local testing conditions alone
characterize the boundedness of the Hilbert transform.

\subsection{Earlier results and the difficulty in higher dimensions}
\label{earlier}

In higher dimensions, Lacey and Wick \cite[Theorem~1.4]{LW}
established a two-weight theorem in terms of testing and
Muckenhoupt conditions for measures of uniformly full
dimension and for a range of orders which includes the
classical Riesz transform. In the case of the classical
Riesz transform ($d=n$ in their notation), their
Theorem~3.6 permits common point masses and uses the two
Muckenhoupt conditions with holes, under the assumption
that the energy conditions hold in both directions.
See also the work of Sawyer, Shen and Uriarte-Tuero
\cite{SSUenergy} on fractional singular integrals.
There are also $T1$ theorems for the Riesz transforms
when one of the measures is supported on a regular
$C^{1,\delta}$ curve, due to Sawyer, Shen and Uriarte-Tuero
\cite{SSUcurve}, and more recently on a compact
$C^{1,\mathrm{Dini}}$ curve, due to Li, Shen, Sawyer
and Wick \cite{LSSW}.

Sawyer \cite{SawyerDoubling} proved a $T1$ theorem for
comparable doubling weights. For pairs of doubling
measures, it was shown by Alexis, Sawyer and Uriarte-Tuero
in the corrected version of \cite{ASU} that for smooth
Calder\'on--Zygmund operators the weak type $(2,2)$
inequality together with the dual testing condition
implies the strong type $(2,2)$ inequality. In the same
setting of doubling measures, Sawyer and Wick \cite{SWLp}
characterized the two-weight $L^p$ inequality,
$1<p<\infty$, for the vector of Riesz transforms by
quadratic testing conditions. The quadratic weak
boundedness property in the local formulation was
removed by Alexis, Luna-Garcia, Sawyer and Uriarte-Tuero
\cite{ALSU}. They also showed that when $p\ne2$, the
scalar $A_p$ condition and scalar testing conditions need
not imply the norm inequality for a single Riesz
transform.

One of the main ingredients in the proof of the
two-weight theorem for the Hilbert transform is the
reversal of energy, which follows from the simple
identity
$$
 \frac1{y-x}-\frac1{y-x'}
 =\frac{x-x'}{(y-x)(y-x')}.
$$
Indeed, the denominator on the right hand side is
positive for all $x,x'\in I$ and $y\notin I$. Thus, if
$\mu$ is a finite positive measure supported outside
$2I$, we have for $x,x'\in I$,
$$
 |\mathcal H\mu(x)-\mathcal H\mu(x')|
 \sim |x-x'|
 \int_{(2I)^c}\frac{d\mu(y)}{(\ell(I)+|y-c_I|)^2}.
$$
It is the lower estimate here that allows one to control
the Poisson integral in terms of the oscillation of the
Hilbert transform, see \cite[Lemma~4.1]{LSSU}.

The situation in higher dimensions is quite different.
To see this, recall that for $n\ge2$,
$$
 DK(z)=|z|^{-n-1}
 \left(\operatorname{Id}-(n+1)\frac{zz^T}{|z|^2}\right),
 \qquad DK(e_1)e_1=-ne_1,\quad DK(e_2)e_1=e_1.
$$
If we take $\mu=\delta_{e_1}+n\delta_{e_2}$, then
$$
 \left.\frac{d}{ds}\int K(se_1-y)\,d\mu(y)\right|_{s=0}=0,
 \qquad \int |y|^{-n-1}\,d\mu(y)=n+1.
$$
Thus, even for a measure consisting of two positive
point masses, there may be cancellation of the first
variation of the vector of Riesz transforms in a given
direction. We refer to \cite{SSUrev} for the failure
of energy reversal for fractional Riesz transforms.

There is, in fact, a more serious difficulty than the
failure of energy reversal. Sawyer, Shen and Uriarte-Tuero
\cite[Theorem~3]{SSUcounter} showed that in every dimension
$n\ge2$ there are pairs of measures for which the norms of
the vector of Riesz transforms are uniformly bounded
while the backward deep energy constants are unbounded.
In particular, the energy conditions used in the earlier
$T1$ theorems cannot be deduced from the Muckenhoupt and
testing conditions in general. Thus we need a different
way of estimating the interactions between cubes of very
different sizes. In this paper we use higher order
cancellation in order to make direct use of the two
one-tailed Muckenhoupt conditions.

\subsection{Higher order cancellation and polynomial testing}

To explain our choice of cancellation conditions, let $J$
be a cube, let $R=\dist(y,J)>0$, and suppose that
$b\in L^1(w)$ is supported on $J$ with
$$
 \int_J x^\beta b(x)\,dw(x)=0,\qquad |\beta|\le k.
$$
Then Taylor's formula gives
$$
 \left|\int_J K_\tau(x-y)b(x)\,dw(x)\right|
 \lesssim \frac{\ell(J)^{k+1}}{R^{n+k+1}}\|b\|_{1,w}.
$$
If we use only cancellation against constants, we have
$k=0$ and the power of $R$ in the denominator is $n+1$,
which is smaller than $2n$ for $n\ge2$. It is for this
reason that we use differences of orthogonal projections
onto spaces of polynomials of degree at most $n$, rather
than the usual differences of averages. With $k=n$ the
power of $R$ is $2n+1$, which is sufficient for us to
use the two one-tailed Muckenhoupt conditions, even with
the loss of separation coming from the goodness condition.

Note that on the line our cancellation conditions become
$$
 \int_J b(x)\,dw(x)=\int_J xb(x)\,dw(x)=0.
$$
In particular, the linear term in the Taylor expansion
of the Hilbert transform kernel, which is responsible
for the energy estimates in the earlier proofs, does
not appear in our estimates. We do, however, need to
test on affine functions. In dimension one we will use
the fact that a nonconstant affine function has only
one zero, whereas in higher dimensions we need to
consider the geometry of the zero sets of polynomials
of degree at most $n$.

With the choice of projections made above, we need to
show that
\begin{equation}\label{eq:polytest}
 \|T_\sigma^\tau(p\one_Q)\|_{2,w}
 \le C(T_0+T_0^*+\sqrt A+\sqrt{A^*})
 \|p\one_Q\|_{2,\sigma}
\end{equation}
for every real polynomial $p$ of total degree at most
$n$, as well as the dual estimate in which $\sigma$ and
$w$ are interchanged. Here and in what follows we denote
the space of such polynomials by $\Pn$. Note that the
norm on the left hand side of \eqref{eq:polytest} is
taken over all of $\R^n$, and that the constant $C$ is
to be independent of the polynomial $p$, the cube $Q$
and the truncation parameters $\tau$. Weighted Alpert
wavelets for locally finite measures were constructed
by Rahm, Sawyer and Wick in \cite{RSW}. In connection
with \eqref{eq:polytest}, see also their conjecture
in dimension one in \cite[Section~4]{RSW}, where the
local polynomial testing conditions are formulated
with the same normalization and are used in conjunction
with higher order energy conditions.

We emphasize the use of the norm
$\|p\one_Q\|_{2,\sigma}$ on the right hand side of
\eqref{eq:polytest}. Indeed, Sawyer
\cite[Theorem~3]{SawyerPoly} obtained estimates for
the full tests on rescaled monomials in terms of
the full indicator testing constants and a small
multiple of the norm of the operator. However, if
we let
$$
 m_{\beta,Q}(x)=\left(\frac{x-c_Q}{\ell(Q)}\right)^\beta,
 \qquad |\beta|\le n,
$$
and suppose that
$\|T_\sigma^\tau(m_{\beta,Q}\one_Q)\|_{2,w}
\le M\sqrt{\sigma(Q)}$ for all $|\beta|\le n$,
then for a polynomial $p=\sum_\beta c_\beta m_{\beta,Q}$
what we obtain from the triangle inequality is
$$
 \|T_\sigma^\tau(p\one_Q)\|_{2,w}
 \le M\sqrt{\sigma(Q)}\sum_\beta|c_\beta|.
$$
In general, the expression on the right hand side cannot
be bounded by a constant times $\|p\one_Q\|_{2,\sigma}$.
For example, take $Q=[-1,1]^n$,
$p(x)=x_1=2m_{e_1,Q}(x)$ and
$\sigma_\delta=\delta_0+\delta_{\delta e_1}$ with
$0<\delta<1$. We have
$$
 \sqrt{\sigma_\delta(Q)}\sum_\beta|c_\beta|=2\sqrt2,
 \qquad
 \sqrt{\sigma_\delta(Q)}\sup_Q|p|=\sqrt2,
 \qquad
 \|p\one_Q\|_{2,\sigma_\delta}=\delta.
$$
Thus, when a large portion of the measure $\sigma$ is
concentrated near the zero set of $p$, either of the
first two quantities can be much larger than the third.

In proving \eqref{eq:polytest} we consider both the zero
set of $p$ and the zero sets of its nonzero first partial
derivatives. Away from these sets we can choose cubes
on which the supremum and infimum of $|p|$ are
comparable, and on such cubes we will use the testing
conditions on indicators. For the remaining pairs
$(x,y)$ we prove a norm inequality for an operator whose
truncation depends on the distance to a closed
semialgebraic set $S$. One of the observations used
in this part of the proof is that after passing to
a smooth graph of dimension $d$, the polynomials on
which we need to test depend only on the $d$ horizontal
coordinates. The intersection of the graph with the
zero set of any nonzero polynomial in these variables
is of dimension at most $d-1$, and this is what enables
us to carry out an induction on the dimension of $S$.
We point out that throughout the induction both the
operator and the two measures are still on $\R^n$.
This part of our proof is related to Guth's induction
on the dimension of algebraic varieties in his work
on polynomial partitioning for the Fourier restriction
problem \cite{Guth}. In our setting, however, the
polynomials arise from the orthogonal projections on
cubes, and it is in the vicinity of their zero sets
that we make use of the estimates in lower dimensions.

\medskip

\noindent\emph{Organization of the proof.}
In Section~\ref{prelim} we show that the two one-tailed
Muckenhoupt conditions follow from the two local
testing conditions and give some preliminary estimates
that will be used throughout the paper.
In Section~\ref{ordered} we deal with the sum over the
larger cubes using the usual averages. Here we choose
certain generations in the dyadic tree by comparing
the measure of a cube with a weighted sum of the
measures of its ancestors. We then pass from averages
to polynomial projections in Section~\ref{matsec},
using a form of the matrix Carleson embedding theorem
of Culiuc and Treil \cite{CT} which allows for singular
moment matrices whose ranks may vary from cube to
cube. This, together with the estimates in
Section~\ref{absorb}, reduces the proof of our
$T1$ theorem to the polynomial testing conditions.

The estimates on smooth graphs needed in the induction
on dimension are proved in Sections~\ref{induction}--\ref{model}.
An important ingredient in these estimates is the use of
the normal component of the Riesz transform to obtain
bounds for a certain positive kernel. In
Section~\ref{patch} using the results on semialgebraic
sets in \cite{BCR,DM}, we show how the estimates on smooth
graphs can be used to obtain the corresponding estimates
on semialgebraic sets of the same dimension. The proof of
\eqref{eq:polytest}, and hence that of
Theorem~\ref{thm:main}, is given in Section~\ref{conclusion}.
In Section~\ref{sec:further} we discuss the case of
fractional Riesz transforms with $0<\alpha<n$ and give
some applications.

\section{Outline of the proof and preliminary estimates}
\label{prelim}

Throughout the paper all kernels are taken to be zero on
the diagonal and, without loss of generality, we work with
real-valued functions. We use $C$ to denote a constant,
not necessarily the same at each occurrence, which depends
only on $n$ and $\chi$ unless otherwise indicated. We write
$X\lesssim Y$ if $X\le CY$, and $X\sim Y$ if
$X\lesssim Y$ and $Y\lesssim X$. Also recall that
$$
 \mathcal A_2=\sqrt A+\sqrt{A^*},
 \qquad
 \mathcal T=T_0+T_0^*.
$$

\subsection{Outline of the proof}

We first give some details concerning the choice of the
degree of the polynomials in \eqref{eq:polytest}, and then
explain how we obtain the polynomial testing conditions
with constants independent of the polynomials.

\proofstep{The degree of cancellation.}

Let $J\subset Q$ be two cubes with $\ell(Q)=s$ and
$\ell(J)=2^{-h}s$, where $h$ is a large fixed integer,
and let $P$ be a strict dyadic ancestor of $Q$ with
$\ell(P)=L$. As we will see in \eqref{eq:critical},
the estimate needed for the sum over the ancestors of
$Q$ is one with the factor $s^n/L^{2n}$. If we use
cancellation only against constants on $J$, then even
for $y$ at distance comparable to $L$ from $J$, what
we get from the first derivative of the kernel is
$$
 \frac{\ell(J)}{L^{n+1}}
 =2^{-h}\left(\frac Ls\right)^{n-1}\frac{s^n}{L^{2n}}.
$$
The difficulty here is the factor $(L/s)^{n-1}$ when
$n\ge2$.

On the other hand, suppose that $J$ satisfies the
goodness condition \eqref{eq:good} and that $y$ is
outside the child of $P$ containing $Q$. Taking
$\gamma=1/(2n+1)$, we have
$$
 R=\dist(y,J)\ge 2^{-h/2}s^\gamma(L/2)^{1-\gamma},
 \qquad
 \frac{\ell(J)^{n+1}}{R^{2n+1}}
 \le 2^{2n-h/2}\frac{s^n}{L^{2n}}.
$$
Thus, using cancellation against all polynomials of
degree at most $n$ on $J$, we obtain the desired
estimate from Taylor's formula. Note that the choice
of $\gamma$ is made so that
$(1-\gamma)(2n+1)=2n$.

It is worth pointing out why we use cancellation
against affine functions even in dimension one.
Indeed, the estimate coming from the first derivative
of the Hilbert transform kernel would suffice if the
distance from $y$ to $J$ were comparable to $L$.
However, all that we have from \eqref{eq:good} is
$R\ge R_0$, where
$$
 R_0=2^{-h/2}s^{1/3}(L/2)^{2/3}.
$$
Now
$$
 \frac{\ell(J)}{R_0^2}
 =2^{4/3}\left(\frac{L}{s}\right)^{2/3}\frac{s}{L^2},
 \qquad
 \frac{\ell(J)^2}{R_0^3}
 =4\cdot 2^{-h/2}\frac{s}{L^2}.
$$
Thus the second derivative gives the factor $s/L^2$
that we need, whereas in the estimate using the first
derivative we again lose a power of $L/s$. This is why
we impose cancellation against both $1$ and $x$ on
the line.

Another point in the proof is how we sum the estimates
over the dyadic tree. For a dyadic cube $P$ contained
in a top cube $O$ with $\sigma(O)>0$, let
$$
 m_P=\sum_{P\subseteq I\subseteq O}
 \left(\frac{\ell(P)}{\ell(I)}\right)^{2n}\sigma(I),
$$
where the sum is over $P$ and its dyadic ancestors
contained in $O$. When the difference between the
generations of the cubes under consideration is $k$,
both sums of squares in \eqref{eq:out} and
\eqref{eq:in} have the factor $2^{-2nk}$. The remaining
factors in these two estimates are quite different:
one is $\sigma(P)^2/m_P$, coming from the contribution
of $P$ itself, and the other is $m_P$, coming from
the contribution of its strict ancestors.

For those cubes $P$ satisfying
$m_P\le 2^{2n}\sigma(P)$, we use the latter estimate,
since in this case $m_P\lesssim\sigma(P)$. For the
cubes between successive generations of such cubes,
we use the former estimate together with the Carleson
estimate \eqref{eq:bad}. This Carleson estimate has
to be applied separately on each of the resulting
subtrees, as can be seen from the example at the end
of Section~\ref{ordered}.

\proofstep{The dependence on the polynomial.}

For a nonzero polynomial $p\in\Pn$, we consider the set
$$
 V(p)=\{p=0\}\cup
 \bigcup_{i:\,\partial_i p\not\equiv0}\{\partial_i p=0\}.
$$
To see why we include the zero sets of the nonzero
first partial derivatives of $p$ here, consider for
$n\ge2$ the polynomial $p(x)=x_1^2+\delta^2$ with
$\delta>0$. Although this polynomial has no real
zeros, on the cube $Q=[-1,1]^n$ we have
$$
 \frac{\sup_Q|p|}{\inf_Q|p|}=1+\delta^{-2},
$$
which can be arbitrarily large. Thus, for the purpose
of comparing the values of $|p|$ on a cube, it is not
enough to consider the zero set of $p$ alone.

Let $S$ be the union of $V(p)$ and the hyperplanes
containing the faces of $Q$. We will consider the
Riesz transform with an additional truncation of
the form
$$
 \chi\left(\frac{|x-y|}{\theta\,\dist(x,S)}\right),
$$
where $\theta>0$ is to be chosen sufficiently small.
Here the truncation factor is taken to be one if
$x\in S$ and $x\ne y$.

Consider first the part of the operator corresponding
to $|x-y|<2\theta\,\dist(x,S)$. Since $S$ contains
the hyperplanes through the faces of $Q$, for $y\in Q$
we can choose a cube $A\subset Q$ containing both
$x$ and $y$ such that an appropriate dilate of $A$
does not meet $V(p)$. In particular, on this dilate
the polynomial $p$ and each of its first partial
derivatives are of constant sign. As we show in
\eqref{eq:flatq} in the proof of Lemma~\ref{signed},
under these conditions we have
$$
 \sup_A|p|+\ell(A)\sup_A|\nabla p|
 \le C_n\inf_A|p|.
$$
We now write $p(y)=p(x)+(p(y)-p(x))$ and use the
testing condition on $\one_A$ to deal with the
first term, observing that
$$
 \sup_A|p|\sqrt{\sigma(A)}
 \le C_n\|p\one_A\|_{2,\sigma}.
$$
The estimate of the second term follows from the
estimate for $\sup_A|\nabla p|$ above, since the
additional factor $|x-y|/\ell(A)$ allows us to sum
over the annuli.

For the operator with the additional truncation we
will in fact prove the two-weight norm inequality for
general functions, by induction on the dimension of
$S$. Here it is important that the constant in the
norm inequality be uniform as $S$ varies in a given
semialgebraic family. The case where $S$ is of
dimension zero, and hence is a finite set, follows
from Lemma~\ref{rad}.

To explain the main idea of the induction, suppose
that we are dealing with a smooth graph of dimension
$d$, $1\le d<n$, given by $\Phi(u)=(u,\varphi(u))$.
For $x=(u_x,v_x)$ and $y=(u_y,v_y)$ we compare the
Riesz transform kernel with the kernel obtained by
replacing $x-y$ by $\Phi(u_x)-\Phi(u_y)$, with
additional truncations depending on the heights of
$x$ and $y$ above the graph. For the estimate of the
difference of these two kernels we make use of the
normal component of the Riesz transform. Note that
in the proof of \eqref{eq:sourceheight} we encounter
a sum over the dyadic subcubes of a $d$-dimensional
cube which gives rise to the series
$$
 \sum_{j\ge0}2^{(d-n)j}.
$$
It is here that we use the fact that $d<n$.

The reason for introducing the kernel on the graph
can be seen by considering a cube $J$ close to the
graph and a point $y$ far from $J$, as in
Figure~\ref{fig:graphkernel}(b). In this case the new
kernel depends on $x\in J$ only through its horizontal
coordinate $u_x$, and consequently it suffices to
impose cancellation against polynomials in the $d$
horizontal variables. We are thus led to testing on
polynomials $q(u)$ in $d$ variables. For any nonzero
such polynomial $q$, the set $\Phi(V(q))$ is of
dimension at most $d-1$. Moreover, we can choose the
axes of the testing cube in such a way that the
intersection of each of its face hyperplanes with
the graph is also of dimension at most $d-1$. Taking
$S$ to be the union of these sets on the graph, we
can now use the induction hypothesis.

Note that although we have changed the axes of the testing
cube, the small cubes $A$ on which we use the indicator
tests can all be taken with the original axes. Thus we
use only the two testing conditions in
Theorem~\ref{thm:main}.

\subsection{The two one-tailed conditions}

For a cube $Q$ let
$$
 M(Q):=\iint_{Q\times Q}
 \one_{\{x\ne y\}}\,dw(x)d\sigma(y),
$$
i.e.,
$$
 M(Q)=w(Q)\sigma(Q)
 -\sum_{z\in Q}w(\{z\})\sigma(\{z\}).
$$
Recall that in the definitions of $A$ and $A^*$ the
integrals are taken over $Q^c$. The need for such a
restriction in the case of measures with common point
masses can be seen by taking $\sigma=w=\delta_z$.
In this case both testing constants are zero, but
$\sigma(Q)w(Q)/\ell(Q)^{2n}$ tends to infinity as
$Q$ shrinks to $z$.

\begin{lemma}\label{tails}
We have $\mathcal A_2\le C\mathcal T$ and, for every cube $Q$,
\begin{equation}\label{eq:off}
 M(Q)\leq C\mathcal A_2^{\,2}\ell(Q)^{2n}.
\end{equation}
\end{lemma}

\begin{proof}
We first show that \eqref{eq:off} is a consequence of
the two one-tailed conditions alone, as we will also
use this fact for the scalar kernels considered in
Section~\ref{ordered}.

Suppose $w(Q)>0$, and for each $1\le i\le n$ take a
median $m$ of $x_i$ with respect to the measure
$w|_Q$. We translate $Q$ in the direction of the
$i$th coordinate axis to obtain two closed cubes
$Q^-$ and $Q^+$, whose projections onto this axis
have right and left endpoints at $m$, respectively.
In particular,
$$
 w(Q^-),w(Q^+)\ge\frac12w(Q).
$$
Let $F=Q\cap\{x_i=m\}$. Applying the one-tailed
condition $A$ to $Q^-$ and $Q^+$, and restricting
the integrals to $Q\setminus Q^-$ and
$Q\setminus Q^+$, respectively, we obtain
$$
 w(Q)\sigma(Q\setminus F)\le C_n A\ell(Q)^{2n},
$$
since the denominators in the integrals are at most
$C_n\ell(Q)^{2n}$ on $Q$. On the other hand, since
$F$ is contained in both $Q^-$ and $Q^+$, the dual
one-tailed condition gives
$$
 \sigma(F)w(Q\setminus F)\le C_n A^*\ell(Q)^{2n}.
$$
Adding these two estimates we obtain
$$
 \iint_{Q\times Q}\one_{\{x_i\ne y_i\}}\,
 dw(x)d\sigma(y)
 \le C_n(A+A^*)\ell(Q)^{2n}.
$$
Now \eqref{eq:off} follows on summing over $i$.

\proofstep{Step 1. Estimate of the mass off the diagonal.}

We assume that $\mathcal T<\infty$ and first show
that $M(Q)\lesssim\mathcal T^2\ell(Q)^{2n}$.
Fix a cube $Q$ and let $M=M(Q)$ and $s=\ell(Q)$.
Without loss of generality we may assume that
$\sigma(Q)w(Q)>0$. Taking $c$ to be the center of
mass of $\sigma|_Q$, we have
\begin{align*}
 &\sigma(Q)\int_Q |x-c|^2\,dw(x)
  +w(Q)\int_Q |y-c|^2\,d\sigma(y)=\iint_{Q^2}|x-y|^2\,dw(x)\,d\sigma(y)
 \le ns^2 M,
\end{align*}
where in the equality we have used the fact that
$\int_Q(y-c)d\sigma(y)=0$.

By the oddness of the kernel and the two testing
conditions we have
\begin{align*}
 0&\le\iint_{Q^2}(x-y)\cdot K_\tau(x-y)
       dw(x)d\sigma(y)\\
 &=\int_Q(x-c)\cdot T_\sigma^\tau\one_Q(x)dw(x)
   +\int_Q(y-c)\cdot T_w^\tau\one_Q(y)d\sigma(y)\\
 &\le T_0\sqrt{\sigma(Q)}
          \|\one_Q(x-c)\|_{2,w}
   +T_0^*\sqrt{w(Q)}
          \|\one_Q(y-c)\|_{2,\sigma}\\
 &\le\sqrt n\,\mathcal T s\sqrt M,
\end{align*}
where the last inequality follows from the preceding
estimate. Letting $a\downarrow0$ and $b\uparrow\infty$,
and recalling that $K_\tau(0)=0$, we obtain from
Fatou's lemma that
$$
 (\sqrt n\,s)^{1-n}M
 \le\iint_{\substack{(x,y)\in Q^2\\x\ne y}}
 |x-y|^{1-n}\,dw(x)d\sigma(y)
 \le\sqrt n\,\mathcal T s\sqrt M.
$$
Hence $M\le C_n\mathcal T^2s^{2n}$.

\proofstep{Step 2. The estimate outside a cube.}

Fix a cube $Q$ with $\sigma(Q)>0$, and consider
the cubes $P_i=2^iQ$ for $0\le i\le N$.
We group these cubes according to their
$\sigma$-measures as follows. Starting with $i=0$,
let $j$ be the largest integer in $[i,N]$ such that
$$
 \sigma(P_j)\le(1+\delta)\sigma(P_i),
$$
where $\delta>0$ will be chosen sufficiently small
depending only on $n$. If $j<N$, we repeat the
construction starting with $j+1$.

For each such collection of cubes we write $P=P_i$
and $B=P_j$, and claim that
$$
 \int_{P_{\min(j+1,N)}\setminus P}
 |x-c_Q|^{-2n}\,dw(x)
 \le C\mathcal T^2/\sigma(P).
$$
The point of choosing $B$ as above is that we can
use the testing condition on $B$ while keeping the
contribution of the measure on $B\setminus P$
small compared to that on $P$.

Let $W_k=P_{k+1}\setminus P_k$ for
$i\le k\le\min(j,N-1)$, and put $r=\ell(P_k)$.
Thus for $x\in W_k$,
$$
 r/2<|x-c_Q|_\infty\le r.
$$
Consider first the indices $k<i+2$ or $k\ge j-1$.
There are at most four such indices, and since
$P\cap W_k=\varnothing$, we have by Step~1,
$$
 \sigma(P)\int_{W_k}|x-c_Q|^{-2n}\,dw(x)
 \le (2/r)^{2n}\sigma(P)w(W_k)
 \le (2/r)^{2n}M(P_{k+1})
 \le C\mathcal T^2.
$$
We may therefore assume in what follows that
$i+2\le k\le j-2$.

For each such $k$, we cover $W_k$ by the closed
cubes $J$ of a grid of side length $r/128$ which
intersect $W_k$. Note that for $z\in3J$ we have
$$
 r/2-2r/128<|z-c_Q|_\infty\le r+2r/128.
$$
Since $\ell(P)\le r/4$ and $\ell(B)\ge4r$, it follows
that $3J\subset B\setminus P$. Moreover, for fixed
$k$ the cubes $3J$ have bounded overlap, and for
fixed $z$ there are at most a bounded number of
dyadic lengths $r$ with $r\sim|z-c_Q|_\infty$.
Consequently,
$$
 \sum_{k,J}\one_{3J}\le C_n\one_{B\setminus P}.
$$

In the estimates below we use the same truncation
for all the cubes $J$ in the collection. Indeed,
if $x\in J\cap W_k$ and $y\in B\setminus3J$,
then
$$
 r/128\le|x-y|\le\sqrt n\,\ell(B).
$$
Thus taking
$$
 \tau=(\ell(P)/1024,4\sqrt n\,\ell(B)),
$$
we have $K_\tau(x-y)=K(x-y)$ for all such
pairs $(x,y)$.

For $x\in J\cap W_k$, choose $l$ such that
$|x_l-(c_Q)_l|>r/2$, and let
$e=\operatorname{sgn}(x_l-(c_Q)_l)e_l$.
Then for $y\in P$,
$$
 e\cdot(x-y)\ge3r/8,\qquad |x-y|\le2\sqrt n\,r,
$$
and hence
$$
 e\cdot T_\sigma^\tau\one_P(x)
 \ge c_n\sigma(P)r^{-n}
$$
for some positive constant $c_n$. On the other hand,
using the size estimate for the kernel and the
choice of $B$, we have
$$
 \big|T_\sigma^\tau(\one_B-\one_{3J}-\one_P)(x)\big|
 \le C_n r^{-n}\sigma(B\setminus P)
 \le C_n\delta\sigma(P)r^{-n}.
$$
We now choose $\delta>0$ small enough that
$C_n\delta\le c_n/2$. We thus get
$$
 |T_\sigma^\tau(\one_B-\one_{3J})(x)|
 \ge (c_n/2)\sigma(P)r^{-n},
 \qquad x\in J\cap W_k.
$$

For each $k$ we write $W_k$ as a disjoint union
of Borel sets $E_{k,J}\subset J\cap W_k$, taking
care of the common boundaries of the cubes $J$.
Squaring the above inequality and integrating over
$E_{k,J}$, we obtain on summing in $k$ and $J$,
\begin{align*}
 \sigma(P)^2\sum_{k,J}
 \int_{E_{k,J}}|x-c_Q|^{-2n}\,dw(x)
 &\le C\sum_{k,J}\int_{E_{k,J}}
 |T_\sigma^\tau(\one_B-\one_{3J})|^2\,dw\\
 &\le C\int_B|T_\sigma^\tau\one_B|^2\,dw
 +C\sum_{k,J}\int_{3J}
 |T_\sigma^\tau\one_{3J}|^2\,dw\\
 &\le C\mathcal T^2
 \left(\sigma(B)+\sum_{k,J}\sigma(3J)\right)\\
 &\le C\mathcal T^2\sigma(B)\\
& \le C\mathcal T^2\sigma(P).
\end{align*}
Here in the second inequality we used the
disjointness of the sets $E_{k,J}$, and in the
last two inequalities with $\sigma(B)$ on the right
 we used the testing condition
and the bounded overlap of the cubes $3J$.
For the last inequality we used
$\sigma(B)\le(1+\delta)\sigma(P)$. This
proves the claim.

Now let $0=i_0<i_1<\cdots<i_m$ denote the first
indices of the collections of cubes chosen above.
By construction,
$$
 \sigma(P_{i_{\nu+1}})>
 (1+\delta)\sigma(P_{i_\nu}),\qquad 0\le\nu<m.
$$
Applying the claim to each collection and using
this last inequality we get
\begin{align*}
 \sigma(Q)\int_{P_N\setminus Q}|x-c_Q|^{-2n}\,dw(x)
 &\le C\mathcal T^2
 \sum_{\nu=0}^m\frac{\sigma(Q)}{\sigma(P_{i_\nu})}
 \le C\mathcal T^2\sum_{\nu\ge0}(1+\delta)^{-\nu}
 \le C\mathcal T^2.
\end{align*}
Since the constant is independent of $N$ and $Q$,
letting $N\to\infty$ gives $A^*\le C\mathcal T^2$.
Interchanging the roles of $\sigma$ and $w$, we
obtain $A\le C\mathcal T^2$ as well.
\end{proof}

We will use several consequences of Lemma~\ref{tails}.
First, given a positive Radon measure $\mu$, we
write
$$
 \mu^\circ(Q)=\mu(Q)-\sup_{z\in Q}\mu(\{z\}).
$$
It follows immediately from the definition of $M(Q)$
that
$$
 \sigma(Q)w^\circ(Q)\le M(Q),\qquad
 w(Q)\sigma^\circ(Q)\le M(Q).
$$
In fact, in the above inequalities we need only
consider the common point masses of $\sigma$ and $w$.
Denoting by $\mathcal A_{\sigma,w}$ the set of common
point masses, we have
$$
 \sum_{z\in Q\cap\mathcal A_{\sigma,w}}
 w(\{z\})\sigma(\{z\})
 \le\sigma(Q)
 \sup_{z\in Q\cap\mathcal A_{\sigma,w}}w(\{z\}),
$$
where the supremum over the empty set is taken to
be zero. We thus obtain the punctured Muckenhoupt
condition
$$
 \sigma(Q)\left(
 w(Q)-\sup_{z\in Q\cap\mathcal A_{\sigma,w}}w(\{z\})
 \right)
 \le M(Q)\le C\mathcal A_2^{\,2}\ell(Q)^{2n},
$$
and of course the dual estimate holds as well.

Next we point out that the two one-tailed conditions
and the estimate for $M(Q)$ hold for cubes with
arbitrary orientation, with any choice of faces
included in the cubes. Indeed, let $Q$ be such a
cube and let $Q'$ be a closed cube concentric with
$Q$ with sides parallel to the original axes and
$\ell(Q')=2\sqrt n\,\ell(Q)$. Writing $l=\ell(Q)$,
we have $M(Q)\le M(Q')$ and
\begin{align*}
 w(Q)\int_{Q^c}
 \frac{d\sigma(y)}{(l+|y-c_Q|)^{2n}}
 &\le l^{-2n}w(Q)\sigma(Q'\setminus Q)+C_n w(Q')\int_{(Q')^c}
 \frac{d\sigma(y)}{(\ell(Q')+|y-c_{Q'}|)^{2n}}\\
 &\le l^{-2n}M(Q')+C_n A\\
 &\le C_n\mathcal A_2^{\,2}.
\end{align*}
The dual estimate follows in the same way. Note
that the above argument also applies to balls if
we use the diameter in place of $l$.

Finally, we claim that for each $s>0$,
\begin{equation}\label{eq:ann}
 A_s f(x):=s^{-n}\int_{s\le |x-y|<2s}f(y)\,d\sigma(y),
 \qquad
 \|A_s f\|_{2,w}\le C\mathcal A_2\|f\|_{2,\sigma}.
\end{equation}
To see this we partition $\R^n$ into half-open cubes
of side length $s$, and for each such cube $I$ denote
by $\mathcal J(I)$ the collection of cubes $J$ for
which there exist $x\in I$ and $y\in J$ satisfying
$s\le|x-y|<2s$. Note that
$\#\mathcal J(I)\le C_n$ and, similarly, for each $J$
there are at most $C_n$ cubes $I$ with
$J\in\mathcal J(I)$. For each such pair $(I,J)$
we take a cube $B$ of side length $8s$ containing
both $I$ and $J$. Since the kernel of $A_s$ is
zero on the diagonal, the square of the
Hilbert--Schmidt norm of $\one_I A_s\one_J$ is
bounded by
$$
 s^{-2n}M(B)\le C\mathcal A_2^{\,2}.
$$
Hence
\begin{align*}
 \|A_s f\|_{2,w}^2
 \le C_n\sum_I\sum_{J\in\mathcal J(I)}
 \|\one_I A_s(\one_J f)\|_{2,w}^2
 \le C\mathcal A_2^{\,2}
 \sum_J\|\one_J f\|_{2,\sigma}^2
 =C\mathcal A_2^{\,2}\|f\|_{2,\sigma}^2,
\end{align*}
which proves \eqref{eq:ann}.

By positivity of the kernel of $A_s$, the estimate
in \eqref{eq:ann} holds as well if we restrict the
integration to any measurable subset of the pairs
$(x,y)$. In particular, summing over dyadic annuli
we see that any operator whose kernel is bounded in
absolute value by $C|x-y|^{-n}$ and vanishes outside
$a\le|x-y|\le b$ has norm bounded by
$C\mathcal A_2(1+\log(b/a))$. Here we only need the
finiteness of the norm for each fixed truncation.
\subsection{Two elementary estimates}\label{elementary}
For a set $Q$ of positive finite $\mu$-measure, we denote the average by
$\av{f}_Q^\mu=\mu(Q)^{-1}\int_Q f\,d\mu$. We set it equal to zero if
$\mu(Q)=0$.

We will use the following form of the Carleson embedding
inequality. Let $\mathcal F$ be a family of measurable sets
of finite $\mu$-measure such that any two sets in
$\mathcal F$ are either disjoint or one contains the other.
If $\lambda_F\ge0$ and
$$
 \sum_{\substack{F\in\mathcal F\\F\subseteq S}}
 \lambda_F\le B\mu(S),\qquad S\in\mathcal F,
$$
then
$$
 \sum_{F\in\mathcal F}\lambda_F|\av{f}_F^\mu|^2
 \le 4B\|f\|_{2,\mu}^2.
$$

The following lemma will be used to deal with pairs $(x,y)$
for which both $|x-z|$ and $|y-z|$ are bounded by a constant
times $|x-y|$ for some fixed point $z$.

\begin{lemma}\label{rad}
For $z\in\R^n$ put
$$
 L_z(x,y)=\frac{\one_{\{x\ne y\}}}
 {\max(|x-z|,|y-z|)^n},\qquad L_z(z,z)=0.
$$
The norm of the operator with kernel $L_z$ is bounded by
$C\mathcal A_2$ from $L^2(\sigma)$ to $L^2(w)$,
independently of $z$.
\end{lemma}

\begin{proof}
Let $D_k=\{y:|y-z|\le2^{k-1}\}$ and
$E_k=D_{k+1}\setminus D_k$. We first consider the part
of the operator where both $|x-z|$ and $|y-z|$ are
positive and
$$
 \frac12|x-z|\le |y-z|\le2|x-z|.
$$
Thus we need only consider pairs of annuli $E_j$ and
$E_k$ with $|j-k|\le1$. For each such pair the square
of the Hilbert--Schmidt norm of the corresponding
operator is bounded by
$$
 2^{-2n(k-1)}M(D_{k+2})\le C\mathcal A_2^{\,2}.
$$
Hence the sum of the absolute values of the pairings
over these annuli is bounded by
$$
 C\mathcal A_2\sum_{|j-k|\le1}
 \|\one_{E_j}f\|_{2,\sigma}\|\one_{E_k}g\|_{2,w}
 \le 3C\mathcal A_2\|f\|_{2,\sigma}\|g\|_{2,w}.
$$

Next suppose that $x\in E_k$ and
$|y-z|<|x-z|/2$, so that $y\in D_k$. Let
$$
 u_k=\sigma(D_k),\qquad v_k=2^{-2nk}w(E_k).
$$
Applying the one-tailed condition to $D_k$ we obtain
$$
 u_k\sum_{j\ge k}v_j\le C\mathcal A_2^{\,2}.
$$
From this inequality we will deduce that
$$
 \sum_{k\le m}v_ku_k^2\le C\mathcal A_2^{\,2}u_m.
$$
Indeed, assuming $u_m>0$, we group the indices $k\le m$
according to
$$
 2^{-i-1}u_m<u_k\le2^{-i}u_m,\qquad i\ge0.
$$
First working with finite sums, let $k_i$ be the
smallest index in the $i$th group, provided this
group is nonempty. Then
$$
 \sum_{k\ {\rm in\ group}\ i}v_ku_k^2
 \le2^{-2i}u_m^2\sum_{j\ge k_i}v_j
 \le C\mathcal A_2^{\,2}\frac{2^{-2i}u_m^2}{u_{k_i}}
 \le C\mathcal A_2^{\,2}2^{-i}u_m.
$$
Summing in $i$ and then passing to the limit gives
the desired estimate, with the terms for which
$u_k=0$ omitted. Thus by the Carleson embedding
inequality,
$$
 \sum_k v_ku_k^2|\av{|f|}_{D_k}^{\sigma}|^2
 =\sum_k v_k\left(\int_{D_k}|f|\,d\sigma\right)^2
 \le C\mathcal A_2^{\,2}\|f\|_{2,\sigma}^2.
$$
Now for $x\in E_k$ we have
$$
 \left|\int_{|y-z|<|x-z|/2}
 L_z(x,y)f(y)\,d\sigma(y)\right|
 \le 2^{-n(k-1)}\int_{D_k}|f|\,d\sigma,
$$
and hence the required estimate follows from the
preceding inequality on integrating over $E_k$ and
summing in $k$. The case $|x-z|<|y-z|/2$ follows by
duality. Note that these last two estimates also take
care of the case where exactly one of the two points
$x$ and $y$ is $z$.
\end{proof}

\subsection{Annuli with a varying radius}

Here we give a variant of \eqref{eq:ann} which will be
useful later when the truncation depends on the distance
to a set. Let $\lambda\ge0$ be a $2$-Lipschitz
function on $\R^n$, and let $0<c<C_1\le1/8$.
Writing $r=|x-y|$, we claim that any operator with
measurable kernel bounded in absolute value by
\begin{equation}\label{eq:variable}
 r^{-n}\one_{\{0<c\lambda(x)\le r\le C_1\lambda(x)\}}
\end{equation}
has norm at most $C_{n,c}\mathcal A_2$.

Indeed, since $r\le C_1\lambda(x)\le\lambda(x)/8$,
we have
$$
 |\lambda(y)-\lambda(x)|\le2|x-y|
 \le\frac14\lambda(x).
$$
Consequently, for $2^j\le\lambda(x)<2^{j+1}$ the
integral in question is over a bounded number of
annuli of the form considered in \eqref{eq:ann},
with the additional restriction that
$2^{j-1}\le\lambda(y)<2^{j+2}$. Denoting the operator
by $V$, we obtain by \eqref{eq:ann},
$$
 \|Vf\|_{2,w}^2
 \le C_{n,c}\mathcal A_2^{\,2}
 \sum_j\int_{\{2^{j-1}\le\lambda<2^{j+2}\}}
 |f|^2\,d\sigma
 \le3C_{n,c}\mathcal A_2^{\,2}\|f\|_{2,\sigma}^2.
$$
This estimate remains valid if we further restrict the
integration to a measurable subset of the pairs $(x,y)$.

\section{Testing on polynomials and the sum over larger cubes}
\label{ordered}

In this and the next two sections we show that the
two-weight inequality for a class of scalar kernels can
be obtained from the polynomial testing conditions and
the two one-tailed conditions. We will use the theorem
below not only for each of the components of the Riesz
transform but also for the operators considered in
Section~\ref{model}. In the latter case, on cubes close
to the graph we need only test on polynomials in the
horizontal variables.

Fix an orthonormal coordinate system in $\R^n$ and
consider cubes with sides parallel to these coordinate
axes in both the testing conditions and the definition
of $\mathcal A_2$. Let $u=(u_1,\dots,u_d)$ be $d$
coordinates in another, possibly the same, orthonormal
coordinate system, where $1\le d\le n$. We denote
by $\cP_n(u)$ the space of real polynomials in $u$
of total degree at most $n$, and similarly by
$\cP_n(x)$ the space of such polynomials in all $n$
variables.

Given a nonnegative $2$-Lipschitz function $t$ on
$\R^n$, we say that a cube $Q$ is near if
$\inf_Q t\le\ell(Q)$, and otherwise we say that $Q$
is far. Let
$$
 \cP(Q)=
 \begin{cases}
 \cP_n(u),& Q\text{ near},\\
 \cP_n(x),& Q\text{ far}.
 \end{cases}
$$
Note that every subcube of a far cube is again far,
and consequently
$$
 \cP(S)\subseteq\cP(Q),\qquad Q\subseteq S.
$$
In particular, taking $d=n$ and $t\equiv0$ gives
$\cP(Q)=\cP_n(x)$ for all $Q$, and when $n=1$ we
are dealing simply with the space $\operatorname{span}\{1,x\}$.

\begin{theorem}\label{abstract}
Let $\sigma,w$ be positive Radon measures on $\R^n$ and
$$
 Tf(x)=\int k(x,y)f(y)\,d\sigma(y),
$$
where $k$ is a real measurable kernel supported on
$a\le|x-y|\le b$ for some $0<a<b<\infty$. Suppose that
$$
 |k(x,y)|\le C_0|x-y|^{-n},\qquad
 |k(x,y)-k(x',y)|
 \le C_0|x-x'|\,|x-y|^{-n-1}
$$
whenever $x\ne y$ and $|x-x'|\le|x-y|/2$, with
the analogous difference estimate in the second
variable. Suppose in addition that for each cube $J$
of side length $s$, each $x_0\in J$ and each $y$
with $R=\dist(y,J)\ge C_0s$, there is a polynomial
$q\in\cP(J)$ such that
\begin{equation}\label{eq:third}
 q(x_0)=k(x_0,y),\qquad
 \sup_{x\in J}|k(x,y)-q(x)|
 \le C_0s^{n+1}R^{-2n-1}.
\end{equation}
We assume the corresponding polynomial approximation
for $k(y,x)$ as a function of $x$.

Let $T^*g(y)=\int k(x,y)g(x)\,dw(x)$ and define
$$
 B_T=\sup_{Q,\,p\in\cP(Q)}
 \frac{\|T(p\one_Q)\|_{2,w}}{\|p\one_Q\|_{2,\sigma}},
 \qquad
 B_{T^*}=\sup_{Q,\,p\in\cP(Q)}
 \frac{\|T^*(p\one_Q)\|_{2,\sigma}}
 {\|p\one_Q\|_{2,w}},
$$
with the supremum taken over those pairs $(Q,p)$
for which the denominators are nonzero. If
$\mathcal A_2+B_T+B_{T^*}<\infty$, then
$$
 \|T\|_{L^2(\sigma)\to L^2(w)}
 \le C(n,C_0)(\mathcal A_2+B_T+B_{T^*}).
$$
The constant is independent of $a,b,t$ and the
choice of coordinate systems.
\end{theorem}

Throughout Sections~\ref{ordered}--\ref{absorb} we let
$$
 \cB=\mathcal A_2+B_T+B_{T^*},\qquad
 \mathfrak t=\sup_Q
 \frac{\|\one_Q T\one_Q\|_{2,w}}{\sqrt{\sigma(Q)}}
 \le B_T.
$$
Recall from \eqref{eq:off} and \eqref{eq:ann} that
$$
 M(Q)\le C\mathcal A_2^{\,2}\ell(Q)^{2n},\qquad
 \|A_s f\|_{2,w}\le C\mathcal A_2\|f\|_{2,\sigma}
 \quad(s>0).
$$
For each fixed truncation we already know that $T$
is bounded by summing the latter estimate over
dyadic annuli. What we need to show is that the
bound is independent of the truncation parameters.

We will work with dyadic grids of half-open cubes.
For such a cube $Q$ with
$(\sigma+w)(\partial Q)=0$, note that
$$
 \one_Q=\one_{\overline Q}\quad(\sigma+w)\text{-a.e.},
 \qquad \inf_Q t=\inf_{\overline Q}t,\qquad
 \cP(Q)=\cP(\overline Q),
$$
where the equality of the infima follows from the
continuity of $t$. Thus there is no distinction between
the testing conditions on $Q$ and on $\overline Q$.
In the proof of Theorem~\ref{abstract}, the constants
$C$ are allowed to depend on $n$ and $C_0$, and
without loss of generality we assume that
$C_0\ge10\sqrt n$.

Before proving the theorem let us check that the
kernel $k(x,y)=K_{\tau,i}(x-y)$ satisfies the above
conditions with $d=n$ and $t\equiv0$. For $v\ne0$
and $1\le j\le n+1$ we have
$$
 \left|D^j\!\left[\chi(|v|/a)\right]\right|
 \le C_{n,\chi,j}|v|^{-j}
 \one_{\{a\le|v|\le2a\}},
 \qquad
 \left|D^j\!\left[\chi(b/|v|)\right]\right|
 \le C_{n,\chi,j}|v|^{-j}
 \one_{\{b/2\le|v|\le b\}},
$$
where we have used $a^{-1}\le2|v|^{-1}$ on the
first annulus and $b\le2|v|$ on the second.
Since $K$ is homogeneous of degree $-n$, it
follows from the product rule that
$$
 |D^jK_\tau(v)|\le C_{n,\chi,j}|v|^{-n-j},
 \qquad 0\le j\le n+1.
$$
The size and difference estimates for $k$ follow
by taking $j=0$ and $j=1$, respectively.
Indeed, for $|x-x'|\le |x-y|/2$ we have
$|z-y|\ge |x-y|/2$ for every $z\in[x,x']$.

For a cube $J$ of side length $s$ and a point $y$
with $R=\dist(y,J)\ge C_0s$, take $x_0\in J$ and let
$$
 q(x)=\sum_{|\alpha|\le n}
 \frac{\partial_x^\alpha k(x_0,y)}{\alpha!}
 (x-x_0)^\alpha.
$$
Clearly $q\in\cP_n(x)$ and $q(x_0)=k(x_0,y)$.
Moreover, since $|x-x_0|\le\sqrt n\,s$ and
$|z-y|\ge R$ for all $z$ on the line segment
joining $x_0$ and $x$ in $J$, Taylor's formula
gives
$$
 |k(x,y)-q(x)|
 \le C_n|x-x_0|^{n+1}
 \sup_{z\in[x_0,x]}|D_x^{n+1}k(z,y)|
 \le C_{n,\chi}\frac{s^{n+1}}{R^{2n+1}}.
$$
The corresponding estimate for $k(y,x)$ follows
from the antisymmetry of the kernel, with $-q$
in place of $q$.

Recall also the reason for taking
$\gamma=1/(2n+1)$ in the goodness condition below.
If $s$ and $L$ are the side lengths of the smaller
and larger cubes, respectively, and
$R\ge s^\gamma L^{1-\gamma}$, then
$$
 \frac{s^{n+1}}{R^{2n+1}}
 \le\frac{s^{n+1}}
 {s^{(2n+1)\gamma}L^{(2n+1)(1-\gamma)}}
 =\frac{s^n}{L^{2n}},
$$
which is precisely the dependence on $L$ needed
to apply the one-tailed conditions.

\subsection{The two sums to be estimated}

Let $\cD^\sigma$ and $\cD^w$ be two dyadic grids
of half-open cubes, with sides parallel to the
axes in Theorem~\ref{abstract}, and let
$p_j=2^{-j}p_0$. The two grids can be translated
independently of each other, and we assume that all
cube boundaries have both $\sigma$-measure and
$w$-measure zero. We first consider only the
generations $0\le j\le m$, making further
subdivisions when necessary.

For $f\in L^2(\sigma)$ let $E_j f$ and $\Pi_j f$
denote the orthogonal projections onto the
constants and the space $\cP(Q)$, respectively,
on each cube $Q\in\cD^\sigma$ of side length $p_j$.
Thus on $Q$,
$$
 E_j f=\av{f}_Q^\sigma,\qquad
 \Pi_j f=p_Q,\qquad
 \int_Q(f-p_Q)p\,d\sigma=0\quad(p\in\cP(Q)),
$$
with $p_Q\in\cP(Q)$. Of course, the polynomial
$p_Q$ need not be unique as a polynomial if the
measure on $Q$ is supported on a lower-dimensional
set. What is unique is its restriction in
$L^2(\sigma|_Q)$. Indeed, if $p'_Q$ is another
polynomial satisfying the same orthogonality
conditions, then, taking $p=p_Q-p'_Q$, we see that
$$
 \int_Q|p_Q-p'_Q|^2\,d\sigma=0.
$$
Thus the projection $\Pi_j$ is well defined even
when the moment matrices are singular. It follows
from $\cP(S)\subseteq\cP(Q)$ for $Q\subseteq S$,
and from the fact that the constants belong to
$\cP(Q)$ for every $Q$, that
$$
 \Pi_i\Pi_j=\Pi_j\Pi_i=\Pi_i\quad(i\le j),\qquad
 E_j\Pi_j=\Pi_j E_j=E_j.
$$

Fix an integer $h\ge10$ with $2^{h/2}\ge4C_0$ and
let $a_j=2^{-h}p_j$ and $U=2^{-h/2}$. For a cube
$J$ of side length $a_j$, we will need to sum the
differences of polynomial projections on all cubes
$I$ with
$$
 2^{h+1}\ell(J)\le\ell(I)\le p_0.
$$
Since $2^{h+1}\ell(J)=2p_j$, these are exactly
the cubes of side length $p_i$, $0\le i<j$.
Hence
$$
 \sum_{i=0}^{j-1}\sum_{\ell(I)=p_i}
 \one_I(\Pi_{i+1}-\Pi_i)f
 =\sum_{i=0}^{j-1}(\Pi_{i+1}-\Pi_i)f
 =\Pi_j f-\Pi_0 f,
$$
and by orthogonality,
$$
 \sum_{i=0}^{j-1}\sum_{\ell(I)=p_i}
 \|\one_I(\Pi_{i+1}-\Pi_i)f\|_{2,\sigma}^2
 =\|\Pi_j f\|_{2,\sigma}^2-\|\Pi_0 f\|_{2,\sigma}^2
 \le\|f\|_{2,\sigma}^2.
$$
For $j=0$ the sums are understood to be empty.
When we apply these identities in
Section~\ref{absorb}, we will have $\Pi_0 f^o=0$,
so that the first sum is just $\Pi_j f^o$.

For each $j$ we consider an arbitrary subcollection
of the cubes $J\in\cD^w$ with $\ell(J)=a_j$
satisfying the goodness condition
\begin{equation}\label{eq:good}
 \dist(J,\partial\cD^\sigma_{p_k})
 \ge U p_j^\gamma p_k^{1-\gamma}
 \qquad(0\le k\le j),
\end{equation}
where $\partial\cD^\sigma_{p_k}$ denotes the union
of the boundaries of the cubes in $\cD^\sigma$
of side length $p_k$. For each such $J$, let
$B_J$ be an orthogonal projection in $L^2(w)$
onto a subspace of functions supported on $J$.
We assume that the ranges of the projections
$B_J$ are mutually orthogonal and that
$$
 B_J(p\one_J)=0\qquad(p\in\cP(J)).
$$
In our application in Section~\ref{absorb}, $B_J$
will be the difference of the two polynomial
projections corresponding to $J$ and its children.

Taking $k=j$ in \eqref{eq:good} we see that
$\dist(J,\partial\cD^\sigma_{p_j})\ge Up_j$,
and in particular each such $J$ is contained in
a unique cube $Q\in\cD^\sigma$ of side length $p_j$.
For these cubes $Q$ we let
$$
 B[Q]=\sum_{\substack{J\subseteq Q\\\ell(J)=a_j}}B_J,
 \qquad
 B_j=\sum_{\ell(J)=a_j}B_J
     =\sum_{\ell(Q)=p_j}B[Q],
$$
where the sums are taken over the cubes $J$ in
the chosen subcollections. By the orthogonality
of the ranges of $B_J$, the sum defining $B_j$
converges in the strong operator topology. Also,
$B[Q]$ is an orthogonal projection onto a space
of functions supported on $Q$, with
$$
 B[Q]v=B[Q](\one_Qv),\qquad
 \sum_Q\|B[Q]v\|_{2,w}^2\le\|v\|_{2,w}^2.
$$
We thus have
$$
 \left\|\sum_{j=0}^m B_jT\Pi_j f\right\|_{2,w}^2
 =\sum_{j=0}^m\sum_{\ell(Q)=p_j}
 \|B[Q]T\Pi_j f\|_{2,w}^2.
$$

In estimating this sum we will distinguish between
the two parts $E_j f$ and $(\Pi_j-E_j)f$ of
$\Pi_j f$. For the former it will suffice to use
the two one-tailed conditions and the local testing
condition on indicators, while for the latter
we will make use of the polynomial testing condition
in Section~\ref{matsec}.

\begin{proposition}\label{orderprop}
For every $f\in L^2(\sigma)$,
\begin{align}
 \left\|\sum_{j=0}^m B_jTE_j f\right\|_{2,w}
 &\le C(\mathcal A_2+\mathfrak t)
       \|f\|_{2,\sigma},\label{eq:scalar}\\
 \left\|\sum_{j=0}^m B_jT\Pi_j f\right\|_{2,w}
 &\le C_h\cB\|f\|_{2,\sigma}.\label{eq:matrix}
\end{align}
The constants are independent of $m$ and of the
choice of projections $B_J$. The constant in
\eqref{eq:scalar} is also independent of $h$.
\end{proposition}

\subsection{The part outside the containing cube}

We first prove \eqref{eq:scalar}. Let
$d_0=E_0f$ and $d_k=(E_k-E_{k-1})f$ for $k\ge1$.
For a cube $J$ in the chosen subcollection at
generation $j$, denote by $P_k(J)$ the cube in
$\cD^\sigma$ of side length $p_k$ containing $J$,
where $0\le k\le j$. Writing
$E_j f=\sum_{k=0}^j d_k$ we get
$$
 B_jTE_j f
 =\sum_{k=0}^j\sum_{\ell(J)=a_j}
 B_JT(\one_{P_k(J)}d_k)
 +\sum_{k=0}^j V_{j,k},
$$
where
$$
 V_{j,k}=\sum_{\ell(J)=a_j}
 B_JT(\one_{P_k(J)^c}d_k).
$$
For fixed $j$ and $k$ the first sum in $J$
converges in $L^2(w)$ since by orthogonality,
$$
 \sum_{\ell(J)=a_j}
 \|B_JT(\one_{P_k(J)}d_k)\|_{2,w}^2
 \le\sum_{\ell(P)=p_k}\|T(\one_Pd_k)\|_{2,w}^2
 \le\|T\|^2\|d_k\|_{2,\sigma}^2.
$$
This also gives the convergence of the sum
defining $V_{j,k}$, as the sum of these two
expressions is $B_jTd_k$. Note that here we
are only using the boundedness of $T$ for
fixed truncation parameters.

Consider now the estimate of $V_{j,k}$. Let
$$
 R_{jk}=Up_j^\gamma p_k^{1-\gamma}.
$$
For $x\in J$ and $y\notin P_k(J)$, by the
goodness condition \eqref{eq:good} we have
$$
 |x-y|\ge R_{jk}\ge Up_j
 =2^{h/2}a_j\ge2\operatorname{diam}J.
$$
Since $B_J$ annihilates constants on $J$, we
may subtract the value of
$T(\one_{P_k(J)^c}d_k)$ at $c_J$. Using the
difference estimate for the kernel in the
first variable we obtain for $x\in J$,
\begin{align*}
 \left|\int_{P_k(J)^c}
 (k(x,y)-k(c_J,y))d_k(y)\,d\sigma(y)\right|
 &\le Ca_j\int_{|x-y|\ge R_{jk}}
 \frac{|d_k(y)|}{|x-y|^{n+1}}\,d\sigma(y)\\
 &\le C\sum_{i\ge0}
 \frac{a_j}{2^iR_{jk}}A_{2^iR_{jk}}|d_k|(x).
\end{align*}
The expression on the right is independent
of the particular cube $J$ of side length $a_j$.
Thus, using that the projections $B_J$ are
contractions on $L^2(w|_J)$ and that these
cubes $J$ are disjoint, we get by \eqref{eq:ann},
$$
 \|V_{j,k}\|_{2,w}
 \le C\sum_{i\ge0}\frac{a_j}{2^iR_{jk}}
 \|A_{2^iR_{jk}}|d_k|\|_{2,w}
 \le C\mathcal A_2 U
 2^{-(1-\gamma)(j-k)}\|d_k\|_{2,\sigma}.
$$
We now sum over $j$ and $k$, first fixing
$l=j-k$. For fixed $l$, the functions
$V_{k+l,k}$ are orthogonal as $k$ varies.
Hence
\begin{align*}
 \left\|\sum_{0\le k\le j\le m}V_{j,k}\right\|_{2,w}
 &\le\sum_{l=0}^m
 \left(\sum_{k=0}^{m-l}\|V_{k+l,k}\|_{2,w}^2\right)^{1/2}
 \le C\mathcal A_2 U\sum_{l\ge0}2^{-(1-\gamma)l}
 \left(\sum_{k=0}^m\|d_k\|_{2,\sigma}^2\right)^{1/2}
 \le C\mathcal A_2\|f\|_{2,\sigma},
\end{align*}
where in the last inequality we have used
$\sum_{k=0}^m\|d_k\|_{2,\sigma}^2
=\|E_m f\|_{2,\sigma}^2$.

\subsection{The sum inside the containing cubes}

We turn to the remaining sum in the proof of
\eqref{eq:scalar}. Fix a top cube $O\in\cD^\sigma$
of side length $p_0$, and in what follows let
$P,Q,S$ be dyadic subcubes of $O$ of side length
at least $p_m$. For convenience we write
$f_P=\av{f}_P^\sigma$, with $f_P=0$ if
$\sigma(P)=0$.

For $Q\subsetneq P$ denote by $P[Q]$ the child of
$P$ containing $Q$. We let $a_{Q,Q}=B[Q]T\one_Q$,
\begin{align*}
 a_{P,Q}=B[Q]T\one_{P\setminus P[Q]} \quad{\rm and}\quad
 b_{S,Q}=\sum_{Q\subseteq P\subseteq S}a_{P,Q}
 =B[Q]T\one_S,
\end{align*}
where the second equality follows from the
decomposition
$$
 S=Q\mathbin{\dot\cup}
 \bigcup_{Q\subsetneq P\subseteq S}
 \big(P\setminus P[Q]\big).
$$

Note that for each $J$ in the sum defining $B[Q]$,
the cubes $P_k(J)$ are just $Q$ and its dyadic
ancestors contained in $O$. If $k>0$, then on
$P=P_k(J)$ we have $d_k=f_P-f_{\widehat P}$
$\sigma$-almost everywhere, where $\widehat P$
denotes the dyadic parent of $P$. Thus, collecting
all the terms with range in that of $B[Q]$, we
obtain
\begin{equation}\label{eq:row}
 \mathcal I f(Q)
 =b_{O,Q}f_O+
 \sum_{Q\subseteq P\subsetneq O}
 b_{P,Q}(f_P-f_{\widehat P})
 =\sum_{Q\subseteq P\subseteq O}a_{P,Q}f_P.
\end{equation}
Indeed, on substituting the definition of $b_{S,Q}$
in the first expression above and collecting the
terms involving $a_{P,Q}$, the coefficient of
$a_{P,Q}$ is
$$
 f_O+\sum_{P\subseteq S\subsetneq O}
 (f_S-f_{\widehat S})=f_P.
$$
Here if $P=O$ the sum is empty, while for $P=Q$
it includes all the differences of averages between
$O$ and $Q$.

Using once again the orthogonality of the ranges
of $B[Q]$, we have
$$
 \left\|\sum_{j=0}^m\sum_{k=0}^j
 \sum_{\ell(J)=a_j}
 B_JT(\one_{P_k(J)}d_k)\right\|_{2,w}^2
 =\sum_{\ell(O)=p_0}\sum_{Q\subseteq O}
 \|\mathcal I f(Q)\|_{2,w}^2.
$$
Since the cubes $O$ are disjoint, it remains to show
that
$$
 \sum_{Q\subseteq O}\|\mathcal I f(Q)\|_{2,w}^2
 \le C(\mathcal A_2+\mathfrak t)^2
 \|\one_O f\|_{2,\sigma}^2,
$$
with the constant independent of $O$ and $m$.

For later use we note that for every dyadic subcube
$S$ of $O$, since
$b_{S,Q}=B[Q](\one_ST\one_S)$ for $Q\subseteq S$,
it follows from orthogonality and the local testing
condition that
\begin{equation}\label{eq:rowtest}
 \sum_{Q\subseteq S}\|b_{S,Q}\|_{2,w}^2
 \le\|\one_ST\one_S\|_{2,w}^2
 \le\mathfrak t^2\sigma(S).
\end{equation}
What is important in \eqref{eq:rowtest} is that the
sum over the ancestors $P$ in the definition of
$b_{S,Q}$ is taken before the norm. To make use of
this estimate in \eqref{eq:row}, we will perform a
summation by parts at certain cubes, which we call
regular cubes below.
\subsection{Estimates at a fixed difference of generations}
For $Q\subseteq S\subseteq O$ we estimate $a_{P,Q}$ for
$P\supsetneq Q$ and the sum of $a_{P,Q}$ over $P\supsetneq S$.
The latter sum over strict ancestors of $S$ equals $b_{O,Q}-b_{S,Q}$.

We recall $w^\circ$ from the discussion after Lemma~\ref{tails}.
For $O$ with $\sigma(O)>0$ we put
$$
 D(Q)=\sum_{Q\subseteq A_1\subseteq O}\frac{\sigma(A_1)}{\ell(A_1)^{2n}},
 \qquad m_Q=\ell(Q)^{2n}D(Q),\qquad \rho_Q=\frac{\sigma(Q)}{m_Q}.
$$
The top term gives $m_Q>0$ even if $\sigma(Q)=0$. If
$\sigma(O)=0$, every term in \eqref{eq:row} is zero.

We first note the superadditivity of $w^\circ$. Let $z\in Q$
be a largest $w$-atom of $Q$, taking any $z\in Q$ if $Q$ has no
atoms, in which case $w^\circ(Q)=w(Q)$. In the first case only finitely
many masses exceed half their supremum, so the maximum exists.
For disjoint subcubes $Q_i$ of $Q$,
$$
 \sum_i w^\circ(Q_i)
 \le\sum_i w(Q_i\setminus\{z\})\le w(Q\setminus\{z\})=w^\circ(Q).
$$
We next claim that
\begin{equation}\label{eq:mass}
 D(Q)w^\circ(Q)\le C \mathcal A_2^{\,2} .
\end{equation}
In fact, for $y\in O$ let $A(y)$ be the smallest dyadic ancestor
of $Q$ containing $y$, allowing $Q$ itself. Since $\ell(Q)+|y-c_Q|\le(1+\sqrt n)\ell(A(y))$,
interchanging the sum and the integral and then summing
the geometric series, we obtain
\begin{align*}
 D(Q)
 &=\int_O\sum_{A(y)\subseteq A_1\subseteq O}
 \ell(A_1)^{-2n}\,d\sigma(y)
 \le C\frac{\sigma(Q)}{\ell(Q)^{2n}}
 +C\int_{O\setminus Q}
 \frac{d\sigma(y)}{(\ell(Q)+|y-c_Q|)^{2n}}.
\end{align*}
Multiplying both sides by $w^\circ(Q)$, we use
$\sigma(Q)w^\circ(Q)\le M(Q)$ together with
\eqref{eq:off} for the first term, and the one-tailed
condition for the second term, to get \eqref{eq:mass}.

We next show that for $P\supsetneq Q$,
\begin{equation}\label{eq:critical}
 \|a_{P,Q}\|_{2,w}
 \le C\frac{\sigma(P)}{\ell(P)^{2n}}
 \ell(Q)^n\sqrt{w^\circ(Q)}.
\end{equation}
Suppose that $\ell(Q)=p_j$ and $\ell(P)=p_i$, so that
$\ell(P[Q])=p_{i+1}$ with $i+1\le j$. Fix a cube $J$
occurring in the sum defining $B[Q]$. For
$y\in P\setminus P[Q]$, it follows from
\eqref{eq:good} that
$$
 R=\dist(y,\overline J)
 \ge Up_j^\gamma p_{i+1}^{1-\gamma}
 \ge Up_j\ge C_0a_j,
$$
where we recall that $U=2^{-h/2}$ and
$a_j=2^{-h}p_j$.

Here we use the full strength of the polynomial
approximation in \eqref{eq:third}. Namely, we take
$x_0$ to be a point of $J$ at which $w$ has its
largest point mass in $J$ (or any point of $J$ if
$w$ has no point masses there), and apply
\eqref{eq:third} on $\overline J$ with this choice of $x_0$.
Since $B_J$ annihilates $q\one_J$ and
$k(x_0,y)-q(x_0)=0$, we have
\begin{align*}
 \|B_Jk(\cdot,y)\|_{2,w}^2
 &\le\int_{J\setminus\{x_0\}}
 |k(x,y)-q(x)|^2\,dw(x)
 \le C_0^2a_j^{2n+2}R^{-4n-2}w^\circ(J).
\end{align*}
Note that it is by choosing the point $x_0$ in
this way that we have $w^\circ(J)$ rather than
$w(J)$ in the last estimate. Now by our choices
of $\gamma$ and $U$,
$$
 \frac{a_j^{n+1}}
 {(Up_j^\gamma p_{i+1}^{1-\gamma})^{2n+1}}
 =\frac{2^{-(n+1)h}p_j^{n+1}}
 {2^{-(2n+1)h/2}p_j(p_i/2)^{2n}}
 =2^{2n}2^{-h/2}\frac{p_j^n}{p_i^{2n}}.
$$

For $v\in L^2(w)$, using the fact that the kernel
is bounded on $J\times(P\setminus P[Q])$, we
obtain by Fubini's theorem and the self-adjointness
of $B_J$,
$$
 \av{B_J T\one_{P\setminus P[Q]},v}_w
 =\int_{P\setminus P[Q]}
 \av{B_Jk(\cdot,y),v}_w\,d\sigma(y).
$$
Also, by the difference estimate for the kernel in
the second variable, $B_Jk(\cdot,y)$ is continuous
in $y$ as an $L^2(w)$-valued function on
$P\setminus P[Q]$. Thus we do not need to make a
measurable choice of the polynomial $q$ as $y$
varies. Taking the supremum over $v$ with
$\|v\|_{2,w}\le1$, and then using the orthogonality
of the projections $B_J$, we get
\begin{align*}
 \|a_{P,Q}\|_{2,w}^2
 &\le\sum_{\substack{J\subseteq Q\\\ell(J)=a_j}}
 \left(\int_{P\setminus P[Q]}
 \|B_Jk(\cdot,y)\|_{2,w}\,d\sigma(y)\right)^2\\
 &\le C2^{-h}\frac{\sigma(P)^2p_j^{2n}}{p_i^{4n}}
 \sum_{\substack{J\subseteq Q\\\ell(J)=a_j}}w^\circ(J)\\
 &\le C2^{-h}\frac{\sigma(P)^2p_j^{2n}}{p_i^{4n}}
 w^\circ(Q),
\end{align*}
which proves \eqref{eq:critical}. For $P=Q$, however,
we do not have the separation needed in the above
argument, and we will have to use the testing
condition \eqref{eq:rowtest} to estimate $a_{P,P}$.

For the rest of this section we abbreviate
$\|\cdot\|_{2,w}$ to $\|\cdot\|_2$. Given two
dyadic cubes $Q\subseteq P$, we write
$d(P,Q)=\log_2(\ell(P)/\ell(Q))$. Also, for
$Q\subseteq S$ we let
$$
 e_{S,Q}=\sum_{O\supseteq P\supsetneq S}a_{P,Q},
$$
so that $e_{O,Q}=0$ and
$b_{O,Q}=b_{S,Q}+e_{S,Q}$.

With $\rho_P=\sigma(P)/m_P$, we claim that
\begin{align}
 \sum_{d(P,Q)=k}\|a_{P,Q}\|_2^2
 &\le C\mathcal A_2^{\,2}2^{-2nk}
 \rho_P\sigma(P)\quad(k\ge1),\label{eq:out}\\
 \sum_{d(S,Q)=k}\|e_{S,Q}\|_2^2
 &\le C\mathcal A_2^{\,2}2^{-2nk}m_S
 \quad(k\ge0).\label{eq:in}
\end{align}
Indeed, squaring \eqref{eq:critical} and recalling
that $w^\circ$ is superadditive, we obtain
$$
 \sum_{d(P,Q)=k}\|a_{P,Q}\|_2^2
 \le C2^{-2nk}
 \frac{\sigma(P)^2}{\ell(P)^{2n}}w^\circ(P)
 \le C\mathcal A_2^{\,2}2^{-2nk}
 \frac{\sigma(P)^2}{m_P},
$$
where the last inequality follows from
\eqref{eq:mass}.

To prove \eqref{eq:in}, on the other hand, we
first sum \eqref{eq:critical} over the strict
ancestors of $S$, and thus obtain
$$
 \|e_{S,Q}\|_2
 \le CD(S)\ell(Q)^n\sqrt{w^\circ(Q)}.
$$
Hence again by the superadditivity of $w^\circ$
and \eqref{eq:mass},
$$
 \sum_{d(S,Q)=k}\|e_{S,Q}\|_2^2
 \le C2^{-2nk}D(S)^2\ell(S)^{2n}w^\circ(S)
 \le C\mathcal A_2^{\,2}2^{-2nk}m_S.
$$
Note the difference between these two estimates:
in the first we have the factor $\sigma(P)^2/m_P$,
whereas in the second we have $m_S$. We will make
use of both estimates by choosing certain cubes
according to the size of $\rho_P$.

\subsection{Summation over the source tree}

We say that a source cube $R$ is regular if
$\rho_R\ge2^{-2n}$. Thus for a regular cube $R$,
we have $m_R\le2^{2n}\sigma(R)$, and the
right hand side of \eqref{eq:in} can be written
in terms of $\sigma(R)$. For the cubes between
successive regular cubes we will use
\eqref{eq:out}.

Since $m_O=\sigma(O)$, the top cube $O$ is regular.
For each cube $P$ in the generations $0,\dots,m$,
denote by $R(P)$ the smallest regular cube
containing $P$, including $P$ itself if $P$ is
regular. If $S\ne O$ is regular, we write $S^-$
for its smallest proper regular ancestor. For
each regular cube $R$ let
$$
 \mathcal C_R=\{P\ne R:R(P)=R\}.
$$

\proofstep{Step 1. Two Carleson estimates between regular cubes.}

We first show that for each regular cube $R$
and each dyadic cube $S\subseteq O$,
\begin{align}
 \sum_{\substack{P\in\mathcal C_R\\P\subseteq S}}
 \rho_P\sigma(P)&\le3\sigma(S),\label{eq:bad}\\
 \sum_{\substack{P\in\mathcal C_R\\P\subseteq S}}
 \|a_{P,P}\|_2^2
 &\le C(\mathcal A_2+\mathfrak t)^2
 \sigma(S).\label{eq:diag}
\end{align}

To prove \eqref{eq:bad}, let
$\nu(P)=\rho_P\sigma(P)=\sigma(P)^2/m_P$,
and define $D,m,\rho,\nu$ in the same way on
the cubes of generation $m+1$. It follows from
the definition of $m_P$ that for each child $C$
of $P$,
$$
 m_C=\sigma(C)+2^{-2n}m_P,
 \qquad
 \sum_{C\in\ch(P)}m_C=\sigma(P)+2^{-n}m_P.
$$
Hence by Cauchy--Schwarz,
\begin{align*}
 \sum_{C\in\ch(P)}\nu(C)
 &=\sum_{C\in\ch(P)}\frac{\sigma(C)^2}{m_C}
 \ge\frac{\big(\sum_{C\in\ch(P)}\sigma(C)\big)^2}
 {\sum_{C\in\ch(P)}m_C}
 =\frac{\sigma(P)^2}{\sigma(P)+2^{-n}m_P}
 =\frac{\nu(P)}{\rho_P+2^{-n}}.
\end{align*}
In particular, for $P\in\mathcal C_R$ we have
$\rho_P<2^{-2n}$ and thus
$$
 \sum_{C\in\ch(P)}\nu(C)\ge\frac43\nu(P),
$$
since $2^{-2n}+2^{-n}\le3/4$ for all $n\ge1$.
This inequality also holds if $\sigma(P)=0$.

Suppose first that $S\in\mathcal C_R$. Starting
with $S$, we subdivide the cubes until either we
reach a regular cube or we reach generation $m+1$.
Let $\operatorname{Term}(S)$ denote the collection
of cubes at which we stop. The cubes which are
subdivided in this construction are precisely the
cubes $P\in\mathcal C_R$ contained in $S$. Summing
the above inequality over these cubes and telescoping,
we get
\begin{align*}
 \frac13\sum_{\substack{P\in\mathcal C_R\\P\subseteq S}}
 \nu(P)
 &\le\sum_{\substack{P\in\mathcal C_R\\P\subseteq S}}
 \left(\sum_{C\in\ch(P)}\nu(C)-\nu(P)\right)
 =\sum_{C\in\operatorname{Term}(S)}\nu(C)-\nu(S)
 \le\sum_{C\in\operatorname{Term}(S)}\sigma(C)
 =\sigma(S),
\end{align*}
where we have used $\nu(C)\le\sigma(C)$ in the
last inequality. In the case of an arbitrary
dyadic cube $S$, we need only apply the above
estimate to each of the maximal cubes of
$\mathcal C_R$ contained in $S$, and sum over
these disjoint cubes. This proves \eqref{eq:bad}.

We turn now to \eqref{eq:diag}. Again suppose
first that $S\in\mathcal C_R$. For each
$P\in\mathcal C_R$ with $P\subseteq S$, write
$$
 a_{P,P}=b_{S,P}
 -\sum_{S\supseteq A_1\supsetneq P}a_{A_1,P}.
$$
The sum of the squares of the first terms is
controlled by \eqref{eq:rowtest}. For the second
term, note that if both $P$ and $S$ are in
$\mathcal C_R$, then so is every cube $A_1$
in the above sum. Thus it follows from
\eqref{eq:out} and the estimate \eqref{eq:bad}
just obtained that for $k\ge1$,
\begin{align*}
 &\sum_{\substack{A_1\in\mathcal C_R\\A_1\subseteq S}}
 \sum_{\substack{P\in\mathcal C_R,\ P\subseteq A_1\\
 d(A_1,P)=k}}\|a_{A_1,P}\|_{2,w}^2
 \le C\mathcal A_2^{\,2}2^{-2nk}
 \sum_{\substack{A_1\in\mathcal C_R\\A_1\subseteq S}}
 \rho_{A_1}\sigma(A_1)
 \le C\mathcal A_2^{\,2}2^{-2nk}\sigma(S).
\end{align*}
Since for each $P$ there is at most one such
cube $A_1$ if we fix $k=d(A_1,P)$, we obtain
by Minkowski's inequality and \eqref{eq:rowtest},
$$
 \left(\sum_{\substack{P\in\mathcal C_R\\P\subseteq S}}
 \|a_{P,P}\|_2^2\right)^{1/2}
 \le\left(\mathfrak t+
 C\mathcal A_2\sum_{k\ge1}2^{-nk}\right)
 \sqrt{\sigma(S)}.
$$
For an arbitrary $S$ we again sum the squares of
these estimates over the maximal cubes in
$\mathcal C_R$ contained in $S$.

\proofstep{Step 2. Summation by parts at the regular cubes.}

We now write $f_P=f_{R(P)}+(f_P-f_{R(P)})$
in \eqref{eq:row}. Summing by parts in the
terms involving $f_{R(P)}$, we have
\begin{align}
 \mathcal I f(Q)={}&b_{O,Q}f_{R(Q)}
 -\sum_{\substack{O\supsetneq S\supseteq Q\\
 S\ {\rm regular}}}
 e_{S,Q}(f_S-f_{S^-})+\sum_{\substack{O\supseteq P\supseteq Q\\
 P\ {\rm nonregular}}}
 a_{P,Q}(f_P-f_{R(P)}).\label{eq:stop}
\end{align}
Indeed, for $Q\subseteq P\subseteq O$, the
coefficient of $a_{P,Q}$ coming from the first
two terms on the right hand side above is
$$
 f_{R(Q)}-\sum_{\substack{Q\subseteq S\subsetneq P\\
 S\ {\rm regular}}}(f_S-f_{S^-})
 =f_{R(P)},
$$
as is seen by telescoping the differences of
averages over the regular cubes between $R(Q)$
and $R(P)$. In particular, if $R(Q)=R(P)$
the sum is empty, and if $P=O$ the resulting
coefficient is $f_O$. Taking into account the
last term of \eqref{eq:stop}, we see that the
coefficient of $a_{P,Q}$ is $f_P$ for every
$P$ between $Q$ and $O$, as desired.

\proofstep{Step 3. The first term in \eqref{eq:stop}.}

For each regular cube $R$, let
$$
 \lambda_R=\sum_{Q:R(Q)=R}\|b_{O,Q}\|_2^2.
$$
If $S$ is regular, then $R(Q)\subseteq S$ if
and only if $Q\subseteq S$. Consequently, using
$b_{O,Q}=b_{S,Q}+e_{S,Q}$, we have by
\eqref{eq:rowtest} and \eqref{eq:in},
\begin{align*}
 \sum_{R\subseteq S}\lambda_R
 &=\sum_{Q\subseteq S}\|b_{S,Q}+e_{S,Q}\|_2^2
 \le2\mathfrak t^2\sigma(S)
 +C\mathcal A_2^{\,2}m_S\sum_{k\ge0}2^{-2nk}
 \le C(\mathcal A_2+\mathfrak t)^2\sigma(S).
\end{align*}
Note that in the last inequality we have used
the regularity of $S$ to replace $m_S$ by
$2^{2n}\sigma(S)$. For an arbitrary cube $S$,
the same estimate follows by summing over the
maximal regular cubes contained in $S$.
Thus by the Carleson embedding inequality
recalled in Subsection~\ref{elementary},
$$
 \sum_{Q\subseteq O}
 \|b_{O,Q}f_{R(Q)}\|_{2,w}^2
 =\sum_{R\ {\rm regular}}\lambda_R|f_R|^2
 \le C(\mathcal A_2+\mathfrak t)^2
 \|\one_O f\|_{2,\sigma}^2.
$$

\proofstep{Step 4. The two differences of averages.}

To estimate the remaining two terms in
\eqref{eq:stop}, we use the following
decomposition of $\one_O(f-f_O)$. For each
regular cube $R$, denote by $\mathcal S_R$
the collection of its maximal proper regular
subcubes and let
$$
 g_R=\sum_{S\in\mathcal S_R}
 (f_S-f_R)\one_S
 +(f-f_R)\one_{R\setminus\bigcup_{S\in\mathcal S_R}S}.
$$
Note that
$$
 \int_R g_R\,d\sigma=\int_R(f-f_R)\,d\sigma=0.
$$
If $R'$ is a regular cube properly contained
in $R$, then $R'$ is contained in some cube
$S\in\mathcal S_R$, and hence $g_R$ is constant
on $R'$. It follows that
$\av{g_R,g_{R'}}_\sigma=0$. Also, for $x\in O$,
if $O=R_0\supsetneq\cdots\supsetneq R_l$ is the
chain of regular cubes containing $x$, then
$$
 \sum_R g_R(x)
 =\sum_{i=0}^{l-1}(f_{R_{i+1}}-f_{R_i})
 +f(x)-f_{R_l}=f(x)-f_O.
$$
Thus by orthogonality,
\begin{align*}
 \sum_{\substack{S\ne O\\S\ {\rm regular}}}
 \sigma(S)|f_S-f_{S^-}|^2
 &=\sum_R\sum_{S\in\mathcal S_R}
 \int_S|g_R|^2\,d\sigma
 \le\sum_R\|g_R\|_{2,\sigma}^2
 =\|\one_O(f-f_O)\|_{2,\sigma}^2
 \le\|\one_O f\|_{2,\sigma}^2.
\end{align*}

Consider now the second term in
\eqref{eq:stop}. Fixing $k=d(S,Q)$, we
have at most one cube $S$ for each $Q$.
Hence summing the squares and using
\eqref{eq:in} we get
\begin{align*}
 \sum_{\substack{S\ne O\\S\ {\rm regular}}}
 |f_S-f_{S^-}|^2
 \sum_{Q:\,d(S,Q)=k}\|e_{S,Q}\|_{2,w}^2
 &\le C\mathcal A_2^{\,2}2^{-2nk}
 \sum_{\substack{S\ne O\\S\ {\rm regular}}}
 m_S|f_S-f_{S^-}|^2\\
 &\le C\mathcal A_2^{\,2}2^{-2nk}
 \|\one_O f\|_{2,\sigma}^2,
\end{align*}
where we have used $m_S\le2^{2n}\sigma(S)$
on the regular cubes and the preceding
estimate of the differences of averages.
This also gives the desired estimate for
$k=0$ when $S=Q$.

For the last term in \eqref{eq:stop}, fix a
regular cube $R$ and consider the cubes
$P\in\mathcal C_R$. If a cube $S\in\mathcal S_R$
intersects $P$, then $S\subsetneq P$, since by
the definition of $\mathcal C_R$ there is no
regular cube between $P$ and $R$ other than $R$.
Thus on integrating $g_R$ over $P$ we have
\begin{align*}
 \int_P g_R\,d\sigma
 &=\int_P(f-f_R)\,d\sigma
 +\sum_{\substack{S\in\mathcal S_R\\S\subsetneq P}}
 \int_S(f_S-f)\,d\sigma
 =\int_P(f-f_R)\,d\sigma.
\end{align*}
In particular,
$$
 f_P-f_R=\av{g_R}_P^\sigma
 \quad\text{if }\sigma(P)>0.
$$
We need not consider the cubes $P$ of zero
$\sigma$-measure since for such cubes all the
terms $a_{P,Q}$ are zero.

Now applying the Carleson embedding inequality
with \eqref{eq:bad} separately to $g_R$ on
each $\mathcal C_R$, and then using orthogonality
in $R$, we obtain
$$
 \sum_R\sum_{P\in\mathcal C_R}
 \nu(P)|f_P-f_R|^2
 \le12\sum_R\|g_R\|_{2,\sigma}^2
 \le12\|\one_O f\|_{2,\sigma}^2.
$$
As before, for fixed $k=d(P,Q)\ge1$ there is at
most one $P$ for each $Q$, and consequently by
\eqref{eq:out},
\begin{align*}
 \sum_R\sum_{P\in\mathcal C_R}|f_P-f_R|^2
 \sum_{Q:\,d(P,Q)=k}\|a_{P,Q}\|_{2,w}^2
 &\le C\mathcal A_2^{\,2}2^{-2nk}
 \sum_R\sum_{P\in\mathcal C_R}
 \nu(P)|f_P-f_R|^2\\
 &\le C\mathcal A_2^{\,2}2^{-2nk}
 \|\one_O f\|_{2,\sigma}^2.
\end{align*}
Of course, this last argument does not apply
when $P=Q$. For these terms we use instead
the Carleson estimate \eqref{eq:diag} on each
$\mathcal C_R$, which gives
\begin{align*}
 \sum_R\sum_{P\in\mathcal C_R}
 \|a_{P,P}\|_{2,w}^2|f_P-f_R|^2
 &\le C(\mathcal A_2+\mathfrak t)^2
 \sum_R\|g_R\|_{2,\sigma}^2
 \le C(\mathcal A_2+\mathfrak t)^2
 \|\one_O f\|_{2,\sigma}^2.
\end{align*}

For $k\ge0$, let $V_k(Q)$ be the contribution
to the last two terms of \eqref{eq:stop} for which
$d(S,Q)=k$ and $d(P,Q)=k$, respectively.
By the above estimates, in the Hilbert space
$\mathcal H=\bigoplus_{Q\subseteq O}\ran B[Q]$,
we have
\begin{align*}
 \|V_k\|_{\mathcal H}
 &\le C\left(2^{-nk}\mathcal A_2+
 \one_{\{k=0\}}\mathfrak t\right)
 \|\one_O f\|_{2,\sigma},\\
 \sum_{k,l\ge0}|\langle V_k,V_l\rangle_{\mathcal H}|
 &\le\left(\sum_{k\ge0}\|V_k\|_{\mathcal H}\right)^2
 \le C(\mathcal A_2+\mathfrak t)^2
 \|\one_O f\|_{2,\sigma}^2.
\end{align*}
Combining this with the estimate in Step~3,
we finally obtain
$$
 \left(\sum_{Q\subseteq O}
 \|\mathcal I f(Q)\|_{2,w}^2\right)^{1/2}
 \le C\left(\mathcal A_2+\mathfrak t+
 \mathcal A_2\sum_{k\ge1}2^{-nk}\right)
 \|\one_O f\|_{2,\sigma}.
$$
Squaring and summing over the disjoint top
cubes $O$, and adding the estimate for the
part outside the containing cubes, completes
the proof of \eqref{eq:scalar}.

\begin{remark}
In connection with the Carleson estimate
\eqref{eq:bad}, we give an example to show
that we cannot in general sum $\nu(P)$ over
all the nonregular cubes contained in $O$.

Let $O$ be a unit cube with $\sigma(O)=1$.
For each cube $P$, we assign mass
$\varepsilon\sigma(P)$ to one of its children
$C$, where $0<\varepsilon<2^{-4n}$, and distribute
the remaining mass equally among the other
children. We continue this construction down
to generation $m$, and take the density of
$\sigma$ to be constant on each cube of this
generation. Note that for each of the
children $C$ having mass $\varepsilon\sigma(P)$,
$$
 \rho_C
 \le2^{2n}\varepsilon\frac{\sigma(P)}{m_P}
 <2^{-2n},
$$
so that all such cubes are nonregular.

For each $j$ let $\mathcal E_j$ be the
collection of these children at generation $j$,
and let
$$
 M_j=\sum_{\substack{P\subseteq O\\\ell(P)=2^{-j}}}m_P.
$$
Then $M_0=1$ and
$$
 M_j=1+2^{-n}M_{j-1}\le(1-2^{-n})^{-1}.
$$
Since at each generation $j$ we have
$\sum_{C\in\mathcal E_j}\sigma(C)=\varepsilon$,
by Cauchy--Schwarz,
\begin{align*}
 \sum_{\substack{P\subseteq O,\ \ell(P)\ge2^{-m}\\
 P\ {\rm nonregular}}}\nu(P)
 &\ge\sum_{j=1}^m\sum_{C\in\mathcal E_j}
 \frac{\sigma(C)^2}{m_C}
 \ge\sum_{j=1}^m
 \frac{\big(\sum_{C\in\mathcal E_j}\sigma(C)\big)^2}
 {\sum_{C\in\mathcal E_j}m_C}
 \ge(1-2^{-n})m\varepsilon^2.
\end{align*}
Thus even though $\sigma(O)=1$, the sum of
$\nu(P)$ over the nonregular cubes can be
arbitrarily large. It is for this reason that
in Step~4 we apply \eqref{eq:bad} separately
on each $\mathcal C_R$ to the function $g_R$,
and only then sum over $R$ using the
orthogonality of the functions $g_R$.
\end{remark}
\section{Passage to polynomial projections}\label{matsec}
To prove \eqref{eq:matrix} of Proposition~\ref{orderprop}, we put
$h_j=(\Pi_j-E_j)f$ and write, for each source cube $Q$ of side $p_j$,
$$
 B[Q]T\Pi_j f
 =B[Q]TE_j f+B[Q]T(\one_{Q^c}h_j)+B[Q]T(\one_Q h_j).
$$
By orthogonality it suffices to sum the squared norms over $j$ and $Q$.
For the first sum we use \eqref{eq:scalar}. In the second
we expand $h_j$ in martingale differences on cubes of side
$2^{-k}p_j$, $k\ge0$, to use their cancellation.

For the last term it suffices to take $f=p\one_S$, $p\in\cP(S)$, and
sum over $Q\subseteq S$. For this purpose we use the following form of the
matrix Carleson embedding theorem of Culiuc and Treil
\cite{CT}. We give the proof here, taking into account
that the moment matrices need not be invertible and
that their ranks may vary from cube to cube.

\begin{lemma}\label{matemb}
Let $\cP$ be either $\cP_n(u)$ or $\cP_n(x)$ and
let $V$ be the column vector consisting of the
$d_0\le\binom{2n}{n}$ basis monomials of $\cP$.
For each cube $Q$ in a finite complete dyadic tree,
let $C_Q:\R^{d_0}\to\mathcal H_Q$ be a linear
map into a Hilbert space $\mathcal H_Q$. Suppose
that for every cube $S$ in the tree and every
$p=V^Tc\in\cP$,
$$
 \sum_{Q\subseteq S}\|C_Qc\|^2
 \le B^2\int_S|p|^2\,d\sigma.
$$
For $f\in L^2(\sigma)$, let $c_Q(f)$ be a vector
such that $V^Tc_Q(f)$ is the orthogonal projection
of $f$ onto $\cP$ in $L^2(\sigma|_Q)$. Then
$$
 \sum_Q\|C_Qc_Q(f)\|^2
 \le C_nB^2\|f\|_{2,\sigma}^2.
$$
\end{lemma}

\begin{proof}
Taking $S=Q$ in the hypothesis, we see that
$C_Qc=0$ if $V^Tc=0$ $\sigma$-almost everywhere
on $Q$. In particular, $C_Qc_Q(f)$ is independent
of the choice of the vector $c_Q(f)$.
If $B=0$, all the maps $C_Q$ vanish.
We may assume without loss of generality that
$B=1$, and let
$$
 M_Q=\int_Q VV^T\,d\sigma,\qquad
 u_Q=\int_Q Vf\,d\sigma,\qquad
 S_Q=\sum_{P\subseteq Q}C_P^*C_P.
$$
Our hypothesis, applied to $p=V^Tc$ with
$c\in\R^{d_0}$, says precisely that $S_Q\le M_Q$.
Note also that if $v\in\ker M_Q$, then
$$
 \int_Q|V^Tv|^2\,d\sigma=0,\qquad
 v^Tu_Q=0,\qquad
 \sum_{P\subseteq Q}\|C_Pv\|^2=0.
$$
Thus $u_Q\in\ran M_Q$ and
$\ker M_Q\subseteq\ker S_Q$. Since
$$
 M_Q\le M_Q+\lambda S_Q\le2M_Q,
 \qquad 0\le\lambda\le1,
$$
the matrices $M_Q+\lambda S_Q$ and $M_Q$ have
the same range.

We denote by $A^\dagger$ the inverse of $A$
on its range, extended by zero on its kernel,
and let
$$
 z_Q(\lambda)=(M_Q+\lambda S_Q)^\dagger u_Q,
 \qquad F_Q(\lambda)=u_Q^Tz_Q(\lambda).
$$
Since $(M_Q+\lambda S_Q)z_Q(\lambda)=u_Q$,
completing the square gives
$$
 0\le F_Q(\lambda)
 =\sup_{z\in\R^{d_0}}
 \{2u_Q^Tz-z^T(M_Q+\lambda S_Q)z\}
 \le\int_Q|f|^2\,d\sigma,
$$
where the last inequality follows from
$$
 2u_Q^Tz-z^TM_Qz
 =\int_Q\big(|f|^2-|f-V^Tz|^2\big)\,d\sigma.
$$

We add to the tree the children of the cubes in
the last generation, as well as the children of any
earlier leaf, and take $C_Q=0$ on these
additional cubes. Now for a cube $Q$ in the
original tree, taking $z=z_Q(\lambda)$ in the
expression for $F_C(\lambda)$ for each
$C\in\ch(Q)$, we obtain
\begin{align*}
 \sum_{C\in\ch(Q)}F_C(\lambda)
 &\ge 2u_Q^Tz-z^T
 \big(M_Q+\lambda S_Q-\lambda C_Q^*C_Q\big)z
 =F_Q(\lambda)+\lambda\|C_Qz_Q(\lambda)\|^2,
\end{align*}
where in the first inequality we have used the
additivity of $u_Q$ and $M_Q$, and the identity
$$
 \sum_{C\in\ch(Q)}S_C=S_Q-C_Q^*C_Q.
$$
Letting $O$ denote the top of the tree and
$\mathcal E$ the collection of cubes added above,
we get on summing over the cubes $Q$ in the
original tree,
$$
 \sum_Q\lambda\|C_Qz_Q(\lambda)\|^2
 \le\sum_{C\in\mathcal E}F_C(\lambda)-F_O(\lambda)
 \le\int_O|f|^2\,d\sigma.
$$

What we need, however, is an estimate of the sum
without the factor $\lambda$ at $\lambda=0$.
For this we use the fact that the matrices involved
are of bounded dimension. Suppose first that
$r_Q=\operatorname{rank}M_Q>0$, and consider the
matrix
$$
 D=M_Q^{-1/2}S_QM_Q^{-1/2}
$$
on $\ran M_Q$. Since $0\le S_Q\le M_Q$, we have
$0\le D\le I$, and
$$
 C_Qz_Q(\lambda)
 =C_QM_Q^{-1/2}(I+\lambda D)^{-1}
 M_Q^{-1/2}u_Q.
$$
Writing the inverse in terms of cofactors, we see
that
$$
 P_Q(\lambda)=\det(I+\lambda D)\,C_Qz_Q(\lambda)
$$
is a polynomial of degree at most $r_Q-1$ with
coefficients in $\ran C_Q$. Here the determinant
is taken on $\ran M_Q$. Note that its value at
$\lambda=0$ is one, and
$$
 1\le\det(I+\lambda D)\le2^{r_Q},
 \qquad 0\le\lambda\le1.
$$

Let $b_0,\ldots,b_{d_0-1}$ be an orthonormal
basis, with respect to the measure $\lambda\,d\lambda$
on $[0,1]$, of the scalar polynomials of degree less
than $d_0$. For any polynomial $P=\sum_i b_iv_i$
with Hilbert space coefficients $v_i$, we have
by Cauchy--Schwarz,
$$
 \|P(0)\|^2
 \le\left(\sum_i|b_i(0)|^2\right)\sum_i\|v_i\|^2
 \le C_n\int_0^1\lambda\|P(\lambda)\|^2\,d\lambda.
$$
Applying this to the polynomial $P_Q$, we obtain
$$
 \|C_Qz_Q(0)\|^2
 \le C_n4^{r_Q}\int_0^1
 \lambda\|C_Qz_Q(\lambda)\|^2\,d\lambda.
$$
If $r_Q=0$, then $C_Q=0$, so we need only consider
those cubes with $r_Q>0$. Since
$r_Q\le d_0\le\binom{2n}{n}$, it follows on
summing the last inequality over $Q$ and using
the estimate obtained above that
$$
 \sum_Q\|C_Qz_Q(0)\|^2
 \le C_n\int_0^1\sum_Q
 \lambda\|C_Qz_Q(\lambda)\|^2\,d\lambda
 \le C_n\int_O|f|^2\,d\sigma.
$$
Finally, by the orthogonality conditions defining
the projection onto $\cP$ on $Q$,
$$
 M_Qc_Q(f)=u_Q=M_Qz_Q(0).
$$
Hence $c_Q(f)-z_Q(0)\in\ker M_Q$, and since
$C_Q$ annihilates $\ker M_Q$ we have
$C_Qc_Q(f)=C_Qz_Q(0)$. This completes the proof
of the lemma.
\end{proof}

In our application of the above lemma we have
one space of polynomials on the near cubes
and another on the far cubes. We explain here
how this case follows from Lemma~\ref{matemb}.

For each cube $Q$ in a finite complete dyadic
tree, let $V_Q$ be the column vector of basis
monomials of $\cP(Q)$, taken in a fixed order,
and let $C_Q$ be a linear map on the corresponding
coefficient space, with $C_Qc=0$ whenever
$V_Q^Tc=0$ $\sigma$-almost everywhere on $Q$.
Suppose that for each cube $S$ and each
$p\in\cP(S)$,
$$
 \sum_{Q\subseteq S}\|C_Qc_Q(p)\|^2
 \le B^2\|p\one_S\|_{2,\sigma}^2,
$$
where as before $V_Q^Tc_Q(f)$ denotes the
orthogonal projection of $f$ onto $\cP(Q)$
in $L^2(\sigma|_Q)$. Since
$\cP(S)\subseteq\cP(Q)$ if $Q\subseteq S$,
we may take for $c_Q(p)$ any coefficient
vector representing $p$ in $\cP(Q)$. We claim
that under these assumptions,
\begin{equation}\label{eq:mixedembedding}
 \sum_Q\|C_Qc_Q(f)\|^2
 \le C_n B^2\|f\|_{2,\sigma}^2.
\end{equation}

Recall that if $S$ is a far cube, all its
subcubes are far cubes, since for $Q\subseteq S$,
$$
 \inf_Q t\ge\inf_S t>\ell(S)\ge\ell(Q).
$$
We first apply Lemma~\ref{matemb} with the space
$\cP_n(u)$ on the whole tree, keeping the maps
$C_Q$ on the near cubes and replacing them by
zero on the far cubes. For a near cube $S$
and a polynomial $p\in\cP_n(u)$, we have the
testing condition in Lemma~\ref{matemb} by
dropping the far cubes from the sum in our
hypothesis, while for a far cube $S$ there
is nothing to check. Thus
$$
 \sum_{Q\ {\rm near}}\|C_Qc_Q(f)\|^2
 \le C_nB^2\|f\|_{2,\sigma}^2.
$$

To estimate the sum over the far cubes,
let $\mathcal F$ be the collection of maximal
far cubes. Below each $F\in\mathcal F$ we now
have the same polynomial space $\cP_n(x)$
on every cube, and we can apply
Lemma~\ref{matemb} on the tree with top $F$
to the function $f\one_F$. In fact, for
$Q\subseteq F$ the projections of $f$ and
$f\one_F$ agree in $L^2(\sigma|_Q)$, so that
$C_Qc_Q(f\one_F)=C_Qc_Q(f)$. Summing the
resulting estimates over the disjoint cubes
$F$, we get
$$
 \sum_{Q\ {\rm far}}\|C_Qc_Q(f)\|^2
 \le C_nB^2\sum_{F\in\mathcal F}\int_F|f|^2\,d\sigma
 \le C_nB^2\|f\|_{2,\sigma}^2,
$$
which, together with the estimate on the near
cubes, proves \eqref{eq:mixedembedding}.

\subsection{The integral outside the cube}

In this subsection we prove the estimate
\begin{equation}\label{eq:outerpoly}
 \sum_{j=0}^m\sum_{\ell(Q)=p_j}
 \|B[Q]T(\one_{Q^c}h_j)\|_{2,w}^2
 \le C_h\mathcal A_2^{\,2}\|f\|_{2,\sigma}^2.
\end{equation}
Let $D_i=E_{i+1}-E_i$. Since $E_j\Pi_j=E_j$,
we have
$$
 \sum_{k=0}^K D_{j+k}\Pi_j f
 =E_{j+K+1}\Pi_j f-E_jf
 \longrightarrow h_j\quad\text{in }L^2(\sigma).
$$
Indeed, the convergence of the averages $E_i g$
to $g$ in $L^2(\sigma)$ follows first for
continuous functions of compact support, using
uniform continuity and the local finiteness of
$\sigma$, and then for general functions in
$L^2(\sigma)$ by density and the contractivity of the averages.

We claim that for each $k\ge0$,
\begin{equation}\label{eq:shift}
 \sum_{j=0}^m\|D_{j+k}\Pi_j f\|_{2,\sigma}^2
 \le C_n\|f\|_{2,\sigma}^2,
\end{equation}
where the constant is independent of $k$.
To prove this we use \eqref{eq:mixedembedding}
with the maps on cubes $Q$ of side length $p_j$
given by
$$
 c\mapsto\one_Q D_{j+k}(p\one_Q),
 \qquad p=V_Q^Tc.
$$
Of course, this map annihilates any vector $c$
for which $p=0$ $\sigma$-almost everywhere on
$Q$. If $\ell(S)=p_i$ and $p\in\cP(S)$,
then $p$ also belongs to $\cP(Q)$ for
$Q\subseteq S$. Since both partitions in
the difference $D_{j+k}$ are finer than the
partition at generation $j$, we have
$$
 \one_QD_{j+k}(p\one_Q)
 =\one_QD_{j+k}(p\one_S),
 \qquad Q\subseteq S,\quad\ell(Q)=p_j.
$$
Hence
\begin{align*}
 \sum_{j=i}^m\sum_{\substack{Q\subseteq S\\\ell(Q)=p_j}}
 \|\one_QD_{j+k}(p\one_Q)\|_{2,\sigma}^2
 &=\sum_{j=i}^m\|D_{j+k}(p\one_S)\|_{2,\sigma}^2
 \le\|p\one_S\|_{2,\sigma}^2,
\end{align*}
where we have used orthogonality in $j$.
On $Q$ the map sends $c_Q(f)$ to
$\one_QD_{j+k}\Pi_j f$.
Applying \eqref{eq:mixedembedding} to these
maps on each of the trees with tops of side
length $p_0$, and summing over the tops,
we obtain \eqref{eq:shift}.

We next make use of the cancellation of
$D_{j+k}\Pi_j f$ on cubes of generation
$j+k$. Fixing $j$ and $k$, let
$v=D_{j+k}\Pi_j f$, $s=2^{-k}p_j$, and denote
the kernel of $T$ by $\kappa$. For any cube
$Q$ of side length $p_j$, we write $Q^c$ as
the disjoint union of dyadic cubes $I$ of
side length $s$. Now if $x\in J$, where
$J$ is one of the cubes occurring in $B[Q]$,
then by \eqref{eq:good},
$|x-y|\ge Up_j$ for all $y\in I\subseteq Q^c$.
Using $\int_I v\,d\sigma=0$, we subtract from
$\kappa(x,y)$ the quantity
$$
 b_I(x)=
 \begin{cases}
 \kappa(x,c_I),& |x-c_I|>2\sqrt n\,s,\\
 0,& |x-c_I|\le2\sqrt n\,s.
 \end{cases}
$$
For the first case we use the difference
estimate in the second variable, since
$|y-c_I|\le|x-y|/2$, while for the second
case we simply use the size estimate and
the fact that $|x-y|\le3\sqrt n\,s$. Thus
in either case,
$$
 |\kappa(x,y)-b_I(x)|
 \le Cs|x-y|^{-n-1},\qquad y\in I.
$$
Here the subtraction of $b_I(x)$ is made
over the entire cube $I$. Note that since
$\kappa(x,y)=0$ for $|x-y|>b$, we need only
consider those cubes $I$ intersecting the
ball of radius $b+\sqrt n\,s$ centered at
$x$. We can now estimate the integral over
annuli, and letting $R_l=2^lUp_j$ we get
\begin{align*}
 |T(\one_{Q^c}v)(x)|
 &\le Cs\int_{|x-y|\ge Up_j}
 |x-y|^{-n-1}|v(y)|\,d\sigma(y)
 \le C\sum_{l\ge0}\frac{s}{R_l}A_{R_l}|v|(x).
\end{align*}
In particular, the right hand side is
independent of the choice of $Q$. Hence,
using that $B_J$ is a contraction on
$L^2(w|_J)$ and that the cubes $J$ of side
length $a_j$ are disjoint, we obtain from
\eqref{eq:ann},
$$
 \left(\sum_{\ell(Q)=p_j}
 \|B[Q]T(\one_{Q^c}v)\|_{2,w}^2\right)^{1/2}
 \le C\mathcal A_2\sum_{l\ge0}
 \frac{s}{R_l}\|v\|_{2,\sigma}
 \le C\mathcal A_2 U^{-1}2^{-k}\|v\|_{2,\sigma}.
$$

It remains to sum this estimate in $j$ and
$k$. To justify doing so, we recall that
$T$ is already bounded for fixed truncation
parameters. Thus for any $v\in L^2(\sigma)$
we have, by writing
$\one_{Q^c}v=v-\one_Qv$ and using orthogonality,
\begin{align*}
 \sum_{\ell(Q)=p_j}
 \|B[Q]T(\one_{Q^c}v)\|_{2,w}^2
 &\le2\|Tv\|_{2,w}^2+
 2\sum_{\ell(Q)=p_j}\|T(\one_Qv)\|_{2,w}^2
 \le4\|T\|^2\|v\|_{2,\sigma}^2.
\end{align*}
Since the sum in $j$ is finite, we may
therefore substitute the expansion
$h_j=\sum_{k\ge0}D_{j+k}\Pi_j f$ in the
left hand side of \eqref{eq:outerpoly}.
By the triangle inequality and the
preceding estimates, the square root of
that sum is at most
$$
 C\mathcal A_2 U^{-1}\sum_{k\ge0}2^{-k}
 \left(\sum_{j=0}^m
 \|D_{j+k}\Pi_j f\|_{2,\sigma}^2\right)^{1/2}
 \le C_h\mathcal A_2\|f\|_{2,\sigma},
$$
where in the last inequality we have
used \eqref{eq:shift}. This proves
\eqref{eq:outerpoly}.

\subsection{The integral over the cube}

We are left with the estimate of the integral
of $h_j$ over $Q$ itself. For this we use
\eqref{eq:mixedembedding} with the maps
$$
 C_Qc=B[Q]T\big(\one_Q(p-\av{p}_Q^\sigma)\big),
 \qquad p=V_Q^Tc.
$$
The condition that $C_Qc=0$ when $p=0$
$\sigma$-almost everywhere on $Q$ is
clearly satisfied.

To obtain the testing estimate for these
maps, fix a cube $S$ and a polynomial
$p\in\cP(S)$, and take $f=p\one_S$. By the
nesting property of the polynomial spaces
we have $\Pi_j f=f$ for all $j$ with
$p_j\le\ell(S)$. Hence for $Q\subseteq S$
of side length $p_j$,
$$
 C_Qc_Q(p)
 =B[Q]Tf-B[Q]TE_jf-B[Q]T(\one_{Q^c}h_j).
$$
Now by orthogonality,
$$
 \begin{aligned}
 \sum_{Q\subseteq S}\|B[Q]Tf\|_{2,w}^2
 &\le\|Tf\|_{2,w}^2,\\
 \sum_{Q\subseteq S}\|B[Q]TE_{j(Q)}f\|_{2,w}^2
 &\le\left\|\sum_{j=0}^mB_jTE_jf\right\|_{2,w}^2,
 \end{aligned}
$$
where $\ell(Q)=p_{j(Q)}$. For the latter sum
we apply \eqref{eq:scalar}, and for the sum
involving the integrals of $h_j$ over $Q^c$
we apply \eqref{eq:outerpoly}. Thus
\begin{align*}
 \sum_{Q\subseteq S}\|C_Qc_Q(p)\|_{2,w}^2
 &\le3\|Tf\|_{2,w}^2+
 C_h(\mathcal A_2+\mathfrak t)^2\|f\|_{2,\sigma}^2
 \le C_h\cB^2\|p\one_S\|_{2,\sigma}^2,
\end{align*}
where the last inequality follows from the
polynomial testing condition on $p\one_S$,
since
$\|T(p\one_S)\|_{2,w}\le B_T\|p\one_S\|_{2,\sigma}$.

Having verified the hypothesis of
\eqref{eq:mixedembedding}, we apply it to
$f\one_O$ on each of the trees with top $O$
and then sum the resulting estimates over
$O$. We thus obtain for arbitrary
$f\in L^2(\sigma)$,
$$
 \sum_Q\|C_Qc_Q(f)\|_{2,w}^2
 \le C_h\cB^2\|f\|_{2,\sigma}^2.
$$
Finally, since $E_j\Pi_j=E_j$,
$$
 B[Q]T\Pi_jf
 =B[Q]TE_jf+C_Qc_Q(f)+B[Q]T(\one_{Q^c}h_j)
 \qquad(\ell(Q)=p_j),
$$
and consequently by orthogonality,
\begin{align*}
 \left\|\sum_{j=0}^mB_jT\Pi_jf\right\|_{2,w}^2
 &=\sum_{j=0}^m\sum_{\ell(Q)=p_j}
 \|B[Q]T\Pi_jf\|_{2,w}^2\\
 &\le3\left\|\sum_{j=0}^mB_jTE_jf\right\|_{2,w}^2
 +3\sum_Q\|C_Qc_Q(f)\|_{2,w}^2+3\sum_{j=0}^m\sum_{\ell(Q)=p_j}
 \|B[Q]T(\one_{Q^c}h_j)\|_{2,w}^2\\
 &\le C_h\cB^2\|f\|_{2,\sigma}^2.
\end{align*}
This proves \eqref{eq:matrix} and completes
the proof of Proposition~\ref{orderprop}.
\section{Proof of Theorem~\ref{abstract}}\label{absorb}
\subsection{The choice of the two grids}
For fixed $0<a<b<\infty$, by the size estimate and \eqref{eq:ann},
$$
 N_T:=\|T\|_{L^2(\sigma)\to L^2(w)}
 \le C\mathcal A_2\big(1+\log(b/a)\big)<\infty .
$$
It suffices to prove that $N_T\le C_h\cB+2\sqrt{\delta_h}\,N_T$, with
$\delta_h\to0$ as $h\to\infty$. The second term comes from the contribution of the bad
cubes. In the sum over good cubes, if the two cubes are
of comparable size, we will use either the polynomial
testing condition or cancellation, depending on the
distance between the cubes. The sums in which one cube
is much smaller than the other will be estimated using
Proposition~\ref{orderprop}.

Let $f$ and $g$ be bounded functions of compact support,
and take $p_0$ larger than the diameters of the supports
of $f$ and $g$. The two dyadic grids that we use are
obtained by translating the cubes
$$
 \xi+p_i\big(m+[0,1)^n\big),\qquad m\in\mathbb Z^n,
 \qquad p_i=2^{-i}p_0,\quad i\ge0,
$$
in the coordinate system in which we have the testing
conditions. More precisely, we choose $\xi_\sigma$ and
$\xi_w$ independently and uniformly in $[0,p_0)^n$.
Since for each $x\in\R^n$ the set of translations for
which $x$ belongs to the boundary of a dyadic cube
has Lebesgue measure zero, it follows from Fubini's
theorem, applied on bounded balls, that for almost all
choices of the translations all cube boundaries have
both $\sigma$-measure and $w$-measure zero.

For $I\in\cD^\sigma$ with $\ell(I)=p_i$, let
$$
 \Delta_I f=\one_I(\Pi_{i+1}-\Pi_i)f.
$$
We use the analogous notation for the projections of
$g$ with respect to $\cD^w$. Recall that multiplication
by $\one_I$ commutes with $\Pi_i$ and $\Pi_{i+1}$, and
that $\cP(I)\subseteq\cP(C)$ for each child $C$ of $I$.
Thus $\Pi_i\Pi_{i+1}=\Pi_{i+1}\Pi_i=\Pi_i$, and
$\Delta_I$ is the orthogonal projection onto the space
of functions supported on $I$, orthogonal to
$\cP(I)$ in $L^2(\sigma|_I)$, and whose restriction
to each child $C$ of $I$ belongs to $\cP(C)$.
In particular, if $I'\subsetneq I$, then
$\Delta_I f$ agrees on $I'$ with a polynomial in
$\cP(I')$, so that $\Delta_{I'}\Delta_I f=0$.
If $I$ and $I'$ are disjoint, the orthogonality
follows from the supports.

We briefly mention a measurability issue concerning
these projections. For fixed $i$ and $m$, the infimum
of $t$ over the corresponding cube is a Lipschitz
function of the translation $\xi$, and hence the sets
of translations for which the cube is near or far
are measurable. In either case the entries of the
matrix $M_I$ and the vector $u_I$ in
Lemma~\ref{matemb} are measurable by Fubini's theorem.
Since $u_I\in\ran M_I$, we may choose as the
coefficient vector of the projection
$$
 M_I^\dagger u_I
 =\lim_{\varepsilon\downarrow0}
 (M_I+\varepsilon\operatorname{Id})^{-1}u_I.
$$
This gives the required measurability regardless of
the rank of $M_I$. Moreover, for fixed $N$, only
finitely many pairs $(i,m)$ with $0\le i\le N$
correspond to cubes which can meet the support of
either $f$ or $g$ as the translations vary in
$[0,p_0)^n$. The distances in \eqref{eq:good}
are also measurable as functions of the two
translations. Thus the pairings considered below
are measurable.

Fix $N\ge1$ and consider the projections
$\Delta_I$ and $\Delta_J$ at generations
$0\le i<N$. We say that a cube in either grid
of generation $i\ge h$ is good if
\eqref{eq:good} holds with respect to the other
grid, with $j=i-h$ and $0\le k\le j$.
We regard all cubes of generations $i<h$ as
good, and call the remaining cubes bad.

To estimate the probability that a given cube
of generation $i\ge h$ is bad, we fix the grid
to which the cube belongs and choose a translation
of the other grid. Since the translation in each
coordinate is uniform modulo $p_k$, the probability
that the cube is within distance
$Up_j^\gamma p_k^{1-\gamma}$ of the boundary
of a cube of side length $p_k$ in a given
coordinate is at most
$$
 \frac{2^{-h}p_j+2Up_j^\gamma p_k^{1-\gamma}}{p_k}.
$$
Summing over the coordinates and over $0\le k\le j$,
we see that the probability that the cube is
bad is bounded by
$$
 n\sum_{k=0}^j
 \left(2^{-h}\frac{p_j}{p_k}
 +2U\left(\frac{p_j}{p_k}\right)^\gamma\right)
 \le2n\cdot2^{-h}+\frac{2nU}{1-2^{-\gamma}}
 =:\delta_h.
$$

We now write $\Pi_N f=\Pi_0 f+f^o+f^b$, where
$f^o$ and $f^b$ denote the sums of $\Delta_I f$
over the good and bad cubes, respectively,
and similarly for $g$. With $\xi_\sigma$ fixed
we have by orthogonality,
\begin{align*}
 \mathbb E_{\xi_w}\|f^b\|_{2,\sigma}^2
 &=\sum_{i=0}^{N-1}\sum_{\ell(I)=p_i}
 \mathbb P_{\xi_w}\{I\text{ is bad}\}
 \|\Delta_I f\|_{2,\sigma}^2
 \le\delta_h\|f\|_{2,\sigma}^2,
\end{align*}
and in the same way, with $\xi_w$ fixed,
$$
 \mathbb E_{\xi_\sigma}\|g^b\|_{2,w}^2
 \le\delta_h\|g\|_{2,w}^2.
$$
Let $f'=\Pi_0 f+f^o$ and $g'=\Pi_0g+g^o$.
Of course, $\|f'\|_{2,\sigma}\le\|f\|_{2,\sigma}$
and $\|g'\|_{2,w}\le\|g\|_{2,w}$. Writing
$$
 \av{T\Pi_N f,\Pi_N g}_w-\av{Tf',g'}_w
 =\av{Tf^b,\Pi_Ng}_w+\av{Tf',g^b}_w,
$$
we then obtain by Cauchy--Schwarz,
\begin{align*}
 \mathbb E\big|\av{T\Pi_N f,\Pi_N g}_w
 -\av{Tf',g'}_w\big|
 &\le N_T\left(
 (\mathbb E\|f^b\|_{2,\sigma}^2)^{1/2}\|g\|_{2,w}
 +\|f\|_{2,\sigma}
 (\mathbb E\|g^b\|_{2,w}^2)^{1/2}\right)\\
 &\le2\sqrt{\delta_h}N_T
 \|f\|_{2,\sigma}\|g\|_{2,w}.
\end{align*}

For the terms involving the projections $\Pi_0 f$
and $\Pi_0 g$, recall that by the choice of $p_0$
the support of each function meets at most $C_n$
cubes of side length $p_0$. Since on each such
cube $O$ the function $\Pi_0 f$ agrees with a
polynomial in $\cP(O)$, the polynomial testing
condition gives
$$
 \|T\Pi_0 f\|_{2,w}
 \le B_T\sum_{O:\,\ell(O)=p_0}
 \|\one_O\Pi_0 f\|_{2,\sigma}
 \le C_nB_T\|f\|_{2,\sigma}.
$$
Similarly, by the dual polynomial testing
condition we get
$\|T^*\Pi_0g\|_{2,\sigma}\le C_nB_{T^*}\|g\|_{2,w}$.
Hence
\begin{align*}
 \big|\av{Tf',g'}_w-\av{Tf^o,g^o}_w\big|
 &\le\|T\Pi_0f\|_{2,w}\|g'\|_{2,w}
 +\|f^o\|_{2,\sigma}\|T^*\Pi_0g\|_{2,\sigma}
 \le C\cB\|f\|_{2,\sigma}\|g\|_{2,w}.
\end{align*}

\subsection{Comparable side lengths}

For convenience we write $u_I=\Delta_I f^o$
and $v_J=\Delta_J g^o$. We first consider
the sum over pairs of cubes $I,J$ with
$\ell(I)=p_i$, $\ell(J)=p_j$ and $|i-j|\le h$.
Let $s=\max(p_i,p_j)$ and consider those pairs
for which $\dist(I,J)\le10\sqrt n\,s$.

In this case we can simply use the polynomial
testing condition on the children of $I$,
since $u_I$ agrees on each child $C$ of $I$
with a polynomial in $\cP(C)$. Thus
$$
 |\av{Tu_I,v_J}_w|
 \le B_T\sum_{C\in\ch(I)}
 \|\one_Cu_I\|_{2,\sigma}\|v_J\|_{2,w}
 \le C_nB_T\|u_I\|_{2,\sigma}\|v_J\|_{2,w}.
$$
Note that in this estimate we do not require
the cubes $I$ and $J$ to be disjoint.

For each fixed $i-j$, there are at most $C_h$
cubes $J$ corresponding to a given cube $I$,
and similarly with $I$ and $J$ interchanged.
Indeed, all such cubes are disjoint, have side
length at least $2^{-h}s$, and are contained
in a ball of radius $12\sqrt n\,s$. Denoting
by $\mathcal E$ the collection of pairs
under consideration for a fixed difference
$i-j$, we obtain by Cauchy--Schwarz and
orthogonality,
\begin{align*}
 \sum_{(I,J)\in\mathcal E}|\av{Tu_I,v_J}_w|
 &\le C B_T
 \left(\sum_{(I,J)\in\mathcal E}
 \|u_I\|_{2,\sigma}^2\right)^{1/2}
 \left(\sum_{(I,J)\in\mathcal E}
 \|v_J\|_{2,w}^2\right)^{1/2}
 \le C_h B_T\|f\|_{2,\sigma}\|g\|_{2,w}.
\end{align*}

Consider next the pairs with
$\dist(I,J)>10\sqrt n\,s$, and group them
according to
$$
 2^l s\le\dist(I,J)<2^{l+1}s,\qquad l\ge3.
$$
By the cancellation of $u_I$ on $I$, we
may subtract $k(x,c_I)$ from the kernel.
For $x\in J$ and $y\in I$ we have
$$
 |k(x,y)-k(x,c_I)|
 \le C\ell(I)|x-y|^{-n-1}
 \le C2^{-l}|x-y|^{-n}.
$$
Moreover, since
$$
 2^l s\le|x-y|<2^{l+1}s+2\sqrt n\,s
 <2^{l+2}s,
$$
where in the last inequality we used
$2^{l+1}>10\sqrt n$, it follows that
only two annuli are needed in estimating
the integral by \eqref{eq:ann}. Let
$$
 U_i=\sum_{\ell(I)=p_i}|u_I|,\qquad
 V_j=\sum_{\ell(J)=p_j}|v_J|.
$$
For fixed $i,j,l$, the sum of the absolute
values of the pairings over these pairs
$(I,J)$ is thus bounded by
$$
 C2^{-l}\sum_{q=l}^{l+1}
 \av{A_{2^q s}U_i,V_j}_w
 \le C\mathcal A_2\,2^{-l}
 \|U_i\|_{2,\sigma}\|V_j\|_{2,w}.
$$

Since the cubes of a given generation are
disjoint and the projections on all the
cubes are mutually orthogonal, we have
$$
 \sum_i\|U_i\|_{2,\sigma}^2
 =\sum_I\|u_I\|_{2,\sigma}^2
 \le\|f\|_{2,\sigma}^2,\qquad
 \sum_j\|V_j\|_{2,w}^2
 =\sum_J\|v_J\|_{2,w}^2
 \le\|g\|_{2,w}^2.
$$
Hence for each $q$ with $|q|\le h$,
$$
 \sum_{i-j=q}\|U_i\|_{2,\sigma}\|V_j\|_{2,w}
 \le\|f\|_{2,\sigma}\|g\|_{2,w}.
$$
Summing first over $l$ and then over the
$2h+1$ possible values of $i-j$, and adding
the estimate for the pairs with
$\dist(I,J)\le10\sqrt n\,s$, we finally get
$$
 \sum_{|i-j|\le h}
 \sum_{\ell(I)=p_i,\,\ell(J)=p_j}
 |\av{Tu_I,v_J}_w|
 \le C_h(B_T+\mathcal A_2)
 \|f\|_{2,\sigma}\|g\|_{2,w}.
$$

\subsection{The two remaining sums}

We turn now to the sum over pairs of cubes
with $\ell(I)\ge2^{h+1}\ell(J)$.
For each good cube $J\in\cD^w$ of side
length $2^{-h}p_j$, take $B_J=\Delta_J$.
By the definition of the good cubes, these
cubes satisfy \eqref{eq:good}, and the
projections $B_J$ have all the properties
assumed in Proposition~\ref{orderprop}.

Recall that $v_J=0$ if $J$ is bad. Thus
for a fixed good cube $J$ of side length
$2^{-h}p_j$, we need to sum over all cubes
$I\in\cD^\sigma$ with $\ell(I)\ge2p_j$.
Since there is no restriction on the
position of $I$ relative to $J$ in this
sum, we have
$$
 \sum_{\ell(I)\ge2p_j}u_I
 =\sum_{i=0}^{j-1}(\Pi_{i+1}-\Pi_i)f^o
 =\Pi_j f^o,
$$
where we have used $\Pi_0 f^o=0$. For
$j=0$ the sum is empty and the last
expression is zero as well. Thus on
summing over the good cubes $J$ of side
length $2^{-h}p_j$, we get
$$
 \av{T\Pi_j f^o,B_jg^o}_w
 =\av{B_jT\Pi_j f^o,g^o}_w.
$$
Consequently, if $N>h$, it follows from
\eqref{eq:matrix}, applied with $m=N-h-1$,
that
\begin{align*}
 \left|\sum_{\ell(I)\ge2^{h+1}\ell(J)}
 \av{Tu_I,v_J}_w\right|
 &=\left|\left\langle
 \sum_{j=0}^{N-h-1}B_jT\Pi_j f^o,g^o
 \right\rangle_w\right|
 \le C_h\cB\|f^o\|_{2,\sigma}\|g^o\|_{2,w}
 \le C_h\cB\|f\|_{2,\sigma}\|g\|_{2,w}.
\end{align*}
If $N\le h$ there are no such pairs of
cubes.

The estimate of the sum with
$\ell(J)\ge2^{h+1}\ell(I)$ follows by
interchanging the roles of the two grids
and the two measures, and applying
Proposition~\ref{orderprop} to the adjoint.
Indeed, denoting by $\Pi_j^w$ the polynomial
projection with respect to $\cD^w$ at
generation $j$, and by $\widetilde B_j$
the sum of the projections on the good
cubes $I\in\cD^\sigma$ of side length
$2^{-h}p_j$, we get for $N>h$,
\begin{align*}
 \left|\sum_{\ell(J)\ge2^{h+1}\ell(I)}
 \av{Tu_I,v_J}_w\right|
 &=\left|\left\langle
 \sum_{j=0}^{N-h-1}\widetilde B_j
 T^*\Pi_j^w g^o,f^o
 \right\rangle_\sigma\right|
 \le C_h\cB\|f\|_{2,\sigma}\|g\|_{2,w}.
\end{align*}
Here we have used that the kernel of
$T^*$ satisfies the same hypotheses as
that of $T$, and that the quantity $\cB$
is unchanged upon interchanging $T$
and $T^*$.

Note that all the estimates for the good
cubes above hold for each fixed choice
of the two grids for which the boundaries
have measure zero. There is thus no
difficulty arising from the fact that
$f^o$ and $g^o$ depend on both translations.
\subsection{Passage to the limit}
The estimates for the top cubes and the good and bad differences
together give
$$
 \mathbb E\big|\av{T\Pi_N f,\Pi_N g}_w\big|
 \le (C_h\cB+2\sqrt{\delta_h}N_T)\|f\|_{2,\sigma}\|g\|_{2,w}.
$$
For $\phi\in C_c(\R^n)$ with modulus of continuity $\omega_\phi$,
we compare the best approximation on each cube with the average.
Since our spaces contain the constants,
$$
 \|\Pi_N\phi-\phi\|_{2,\sigma}
 \le\|E_N\phi-\phi\|_{2,\sigma}
 \le\omega_\phi(\sqrt n\,p_N)\,
   \sigma\big(\{x:\dist(x,\supp\phi)\le\sqrt n\,p_N\}\big)^{1/2}.
$$
Local finiteness bounds the last factor uniformly in the translation.
By density and the estimate
$\|\Pi_Nf-f\|_{2,\sigma}\le2\|f-\phi\|_{2,\sigma}+\|\Pi_N\phi-\phi\|_{2,\sigma}$
we deduce convergence in $L^2(\sigma)$ uniformly in the translation.
With $w$ in place of $\sigma$ the same holds for $g$.
Since $N_T$ is finite for fixed $a,b$,
\begin{align*}
 \big|\av{T\Pi_N f,\Pi_N g}_w-\av{Tf,g}_w\big|
 &\le N_T\big(\|\Pi_N f-f\|_{2,\sigma}\|g\|_{2,w}
       +\|f\|_{2,\sigma}\|\Pi_N g-g\|_{2,w}\big)
 \longrightarrow 0
\end{align*}
uniformly in both translations. By passage to the limit in expectation
and density of bounded functions of compact support,
$$
 N_T\le C_h \cB +2\sqrt{\delta_h}N_T .
$$
Finally we choose $h\ge10$ so that $2^{h/2}\ge4C_0$ and
$2\sqrt{\delta_h}<1/2$. As $\gamma>0$ and $U=2^{-h/2}$, the choice
depends only on $n,C_0$. Absorbing the last term yields
$$
 N_T\le (1-2\sqrt{\delta_h})^{-1}C_h\cB\le 2C_h\cB .
$$
This completes the proof of Theorem~\ref{abstract}.

\section{Induction on the dimension of a semialgebraic set}\label{induction}

We return to the vector kernel $K_\tau$ and the testing axes of Section~1,
with $\chi$ smooth, nondecreasing, zero on $[0,1]$ and one on
$[2,\infty)$. We assume
$\mathcal T<\infty$, so that $\mathcal A_2<\infty$ by Lemma~\ref{tails}.

For the polynomial tests we first integrate where $|x-y|$ is at
least a small multiple of the distance from $x$ to a given set.
For a nonnegative Borel function $\lambda$ on $\R^n$ and $r=|x-y|>0$, let
$$
 m_\lambda(x,y)=\chi\left(\frac{r}{\theta\lambda(x)}\right),
 \qquad
 T_{\sigma,\lambda}^\tau f(x)
     =\int m_\lambda(x,y)K_\tau(x-y)f(y)\,d\sigma(y).
$$
We set $m_\lambda(x,y)=1$ if $\lambda(x)=0$ and $x\ne y$, and take
the kernel to be zero at $x=y$. Our choice of $\theta$ will depend only
on $n$. For $0<\theta_1\le\theta_2\le 1/1000$ the kernels at
$\theta_1$ and $\theta_2$ differ by at most
$$
 r^{-n}\one_{\{0<\theta_1\lambda(x)\le r\le2\theta_2\lambda(x)\}} .
$$
Thus for $2$-Lipschitz $\lambda$ the difference has operator norm
at most $C_{n,\theta_1}\mathcal A_2$ by \eqref{eq:variable}.

By a semialgebraic family in $\R^n$ we mean the fibers
$S_\xi=\{x:(\xi,x)\in\mathcal S\}$ of a fixed semialgebraic set
$\mathcal S\subseteq\R^p\times\R^n$, with $\xi$ ranging over a
semialgebraic set. An example is the family of zero sets of real
polynomials of degree at most $n$, indexed by their coefficients.
The dimension of a nonempty semialgebraic set is the maximal cell
dimension in a $C^{n+2}$ cell decomposition. We recall the properties
we need in Section~\ref{patch}.

\begin{proposition}\label{ind}
Let $0\le d\le n-1$ and let $S$ vary in a fixed semialgebraic family
of nonempty closed sets of dimension at most $d$ in $\R^n$. With
$\lambda_S(x)=\dist(x,S)$, we have for every $f\in L^2(\sigma)$,
\begin{equation}\label{eq:ind}
 \sup_{0<a<b<\infty}\|T_{\sigma,\lambda_S}^{(a,b)} f\|_{2,w}
 \le C(\mathcal T+\mathcal A_2)\|f\|_{2,\sigma}.
\end{equation}
This holds also with the two measures interchanged. The constant
may depend on the family and is uniform in its parameters.
\end{proposition}

\subsection{The induction and the truncation parameters}
We prove the two estimates simultaneously by induction. For $1\le d<n$, assume
\eqref{eq:ind} for every fixed family of sets of dimension at most
$d-1$. We apply this hypothesis to a
closed subset $B$ of a smooth graph in Lemma~\ref{signed} and a
closed subset $E$ of $S$ in Section~\ref{patch}, each of dimension
at most $d-1$. This gives, respectively,
\begin{align*}
 \|T_{\sigma,\lambda_B}^\tau(q\one_D)\|_{2,w}
       &\le C(\mathcal T+\mathcal A_2)\|q\one_D\|_{2,\sigma},\\
 \|T_{\sigma,\lambda_E}^\tau f\|_{2,w}
       &\le C(\mathcal T+\mathcal A_2)\|f\|_{2,\sigma}.
\end{align*}
Here $q$ is a polynomial in the horizontal variables. We apply
\eqref{eq:ind} to $f=q\one_D$ on $\R^n$, with both measures still
on $\R^n$.

With $L$ as in \eqref{eq:graph} below, we indicate how the upper
truncation parameter $b$ enters the proof.
\begin{enumerate}
\item Lemma~\ref{signed} gives \eqref{eq:maskedtest} for all
$0<a<b<\infty$ using only the slope bound in \eqref{eq:graph}.
\item In Section~\ref{pos} we take $q=1$ and $b=48\sqrt n\,L$ in
\eqref{eq:maskedtest}. By taking the normal component and using
\eqref{eq:sourceheight}, we deduce \eqref{eq:normaltest}. Both
testing conditions enter the proof of Proposition~\ref{prop:positive}.
\item In Section~\ref{model} we take $0<a<b\le L$.
By Proposition~\ref{prop:positive} and \eqref{eq:model}, the tests
for $k_\tau$ on near cubes follow from Lemma~\ref{signed}, and those
on far cubes from the two tail estimates. Theorem~\ref{abstract}
applied to $k_\tau$ then gives \eqref{eq:graphnorm}.
\end{enumerate}
In Section~\ref{patch} we use \eqref{eq:graphnorm} with $b_i\le L_i$
on each graph to prove \eqref{eq:ind} for arbitrary $0<a<b<\infty$.
When $d=n$ we use only Lemma~\ref{signed} with $t=0$. Thus we need
the sum $\sum_{j\ge0}2^{(d-n)j}$ in Section~\ref{pos} only for $d<n$.

\proofstep{The case $d=0$.}
By cell decomposition, taking the parameters first, $\#S\le N$ with
$N$ depending only on the family \cite[4.2 and 4.4]{DM}. For
$x$ fixed, choose a nearest point $z\in S$. If
$m_{\lambda_S}(x,y)\ne0$ and $r>0$, then
$$
 |x-z|\le r/\theta,\qquad |y-z|\le(1+\theta^{-1})r .
$$
Thus
$$
 |m_{\lambda_S}(x,y)K_\tau(x-y)|
 \le(1+\theta^{-1})^n\sum_{z\in S} L_z(x,y).
$$
Lemma~\ref{rad} now bounds both norms by $C_{n,\theta}N\mathcal A_2$.

For $n=1$ this proves Proposition~\ref{ind}, and we
can apply Lemma~\ref{signed} with $d=n=1$ and $t=0$ directly in
Section~\ref{conclusion}. Thus Sections~\ref{pos}--\ref{patch} are
needed only for $n\ge2$.

\subsection{The graph and the testing cubes}
For $1\le d<n$ we assume the induction hypothesis. In
orthonormal coordinates $x=(u_x,v_x)\in\R^d\times\R^{n-d}$ we write
$\Phi(u)=(u,\varphi(u))$ and $\Gamma=\Phi(\R^d)$, where $\varphi$
ranges over a fixed semialgebraic family of $C^{n+1}$ maps satisfying,
for some $L>0$,
\begin{equation}\label{eq:graph}
 \|D\varphi\|_\infty\le\epsilon_n:=\frac{1}{10\sqrt n},\qquad
 \|D^j\varphi\|_\infty\le C_j L^{1-j}\quad(2\le j\le n+1).
\end{equation}
We fix $C_j$ but allow the coordinates to vary. Writing
$h_x=v_x-\varphi(u_x)$ and $t_x=t(x)=|h_x|$, we see that
$$
 |t_x-t_y|\le |v_x-v_y|+\epsilon_n |u_x-u_y|\le2|x-y|,
 \qquad
 \lambda_\Gamma(x)\le t_x\le2\lambda_\Gamma(x).
$$
Indeed, $|x-\Phi(u_x)|=t_x$, and $t$ is $2$-Lipschitz and
vanishes on $\Gamma$. In Section~\ref{model} we show that
\begin{equation}\label{eq:graphnorm}
 \|T_{\sigma,t}^\tau f\|_{2,w}\le C(\mathcal T+\mathcal A_2)\|f\|_{2,\sigma},
 \qquad 0<a<b\le L .
\end{equation}
Here $C$ may depend on the family and the constants $C_j$.

For the induction we need polynomial testing cubes whose face
hyperplanes meet $\Gamma$ in dimension $d-1$. Let $e=(e_1,0)$ be
the first horizontal unit vector. In the $(u,v)$ coordinates we
choose $n^{-1/2}(1,\ldots,1)^T$ as the first column of an orthogonal
matrix. Its rows $\nu_1,\ldots,\nu_n$ give an orthonormal basis with
$\nu_i\cdot e=1/\sqrt n$. We call cubes with sides parallel to these
vectors transverse. For each face hyperplane
$F=\{x:\nu_i\cdot x=c\}$ the slope bound gives
$$
 \frac{d}{ds}\big(\nu_i\cdot\Phi(u+se_1)-c\big)
       \ge n^{-1/2}-\epsilon_n\ge(2\sqrt n)^{-1}.
$$
Thus $s\mapsto\nu_i\cdot\Phi(u+se_1)-c$ increases strictly from
$-\infty$ to $+\infty$ with a unique zero for fixed values of
the other $d-1$ coordinates. By the implicit function theorem,
$\dim(\Gamma\cap F)=d-1$. Starting at $u_x$, we can estimate the
zero $s_0$ by
$$
 |s_0|\le2\sqrt n\,|\nu_i\cdot\Phi(u_x)-c|
       \le2\sqrt n\big(t_x+\dist(x,F)\big).
$$
As $\Phi$ is $2$-Lipschitz,
\begin{equation}\label{eq:face}
 \dist(x,\Gamma\cap F)\le t_x+2|s_0|
 \le C_{\rm face}\big(t_x+\dist(x,F)\big).
\end{equation}
Taking $C_{\rm face}=1+4\sqrt n$ in \eqref{eq:face}, we put
$M=4C_{\rm face}+8$, $c_n=1/(4C_{\rm face})$ and fix
$$
 0<\theta=\min\{2^{-14},(32M)^{-1},c_n/(400n)\}.
$$
This ensures that $2M\theta<1/8$, $200n\theta<c_n$ and
$32\theta\le1/8$ for all $d$, including dimension zero.

\subsection{Polynomial tests deduced from the induction hypothesis}

In what follows $\Phi(u)=(u,\varphi(u))$ is defined on all of
$\R^d$ and $t(x)=|v_x-\varphi(u_x)|$. Such maps $\Phi$ arise by
extending the local graphs in Section~\ref{sec:decomposition}.

The cube $D$ below need not have the axes defining $T_0$ and
$T_0^*$. We use the face hyperplanes of $D$ to reduce the proof
to tests on indicators of cubes with the original axes.

\begin{lemma}\label{signed}
Let $D$ be a transverse cube and $q$ a real polynomial of degree at
most $n$ in $d$ variables. Then for all $0<a<b<\infty$,
\begin{equation}\label{eq:maskedtest}
 \|T_{\sigma,t}^\tau(q(u)\one_D)\|_{2,w}
 \le C(\mathcal T+\mathcal A_2)\|q(u)\one_D\|_{2,\sigma}.
\end{equation}
The same inequality holds with $w$ and $\sigma$ interchanged.
For $d<n$, $C$ may depend on the semialgebraic family of graphs,
but is uniform in the graph parameters, the coordinates, $D,q,a,b$
and $L$. We use only the slope bound in \eqref{eq:graph}.

Under the induction hypothesis in dimension $n-1$, the two
estimates also hold for $d=n$, where we take $\Phi$ to be the
identity, $t=0$, and $D$ to be a cube with the original axes.
In this case the constant $C$ depends only on $n$ and $\chi$.
\end{lemma}

\begin{proof}
We may assume that $q\not\equiv0$. We divide the proof into
four steps.

\medskip
\noindent{\bf Step 1.}
Let
$$
 V=\{u:q(u)=0\}\cup
 \bigcup_{i:\,\partial_iq\not\equiv0}
 \{u:\partial_iq(u)=0\}.
$$
Let $\mathcal F(D)$ be the collection of the $2n$ hyperplanes
containing the faces of $D$. We put
$$
 B=\Phi(V)\cup\bigcup_{F\in\mathcal F(D)}(\Gamma\cap F),
 \qquad s(x)=\dist(x,B).
$$
Note that $V$ is the zero set of a nonzero polynomial.
Thus, if $V$ is nonempty, we have $\dim V\le d-1$.
Since $\varphi$ is continuous, $\Phi(V)$ is closed.
Moreover, the horizontal projection from $\Phi(V)$ onto $V$
is a semialgebraic bijection whose inverse is $\Phi$.
It follows that $\dim\Phi(V)=\dim V$. By the transversality
assumption on $D$, we also have
$$
 \dim(\Gamma\cap F)=d-1
$$
for every $F\in\mathcal F(D)$. Hence $B$ is a nonempty
closed set of dimension at most $d-1$.

For example, if $\Gamma=\{(u,0):u\in\R\}$ and
$q(u)=u-u_0$, then the contribution of the zero set of $q$
to $B$ is just the point $(u_0,0)$, rather than the line
$u=u_0$. The other points in $B$ come from the intersections
of $\Gamma$ with the hyperplanes in $\mathcal F(D)$.

We also note that the sets $B$ belong to a fixed semialgebraic
family. Indeed, the coefficients of $q$, the parameters
defining the graphs, the orthogonal matrices, and the centers
and side lengths of the cubes range over a semialgebraic set.
The condition $\partial_iq\equiv0$ can be expressed in terms
of finitely many equalities among the coefficients of $q$.

Since $B\subseteq\Gamma$, by \eqref{eq:face} and the fact that
$$
 |x-\Phi(u)|\le t_x+2|u_x-u|,
$$
we have
\begin{equation}\label{eq:separation}
 \begin{split}
 t_x&\le 2s(x),\\
 s(x)&\le C_{\rm face}
       \left(t_x+\min_{F\in\mathcal F(D)}\dist(x,F)\right),\\
 s(x)&\le t_x+2\dist(u_x,V).
 \end{split}
\end{equation}
Here and below we use the convention that
$\dist(u,\varnothing)=\infty$.

In the case $d=n$, we take
$$
 B=V\cup\bigcup_{F\in\mathcal F(D)}F.
$$
In this case $\dim B\le n-1$ and \eqref{eq:separation}
holds with $t_x=0$. Thus the following arguments also apply
to the case $d=n$.

Let $f=q(u)\one_D$. We write
$$
 T_{\sigma,t}^\tau f(x)
 =T_{\sigma,s}^\tau f(x)
 +\int (m_t(x,y)-m_s(x,y))
 K_\tau(x-y)f(y)\,d\sigma(y).
$$
Since $\dim B\le d-1$, by \eqref{eq:ind} we have
$$
 \|T_{\sigma,s}^\tau f\|_{2,w}
 \le C(\mathcal T+\mathcal A_2)\|f\|_{2,\sigma},
$$
where the constant is independent of $a,b$. It remains to
estimate the second term.

\medskip
\noindent{\bf Step 2.}
We first consider those $x$ for which $s(x)\le Mt_x$.
If $t_x=0$, then both cutoffs are equal to one for $r>0$.
If $t_x>0$, by \eqref{eq:separation} we have
$$
 \frac{t_x}{2}\le s(x)\le Mt_x.
$$
Thus $m_t(x,y)-m_s(x,y)$ can be nonzero only if
$$
 \frac{\theta t_x}{2}\le |x-y|\le 2M\theta t_x.
$$
Since $2M\theta<1/8$, applying \eqref{eq:variable} with
$\lambda=t$, we see that the $L^2(w)$ norm of this part
is bounded by
$$
 C\mathcal A_2\|f\|_{2,\sigma}.
$$

We now assume that $s(x)>Mt_x$. By \eqref{eq:separation},
$$
 \min_{F\in\mathcal F(D)}\dist(x,F)
 \ge (C_{\rm face}^{-1}-M^{-1})s(x)
$$
and
$$
 \dist(u_x,V)\ge\frac12(1-M^{-1})s(x).
$$
By our choice of $M$, it follows that
\begin{equation}\label{eq:interior}
 \min_{F\in\mathcal F(D)}\dist(x,F)\ge c_ns(x),
 \qquad
 \dist(u_x,V)\ge c_ns(x).
\end{equation}
We write
$$
 m_t-m_s=(1-m_s)-(1-m_t)
$$
and estimate these two terms separately. Note that both
terms vanish when $|x-y|\ge 2\theta s(x)$.
If $x\notin D$ and $y\in D$, then the line segment joining
$x$ and $y$ meets one of the hyperplanes in $\mathcal F(D)$.
By \eqref{eq:interior}, we have $|x-y|\ge c_ns(x)$.
Hence there is no contribution from $x\notin D$.

Let $\lambda=s$ or $t$. Since $1-m_\lambda$ vanishes
when $\lambda(x)=0$, we may assume that $\lambda(x)>0$.
For each dyadic number $l>0$, we partition $\R^n$ into
half-open cubes of side length $\theta l$ with the original
axes. We consider those cubes which meet the set
$$
 \{x\in D:s(x)>Mt_x,\ l\le\lambda(x)<2l\}.
$$
For each such cube, let $A$ be the concentric closed cube
of side length $16\theta l$, and let $E_A$ be the
intersection of the original half-open cube with the above
set. For each fixed $\lambda$, the sets $E_A$ are pairwise
disjoint.

For $x\in E_A$, we have
$$
 B(x,4\theta l)\subset A,\qquad
 \sup_{y\in A}|y-x|\le 9\sqrt n\,\theta l
$$
and
$$
 \sup_{y\in10\sqrt n\,A}|y-x|
 \le (80n+\sqrt n/2)\theta l.
$$
Since $l\le s(x)$ and $200n\theta<c_n$, by
\eqref{eq:interior} we have $A\subset D$. Moreover,
the projection of $10\sqrt n\,A$ onto the $u$ coordinates
does not meet $V$.

We next show that the cubes $A$ have bounded overlap.
For $x\in E_A$ and $y\in A$, we have
$$
 |\lambda(y)-\lambda(x)|
 \le18\sqrt n\,\theta l\le l/2.
$$
Since $l\le\lambda(x)<2l$, it follows that
$$
 \frac{\lambda(y)}{3}\le l\le2\lambda(y).
$$
Thus, for each fixed $y$, there are only a bounded number
of possible values of $l$. On the other hand, for each
fixed $l$, the centers of the cubes $A$ lie on a grid
of mesh $\theta l$ and $\ell(A)=16\theta l$.
This gives
$$
 \sum_A\one_A\le C_n\one_D.
$$
Note that this estimate also holds on the boundaries
of the cubes.

\medskip
\noindent{\bf Step 3.}
We claim that for each cube $A$ considered in Step~2,
\begin{equation}\label{eq:flatq}
 \sup_A|q(u)|+\ell(A)\sup_A|\nabla q(u)|
 \le C_n'\inf_A|q(u)|.
\end{equation}
The important point here is that the constant is
independent of the coefficients of $q$.

Let $\pi$ denote the horizontal projection and let
$u_*\in\pi A$ be such that
$$
 |q(u_*)|=\inf_{u\in\pi A}|q(u)|.
$$
Recall from Step~2 that $\pi(10\sqrt n\,A)$ does not
meet $V$. In particular, $q$ and each of its nonzero
first partial derivatives have constant sign on
$\pi(10\sqrt n\,A)$. For each $i$, we may therefore
choose $\varepsilon_i\in\{-1,1\}$ such that
$$
 \varepsilon_i\partial_i|q|\le0
$$
on $\pi(10\sqrt n\,A)$. If $\partial_iq\equiv0$,
we take either sign.

Consider the box
$$
 \mathcal R=
 \{u_*+\ell(A)(\varepsilon_1z_1,\ldots,\varepsilon_dz_d):
 0\le z_i\le1\}.
$$
We first note that $\mathcal R\subset\pi(10\sqrt n\,A)$.
Indeed, if $c_A$ is the center of $A$, then every point
in $\mathcal R$ is at distance at most
$$
 (\sqrt n/2+\sqrt d)\ell(A)
$$
from $\pi c_A$. On the other hand,
$\pi(10\sqrt n\,A)$ contains the ball centered at
$\pi c_A$ of radius $5\sqrt n\,\ell(A)$.
By our choice of $\varepsilon_i$, we have
$$
 \sup_{u\in\mathcal R}|q(u)|\le |q(u_*)|.
$$

Let
$$
 p(z)=q(u_*+\ell(A)(\varepsilon_iz_i)_{i=1}^d).
$$
Under this change of variables, the set $\pi A$ is
contained in $[-3\sqrt n,3\sqrt n]^d$.
Since $p$ is a polynomial of degree at most $n$,
by the equivalence of norms on the space of such
polynomials, we have
$$
 \sup_{[-3\sqrt n,3\sqrt n]^d}|p|
 +\sup_{[-3\sqrt n,3\sqrt n]^d}|\nabla p|
 \le C_n'\sup_{[0,1]^d}|p|
 \le C_n'|q(u_*)|.
$$
Changing variables back, we obtain \eqref{eq:flatq}.
In particular, we have
\begin{align*}
 &\left(\sup_A|q(u)|+\ell(A)\sup_A|\nabla q(u)|\right)
 \sqrt{\sigma(A)}\le C_n'|q(u_*)|\sqrt{\sigma(A)}
 \le C_n'\|q(u)\one_A\|_{2,\sigma}.
\end{align*}
We will use this estimate in the next step.

\medskip
\noindent{\bf Step 4.}
We now estimate the two terms in Step~2 by using the
local testing condition. For $x\in E_A$, $1-m_\lambda$
vanishes outside $B(x,4\theta l)$. Since
$B(x,4\theta l)\subset A\subset D$, we may write
$$
 \int (1-m_\lambda(x,y))K_\tau(x-y)f(y)\,d\sigma(y)
 =T_\sigma^\tau(q(u)\one_A)(x)
 -T_{\sigma,\lambda}^\tau(q(u)\one_A)(x).
$$
For the second term, we only need to consider
$$
 \theta l\le |x-y|\le16\sqrt n\,\theta l.
$$
We divide this region into annuli of inner radii
$2^j\theta l$, where
$0\le j\le\lceil\log_2(16\sqrt n)\rceil$.
By \eqref{eq:ann}, we have
$$
 \|\one_{E_A}T_{\sigma,\lambda}^\tau
 (q(u)\one_A)\|_{2,w}
 \le C\mathcal A_2\|q(u)\one_A\|_{2,\sigma}.
$$

For the first term, we write
\begin{align*}
 T_\sigma^\tau(q(u)\one_A)(x)
 &=q(u_x)T_\sigma^\tau\one_A(x)+\int_A K_\tau(x-y)
 \big(q(u_y)-q(u_x)\big)\,d\sigma(y).
\end{align*}
Since $A$ is a cube with the original axes, by the
local testing condition and the estimate in Step~3,
the $L^2(w)$ norm of the first term on $E_A$ is
bounded by
$$
 T_0\sup_A|q|\sqrt{\sigma(A)}
 \le CT_0\|q(u)\one_A\|_{2,\sigma}.
$$

To estimate the second term, let
$r_j=2^{-j}\sqrt n\,\ell(A)$, $j\ge0$.
For $r_j/2<|x-y|\le r_j$, by the mean value theorem
and \eqref{eq:flatq}, we have
$$
 |q(u_y)-q(u_x)|
 \le C_n'2^{-j}|q(u_*)|.
$$
Thus the contribution from this annulus is bounded
in modulus by
$$
 C2^{-j}|q(u_*)|
 \left(A_{r_j/2}\one_A(x)+A_{r_j}\one_A(x)\right).
$$
Here the second term is included to account for
$|x-y|=r_j$. By \eqref{eq:ann}, its $L^2(w)$ norm
is bounded by
$$
 C\mathcal A_2\,2^{-j}|q(u_*)|\sqrt{\sigma(A)}.
$$
Summing over $j\ge0$ and using the estimate in
Step~3, we see that the $L^2(w)$ norm of the
integral is bounded by
$$
 C\mathcal A_2\|q(u)\one_A\|_{2,\sigma}.
$$
Combining the above estimates, we obtain
$$
 \|\one_{E_A}(T_\sigma^\tau-T_{\sigma,\lambda}^\tau)
 f\|_{2,w}
 \le C(\mathcal T+\mathcal A_2)
 \|q(u)\one_A\|_{2,\sigma}.
$$

Recall that the sets $E_A$ are pairwise disjoint
and the cubes $A$ have bounded overlap. Thus,
summing over $A$, we have
\begin{align*}
 \sum_A\|\one_{E_A}
 (T_\sigma^\tau-T_{\sigma,\lambda}^\tau)f\|_{2,w}^2
 &\le C(\mathcal T+\mathcal A_2)^2
 \int_D|q(u_y)|^2\sum_A\one_A(y)\,d\sigma(y)
 \le C(\mathcal T+\mathcal A_2)^2
 \|f\|_{2,\sigma}^2.
\end{align*}
Applying this estimate for $\lambda=s,t$, together
with the estimate for $s(x)\le Mt_x$ in Step~2 and
the estimate in Step~1, we obtain \eqref{eq:maskedtest}.

The other estimate follows from the same argument
by interchanging $\sigma$ and $w$ in Step~1 and
using the dual testing condition in Step~4.
Since all the estimates above are independent of
$a,b$, this completes the proof.
\end{proof}

\section{A positive estimate near a graph}\label{pos}

Let $\Phi(u)=(u,\varphi(u))$ be as in
Section~\ref{induction}, where $1\le d<n$.
In Section~\ref{model}, we will replace $x-y$ by
$\Phi(u_x)-\Phi(u_y)$ in the Riesz kernel.
The purpose of this section is to estimate one of
the error terms arising from this replacement.
For this we only need
$$
 \|D\varphi\|_\infty\le1/2,\qquad
 \|D^2\varphi\|_\infty\le C_2/L.
$$
Taking $q=1$ in Lemma~\ref{signed}, we see that for
every transverse cube $D$,
\begin{align*}
 \sup_{0<a<b<\infty}
 \|T_{\sigma,t}^{(a,b)}\one_D\|_{2,w}
 &\le C(\mathcal T+\mathcal A_2)\sqrt{\sigma(D)},\\
 \sup_{0<a<b<\infty}
 \|T_{w,t}^{(a,b)}\one_D\|_{2,\sigma}
 &\le C(\mathcal T+\mathcal A_2)\sqrt{w(D)}.
\end{align*}
Note that in both estimates the cutoff $m_t(x,y)$
depends on $t_x$. Also, to obtain these estimates,
we have only used Proposition~\ref{ind} in
dimensions at most $d-1$. We will use the above
estimates with $b=48\sqrt n\,L$, even though in
\eqref{eq:graphnorm} we only consider $b\le L$.

Recall that for $x=(u_x,v_x)$, we have
$$
 h_x=v_x-\varphi(u_x),\qquad t_x=|h_x|.
$$
Let $r=|x-y|$ and $T_{xy}=\max(t_x,t_y)$.
Since $\|D\varphi\|_\infty\le1/2$, we have
\begin{align*}
 |t_x-t_y|
 &\le |h_x-h_y|
 \le |v_x-v_y|+\frac12|u_x-u_y|
 \le\frac32r.
\end{align*}
For $c>0$ and $R>0$, we define
$$
 P_{c,R}(x,y)=\frac{t_x+t_y}{r^{n+1}}
 \one_{\{0<r\le R,\ r\ge cT_{xy}\}},
$$
where we take $P_{c,R}(x,x)=0$.
For a kernel $F$, we use the notation
$$
 F(f\sigma)(x)=\int F(x,y)f(y)\,d\sigma(y).
$$

\begin{proposition}\label{prop:positive}
Let $0<c<1$ and $P=P_{c,3L}$. Then
\begin{equation}\label{eq:positivestrong}
 \|P(f\sigma)\|_{2,w}
 \le C_c(\mathcal T+\mathcal A_2)\|f\|_{2,\sigma}.
\end{equation}
The constant may also depend on $n,C_2,\theta$ and
the constant in \eqref{eq:maskedtest}, but is
independent of $L$.
\end{proposition}

We first prove the testing estimates for $P$.
As we will see below, for the term with $t_y$ in
the numerator, the desired testing estimate follows
from the $\mathcal A_2$ condition. For the term with
$t_x$, we will use the normal component of the
Riesz transform and the testing estimates obtained
above. To pass from these testing estimates to
\eqref{eq:positivestrong}, we consider a positive
dyadic operator with respect to the measure
$t^2\sigma$. In the definition of this operator,
we sum over distinct children of each dyadic cube.
\subsection{An estimate on indicators}

\begin{figure}[htbp]
\centering
\includegraphics[width=.98\linewidth]{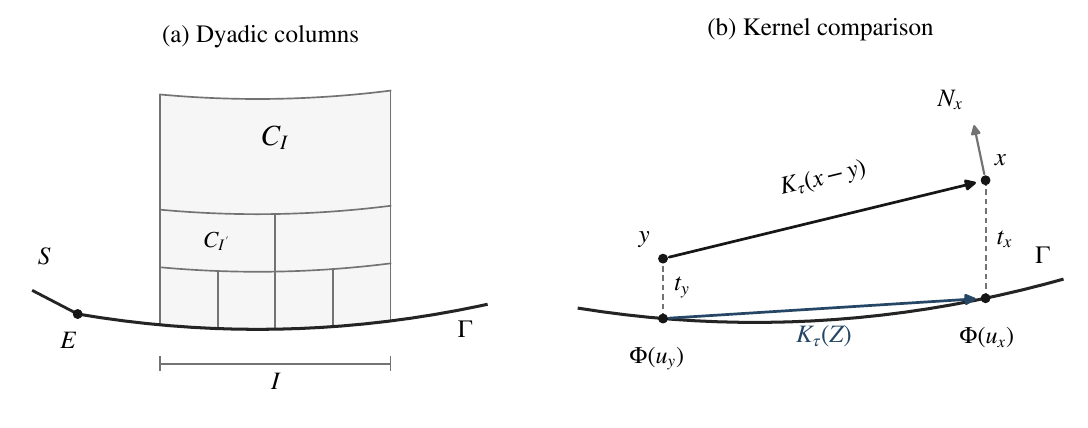}
\caption{(a) Upper halves of two nested columns over a graph
patch of $S$. The dot represents a point in the exceptional
set $E$ in Section~\ref{patch}.
(b) The vectors $x-y$ and $Z=\Phi(u_x)-\Phi(u_y)$ differ
by a vector of length at most $t_x+t_y$.
A zero $u_0$ of the polynomial in the horizontal variable
corresponds to the point $\Phi(u_0)$ on $\Gamma$.}
\label{fig:graphkernel}
\end{figure}

We claim that for any $\kappa>0$ and any bounded measurable set $F$,
\begin{equation}\label{eq:sourceheight}
 \left\|\int_{F\cap\{r>0,\ r\ge\kappa T_{xy}\}}
        \frac{t_y}{r^{n+1}}\,d\sigma(y)\right\|_{2,w}
 \le C_{n,\kappa}\mathcal A_2\sqrt{\sigma(F)} .
\end{equation}
To compare the integral with a dyadic sum, put
$b_{xy}=|u_x-u_y|+t_x+t_y$. On the region in \eqref{eq:sourceheight},
$$
 r\le|\Phi(u_x)-\Phi(u_y)|+t_x+t_y
 \le\tfrac32 b_{xy},\qquad b_{xy}\le(1+2/\kappa)r.
$$
Over each half-open dyadic cube $I$ in $\R^d$ we take the column
$$
 C_I=\{x:u_x\in I,\ t_x\le\ell(I)\}.
$$
Note that if $J\subseteq I$, then $C_J\subseteq C_I$, and
if $I$ and $J$ are disjoint, then so are $C_I$ and $C_J$.
Thus, when we expand the square of a sum of multiples of
$\one_{C_I}$, we only need to consider the case where
one cube is contained in the other. See
Figure~\ref{fig:graphkernel}(a).

Let $0<\alpha<\beta<\infty$. We first consider those pairs
$(x,y)$ for which $\alpha\le b_{xy}\le\beta$.
For this we only need dyadic cubes of side lengths in
$[2\alpha,4\beta]$. We take a uniform translation of the
dyadic grid modulo the largest dyadic length in this interval
and denote the average over all such translations by
$\mathbb E$.

For each pair $(x,y)$, we take a dyadic number $s$ such that
$2b_{xy}\le s<4b_{xy}$. Since
$|(u_x-u_y)_i|\le b_{xy}\le s/2$ for every $i$, the probability
that $u_x$ and $u_y$ belong to the same dyadic cube of side
length $s$ is
$$
 \prod_{i=1}^d\left(1-\frac{|(u_x-u_y)_i|}{s}\right)
 \ge 2^{-d}.
$$
Note also that $t_x,t_y\le s$. Thus, whenever $u_x$ and $u_y$
belong to the same cube $I$ of side length $s$, both $x$ and
$y$ belong to $C_I$. Since
$$
 s<4b_{xy}\le4(1+2/\kappa)r
$$
when $r\ge\kappa T_{xy}$, it follows that for $x\ne y$,
$$
 \frac{t_y}{r^{n+1}}
 \one_{\{r\ge\kappa T_{xy},\,\alpha\le b_{xy}\le\beta\}}
 \le C_{n,\kappa}\,\mathbb E
 \sum_I\frac{t_y}{\ell(I)^{n+1}}
 \one_{C_I}(x)\one_{C_I}(y).
$$
Here we take both sides to be zero when $x=y$.

We now fix a translation of the grid. For $k\ge0$, let
$$
 F_{I,k}=F\cap C_I\cap
 \{2^{-k-1}\ell(I)<t_y\le2^{-k}\ell(I)\}.
$$
For simplicity, we write
$$
 m_I=\sigma(F_{I,k}),\qquad
 m_I(x)=\sigma(F_{I,k}\setminus\{x\}).
$$
For each fixed $k$, the sets $F_{I,k}$ are pairwise disjoint.
Indeed, for each $y$ with $t_y>0$, there is only one possible
dyadic length $\ell(I)$ such that
$$
 2^kt_y\le\ell(I)<2^{k+1}t_y,
$$
and at this scale there is only one cube $I$ containing $u_y$.
In particular,
$$
 \sum_I m_I\le\sigma(F).
$$
Since the points $y$ with $t_y=0$ do not contribute to the
integral, integrating the sum above over $F\setminus\{x\}$
gives at most $\sum_{k\ge0}V_k(x)$, where
$$
 V_k(x)=2^{-k}\sum_I
 \frac{m_I(x)}{\ell(I)^n}\one_{C_I}(x).
$$

We claim that
$$
 \|V_k\|_{2,w}\le C2^{-k}\mathcal A_2\sqrt{\sigma(F)}.
$$
To see this, we first note that for $x\in C_J$,
$$
 |x-\Phi(c_J)|\le(1+3\sqrt d/4)\ell(J).
$$
Thus we can take a cube $Q_J$ of side length $C_n\ell(J)$
containing $C_J$. Since $F_{J,k}\subset C_J$, by
\eqref{eq:off} we have
\begin{align*}
 \int_{C_J}m_J(x)\,dw(x)
 &=\int_{C_J}\int_{F_{J,k}}\one_{\{x\ne y\}}\,
 d\sigma(y)\,dw(x)
 \le M(Q_J)
 \le C\mathcal A_2^{\,2}\ell(J)^{2n}.
\end{align*}
We keep the factor $m_J(x)$ in this estimate since the
measures $\sigma$ and $w$ may have common point masses.

Recall that only nested cubes contribute when we expand
the square of $V_k$. Using the fact that
$m_I(x)m_J(x)\le m_I m_J(x)$ for $J\subseteq I$, we have
\begin{align*}
 \|V_k\|_{2,w}^2
 &\le 2^{1-2k}\sum_I\frac{m_I}{\ell(I)^n}
 \sum_{J\subseteq I}\frac{1}{\ell(J)^n}
 \int_{C_J}m_J(x)\,dw(x)
 \le C2^{-2k}\mathcal A_2^{\,2}
 \sum_I\frac{m_I}{\ell(I)^n}
 \sum_{J\subseteq I}\ell(J)^n.
\end{align*}
The point here is that the cubes $I$ and $J$ are in $\R^d$,
while the exponent in the last sum is $n$. Since $d<n$,
we have
$$
 \sum_{J\subseteq I}\ell(J)^n
 \le\sum_{j\ge0}2^{dj}(2^{-j}\ell(I))^n
 =\ell(I)^n\sum_{j\ge0}2^{(d-n)j}
 \le2\ell(I)^n.
$$
It follows that
$$
 \|V_k\|_{2,w}^2
 \le C2^{-2k}\mathcal A_2^{\,2}\sum_I m_I
 \le C2^{-2k}\mathcal A_2^{\,2}\sigma(F),
$$
as claimed.

By Minkowski's inequality, we obtain
$$
 \left\|\mathbb E\sum_{k\ge0}V_k\right\|_{2,w}
 \le\sum_{k\ge0}\mathbb E\|V_k\|_{2,w}
 \le C\mathcal A_2\sqrt{\sigma(F)}.
$$
Since the constant is independent of $\alpha$ and $\beta$,
letting $\alpha\downarrow0$ and $\beta\uparrow\infty$,
we obtain \eqref{eq:sourceheight} by monotone convergence.

\subsection{The normal component}

Let $D$ be a transverse cube. We will show that
\begin{equation}\label{eq:normaltest}
 \|\one_D P_{c_0,R_0}(\one_D\sigma)\|_{2,w}
 \le C(\mathcal T+\mathcal A_2)\sqrt{\sigma(D)},
\end{equation}
where $c_0=1/16$ and $R_0=24\sqrt n\,L$.

For $t_x>0$, let $e_x=h_x/t_x$, and for $t_x=0$,
we take $e_x=0$. Let
$$
 N_x=(-D\varphi(u_x)^Te_x,e_x).
$$
Note that $|N_x|\le2$ and that
$$
 N_x\cdot(0,h_x)=t_x,\qquad
 N_x\cdot D\Phi(u_x)\zeta=0
$$
for every $\zeta\in\R^d$. In particular, $N_x$ is normal
to the graph at $\Phi(u_x)$.

Writing
$$
 x-y=\Phi(u_x)-\Phi(u_y)+(0,h_x-h_y),
$$
and using Taylor's formula for $\varphi$ at $u_x$, we have
\begin{align*}
 N_x\cdot(x-y)
 &=t_x-e_x\cdot h_y+e_x\cdot\big(\varphi(u_x)-\varphi(u_y)
 -D\varphi(u_x)(u_x-u_y)\big)\\
 &\ge t_x-t_y-\frac{C_2}{2L}|u_x-u_y|^2.
\end{align*}
Thus, for $x\ne y$,
$$
 \frac{t_x+t_y}{r^{n+1}}
 \le N_x\cdot\frac{x-y}{r^{n+1}}
 +\frac{2t_y}{r^{n+1}}+\frac{C_2}{2Lr^{n-1}}.
$$
We will estimate the three terms on the right hand side
separately.

For $0<a<2R_0$, let
$$
 \omega_a(x,y)=m_t(x,y)\chi(r/a)\chi(2R_0/r).
$$
Multiplying the above inequality by $\omega_a(x,y)$
and integrating over $D\setminus\{x\}$, we obtain
\begin{align*}
 &\int_{D\setminus\{x\}}\omega_a(x,y)
 \frac{t_x+t_y}{r^{n+1}}\,d\sigma(y)\\
 &\quad\le N_x\cdot T_{\sigma,t}^{(a,2R_0)}\one_D(x)
 +2\int_{D\setminus\{x\}}\omega_a(x,y)
 \frac{t_y}{r^{n+1}}\,d\sigma(y)+\frac{C_2}{2L}
 \int_{D\setminus\{x\}}\frac{\omega_a(x,y)}{r^{n-1}}
 \,d\sigma(y).
\end{align*}

Since $|N_x|\le2$, applying \eqref{eq:maskedtest}
with $q=1$, we see that the $L^2(w|_D)$ norm of the
first term is bounded by
$$
 C(\mathcal T+\mathcal A_2)\sqrt{\sigma(D)}.
$$
For the second term, recall that whenever $\omega_a(x,y)>0$,
we have
$$
 t_x\le\theta^{-1}r.
$$
Since $|t_x-t_y|\le3r/2$, it follows that
$$
 t_y\le(\theta^{-1}+3/2)r.
$$
Thus we can apply \eqref{eq:sourceheight} with $F=D$ and
$\kappa=(\theta^{-1}+3/2)^{-1}$ to obtain
$$
 \left\|\int_{D\setminus\{x\}}\omega_a(x,y)
 \frac{t_y}{r^{n+1}}\,d\sigma(y)\right\|_{2,w}
 \le C\mathcal A_2\sqrt{\sigma(D)}.
$$

For the last term, since $\omega_a(x,y)=0$ for $r\ge2R_0$,
we only need to consider the annuli of inner radii
$s_j=2^{-j}R_0$, $j\ge0$. By \eqref{eq:ann}, we have
\begin{align*}
 \left\|\int_{D\setminus\{x\}}
 \frac{\omega_a(x,y)}{Lr^{n-1}}\,d\sigma(y)\right\|_{2,w}
 \le C\sum_{j\ge0}\frac{s_j}{L}
 \|A_{s_j}\one_D\|_{2,w}
 \le C\mathcal A_2\sqrt{\sigma(D)}
 \sum_{j\ge0}\frac{s_j}{L}
 \le C\mathcal A_2\sqrt{\sigma(D)},
\end{align*}
where in the last inequality we used the fact that
$R_0=24\sqrt n\,L$.

Combining the above three estimates, we obtain
$$
 \left\|\one_D\int_{D\setminus\{x\}}\omega_a(x,y)
 \frac{t_x+t_y}{r^{n+1}}\,d\sigma(y)\right\|_{2,w}
 \le C(\mathcal T+\mathcal A_2)\sqrt{\sigma(D)}.
$$
Note that for $0<r\le R_0$ and $r\ge c_0T_{xy}$,
we have $m_t(x,y)=\chi(2R_0/r)=1$, since $2\theta<c_0$.
Since the integrand on the left hand side is nonnegative,
we have
$$
 \left\|\one_D\int_{D\setminus\{x\}}\chi(r/a)
 P_{c_0,R_0}(x,y)\,d\sigma(y)\right\|_{2,w}
 \le C(\mathcal T+\mathcal A_2)\sqrt{\sigma(D)}.
$$
Letting $a\downarrow0$, by monotone convergence we obtain
\eqref{eq:normaltest}. Interchanging $\sigma$ and $w$
in the above argument gives
$$
 \|\one_D P_{c_0,R_0}(\one_Dw)\|_{2,\sigma}
 \le C(\mathcal T+\mathcal A_2)\sqrt{w(D)}.
$$

For a half-open cube $D$, we write
$D=\prod_i[\alpha_i,\beta_i)$ in the transverse coordinates
and let
$$
 D_\varepsilon=\prod_i
 [\alpha_i-\varepsilon,\beta_i-\varepsilon].
$$
Since $\one_{D_\varepsilon}\to\one_D$ pointwise as
$\varepsilon\downarrow0$, by local finiteness we have
$$
 \sigma(D_\varepsilon)\to\sigma(D),\qquad
 w(D_\varepsilon)\to w(D).
$$
Applying the two testing estimates to $D_\varepsilon$
and using Fatou's lemma twice, we obtain the desired
estimates for $D$.

\subsection{A positive dyadic operator}

By duality, it suffices to prove the estimate for the
term with $t_y$ in the numerator and the corresponding
estimate with the roles of $\sigma$ and $w$ interchanged.
Let
$$
 d\eta(y)=t_y^2\,d\sigma(y).
$$
Note that $\eta$ is locally finite. Taking $f/t=0$ on
$\{t=0\}$, we have
\begin{align*}
 &\int_{\{0<r\le3L,\ r\ge cT_{xy}\}}
 \frac{t_y f(y)}{r^{n+1}}\,d\sigma(y)
 =
 \int_{\{0<r\le3L,\ r\ge cT_{xy}\}}
 \frac{(f/t)(y)}{r^{n+1}}\,d\eta(y)
\end{align*}
and
$$
 \|f/t\|_{2,\eta}^2
 =\int_{\{t>0\}}|f|^2\,d\sigma
 \le\|f\|_{2,\sigma}^2.
$$
Thus it suffices to show that the operator on the right
hand side is bounded from $L^2(\eta)$ to $L^2(w)$.
We may assume that the functions are nonnegative.

\medskip
\noindent{\bf Step 1.}
Let $0<\alpha<3L$. In the transverse coordinates,
we consider a translated dyadic grid consisting of
half-open cubes of side lengths in $[4\alpha,24L]$.
We call the cubes of the largest side length top cubes.
We retain only those cubes $D$ for which
$$
 \inf_D t\le c^{-1}\ell(D).
$$
Since $t$ is Lipschitz, we have
$\inf_D t=\inf_{\overline D}t$, which depends continuously
on the translation of the grid. Moreover, for each
retained cube $D$,
$$
 \sup_D t
 \le\inf_D t+\frac32\sqrt n\,\ell(D)
 \le C_1\ell(D),
$$
where $C_1=c^{-1}+3\sqrt n/2$.

Consider the kernel
$$
 \mathcal L(x,y)=\one_{\{x\ne y\}}
 \sum_{D\ {\rm retained}}
 \frac{\one_D(x)\one_D(y)}{\ell(D)^{n+1}}
$$
and the associated operator
$$
 \mathcal L v(x)=\int\mathcal L(x,y)v(y)\,d\eta(y).
$$
As in the proof of \eqref{eq:sourceheight}, we average
over all translations of the grid modulo the largest
side length. For $\alpha\le r\le3L$ and
$r\ge cT_{xy}$, take a dyadic number $s$ such that
$4r\le s<8r$. Then $4\alpha\le s\le24L$.
The probability that $x$ and $y$ belong to the same
dyadic cube $D$ of side length $s$ is at least
$$
 (1-r/s)^n\ge(3/4)^n.
$$
Note that such a cube $D$ is retained, since
$$
 \inf_D t\le t_x\le c^{-1}r\le c^{-1}s.
$$
It follows that for $x\ne y$,
$$
 \frac{\one_{\{\alpha\le r\le3L,\ r\ge cT_{xy}\}}}
 {r^{n+1}}
 \le C_n\mathbb E\mathcal L(x,y).
$$
Thus we only need to prove that
$$
 \|\mathcal L v\|_{2,w}
 \le C_c(\mathcal T+\mathcal A_2)\|v\|_{2,\eta},
$$
where the constant is independent of the translation
of the grid and $\alpha$. We then average over the
translations and let $\alpha\downarrow0$.

\medskip
\noindent{\bf Step 2.}
For a dyadic subcube $J$ of a top cube (including the
top cube itself), let $\mathcal L_J$ be the operator
defined as above but with the sum restricted to the
retained cubes $D\subseteq J$. We first show that
\begin{equation}\label{eq:dyadicadj}
 \|\mathcal L_J^*\one_J\|_{2,\eta}
 \le C_c(\mathcal T+\mathcal A_2)\sqrt{w(J)},
\end{equation}
where
$$
 \mathcal L_J^*g(y)=\int\mathcal L_J(x,y)g(x)\,dw(x).
$$
Of course, if $\ell(J)$ is smaller than the least
side length in the grid, then $\mathcal L_J=0$.

For each retained cube $D$ containing both $x$ and $y$,
we have
$$
 r\le\sqrt n\,\ell(D)\le R_0,\qquad
 T_{xy}\le C_1\ell(D).
$$
Since at each scale there is at most one such cube,
summing over the dyadic lengths
$s\ge\max(r/\sqrt n,T_{xy}/C_1)$ gives
$$
 \mathcal L_J(x,y)\le\mathcal L(x,y)
 \le\frac{C_c\one_{\{0<r\le R_0\}}}
 {\max(r,T_{xy})^{n+1}}
$$
for $x\ne y$.

By the definition of $\eta$, we need to estimate
$t_y\mathcal L_J^*\one_J(y)$ in $L^2(\sigma)$.
We divide the integral into two parts according to
whether $r\ge c_0T_{xy}$ or $r<c_0T_{xy}$.
For the first part, we have
$$
 t_y\int_{J\cap\{r\ge c_0T_{xy}\}}
 \mathcal L_J(x,y)\,dw(x)
 \le C_c\one_J(y)P_{c_0,R_0}(\one_Jw)(y).
$$
By \eqref{eq:normaltest} with the roles of $\sigma$
and $w$ interchanged, the $L^2(\sigma)$ norm of this
part is bounded by
$$
 C_c(\mathcal T+\mathcal A_2)\sqrt{w(J)}.
$$

We now consider the case $0<r<c_0T_{xy}$.
Since $|t_x-t_y|\le3r/2$ and $c_0=1/16$, we have
$$
 \min(t_x,t_y)\ge T_{xy}/2.
$$
For $j\in\mathbb Z$, let
$
 W_j=\{2^j\le t<2^{j+1}\}
$ and $W'_j=W_{j-1}\cup W_j\cup W_{j+1}.
$
If $y\in W_j$, then
$$
 x\in W'_j,\qquad r<t_y/8<2^j,
 \qquad t_y\mathcal L(x,y)\le C_c2^{-nj}.
$$
For $k\ge1$, put
$$
 V_{j,k}(y)=\one_{W_j}(y)t_y
 \int_{\substack{x\in J,\ 2^{j-k}\le r<2^{j-k+1}\\
                  r<c_0T_{xy}}}
 \mathcal L_J(x,y)\,dw(x).
$$
Since the integral is over $J\cap W'_j$, by
\eqref{eq:ann} with $\sigma$ and $w$ interchanged,
we have
\begin{align*}
 \|V_{j,k}\|_{2,\sigma}
 &\le C_c\mathcal A_2\,2^{-nj}(2^{j-k})^n
 \sqrt{w(J\cap W'_j)}
 =C_c\mathcal A_2\,2^{-nk}\sqrt{w(J\cap W'_j)}.
\end{align*}
Note that for each fixed $k$, the functions $V_{j,k}$
have disjoint supports as $j$ varies. Thus
\begin{align*}
 \left\|\sum_{k\ge1}\sum_jV_{j,k}\right\|_{2,\sigma}
 &\le\sum_{k\ge1}
 \left(\sum_j\|V_{j,k}\|_{2,\sigma}^2\right)^{1/2}
 \le C_c\mathcal A_2\sum_{k\ge1}2^{-nk}
 \left(\sum_jw(J\cap W'_j)\right)^{1/2}
 \le C_c\mathcal A_2\sqrt{w(J)},
\end{align*}
where in the last inequality we used
$\sum_j\one_{W'_j}\le3$. This proves
\eqref{eq:dyadicadj}.

\medskip
\noindent{\bf Step 3.}
We next show that
\begin{equation}\label{eq:dyadicfor}
 \|\mathcal L_J\one_J\|_{2,w}
 \le C_c(\mathcal T+\mathcal A_2)\sqrt{\eta(J)}.
\end{equation}
The proof is similar to that of \eqref{eq:sourceheight}.
For $k\ge0$ and each retained cube $D\subseteq J$,
let
$$
 E_{D,k}=D\cap
 \{2^{-k-1}C_1\ell(D)<t_y\le2^{-k}C_1\ell(D)\}.
$$
We write
$$
 a_D=\eta(E_{D,k}),\qquad
 a_D(x)=\eta(E_{D,k}\setminus\{x\}).
$$
As before, for each fixed $k$, the sets $E_{D,k}$
are pairwise disjoint. Hence
$$
 \sum_Da_D\le\eta(J).
$$
On the other hand, for each fixed retained cube $D$,
the union of the sets $E_{D,k}$ over $k\ge0$ is
$D\cap\{t>0\}$. Since $\eta(\{t=0\})=0$, we have
$$
 \eta(D\setminus\{x\})=\sum_{k\ge0}a_D(x).
$$
By \eqref{eq:off},
\begin{align*}
 \int_Da_D(x)\,dw(x)
 &=\int_D\int_{E_{D,k}}\one_{\{x\ne y\}}t_y^2\,
 d\sigma(y)\,dw(x)
 \le2^{-2k}C_1^2\ell(D)^2M(D)
 \le C_c\mathcal A_2^{\,2}2^{-2k}\ell(D)^{2n+2}.
\end{align*}
Writing
$$
 U_k(x)=\sum_{\substack{D\subseteq J\\D\ {\rm retained}}}
 \frac{a_D(x)}{\ell(D)^{n+1}}\one_D(x),
$$
we have $\mathcal L_J\one_J=\sum_{k\ge0}U_k$.
As in the proof of \eqref{eq:sourceheight}, we use
$a_I(x)a_D(x)\le a_Ia_D(x)$ for $D\subseteq I$.
It follows that
\begin{align*}
 \|U_k\|_{2,w}^2
 &\le2\sum_{I\subseteq J}\frac{a_I}{\ell(I)^{n+1}}
 \sum_{D\subseteq I}\frac{1}{\ell(D)^{n+1}}
 \int_Da_D(x)\,dw(x)\\
 &\le C_c\mathcal A_2^{\,2}2^{-2k}
 \sum_{I\subseteq J}\frac{a_I}{\ell(I)^{n+1}}
 \sum_{D\subseteq I}\ell(D)^{n+1}.
\end{align*}
Note that here the cubes are in $\R^n$, but the exponent
in the last sum is $n+1$. Thus we still have a convergent
sum, namely,
$$
 \sum_{D\subseteq I}\ell(D)^{n+1}
 \le\sum_{j\ge0}2^{nj}(2^{-j}\ell(I))^{n+1}
 =2\ell(I)^{n+1}.
$$
Hence
$$
 \|U_k\|_{2,w}^2
 \le C_c\mathcal A_2^{\,2}2^{-2k}\sum_Ia_I
 \le C_c\mathcal A_2^{\,2}2^{-2k}\eta(J).
$$
Summing over $k\ge0$, we obtain \eqref{eq:dyadicfor}.

\subsection{The summation with the diagonal deleted}

To bound $\mathcal L$ by \eqref{eq:dyadicadj} and
\eqref{eq:dyadicfor}, we group pairs $x\ne y$ by their smallest
common dyadic cube. Testing on $J$ then requires the contribution
of its strict ancestors on $J\times J$.

\proofstep{Step 1. The local forms.}
Let $v\in L^2(\eta)$ and $g\in L^2(w)$ be nonnegative. We extend
the grid to all smaller lengths. For $x\ne y$ in one top there is
a smallest common cube $I$, since $\ell(I)\ge r/\sqrt n$. By
minimality, the children $D,C$ of $I$ containing $y,x$, respectively,
are distinct. Pairs in different tops do not contribute. Put
$$
 \alpha_I=\sum_{A\supseteq I,\ A\ {\rm retained}}\ell(A)^{-n-1}.
$$
By Tonelli's theorem,
\begin{equation}\label{eq:distinct}
 \langle\mathcal L v,g\rangle_w
 =\sum_I\alpha_I\sum_{\substack{D,C\in\ch(I)\\D\ne C}}
             \int_D v\,d\eta\int_C g\,dw .
\end{equation}
Here $\alpha_I$ involves only the original lengths, while $I$
runs over all dyadic subcubes of the tops.

For a dyadic subcube $J$ of a top let $\Lambda_J(v,g)$ denote
\eqref{eq:distinct} summed over $I\subseteq J$. For $x\ne y$ the
smallest common cube lies in $J$ exactly when $x,y\in J$. Thus
\begin{align*}
 \Lambda_J(v,g)
 &=\langle\mathcal L_J v,g\rangle_w
    +\iint K_J(x,y)v(y)g(x)\,d\eta(y)\,dw(x),\\
 K_J(x,y)
 &=\one_J(x)\one_J(y)\one_{\{x\ne y\}}
          \sum_{A\supsetneq J,\ A\ {\rm retained}}\ell(A)^{-n-1}.
\end{align*}
If no strict ancestor is retained, $K_J=0$. Otherwise, writing
$q$ for the least length in the sum, we bound the sum by
$Cq^{-n-1}$ and use $t_y\le C_1q$ on $J$ to get
\begin{align*}
 \|K_J\|_{L^2(w\times\eta)}^2
 &\le Cq^{-2n-2}\iint_{J\times J}\one_{\{x\ne y\}}t_y^2\,dw(x)\,d\sigma(y)\\
 &\le C_c q^{-2n}M(J)
 \le C_c \mathcal A_2^{\,2}(\ell(J)/q)^{2n}\le C_c\mathcal A_2^{\,2} .
\end{align*}
This Hilbert--Schmidt estimate together with \eqref{eq:dyadicadj}
and \eqref{eq:dyadicfor} gives
$$
 \Lambda_J(v,\one_J)\le C_c(\mathcal T+\mathcal A_2)\|v\one_J\|_{2,\eta}\sqrt{w(J)},\qquad
 \Lambda_J(\one_J,g)\le C_c(\mathcal T+\mathcal A_2)\sqrt{\eta(J)}\|g\one_J\|_{2,w}.
$$

For distinct children $D,C$ of $I$ we shall also need
\begin{equation}\label{eq:childprod}
 \alpha_I\sqrt{\eta(D)w(C)}\le C_c \mathcal A_2.
\end{equation}
For $\alpha_I>0$ let $q$ be the least side length in its defining
sum, now allowing $q=\ell(I)$. Then $\alpha_I\le C q^{-n-1}$ and
$t_y\le C_1q$ on $D$. Since $\sigma(D)w(C)\le M(I)$ by disjointness,
we deduce
$$
 \alpha_I\sqrt{\eta(D)w(C)}
 \le C_c q^{-n}\sqrt{M(I)}\le C_c \mathcal A_2(\ell(I)/q)^n\le C_c \mathcal A_2 .
$$

\proofstep{Step 2. Stopping cubes.}
In a finite partial sum of \eqref{eq:distinct} we omit terms with
$\eta(D)w(C)=0$. We start both families at the corresponding tops
and use all subcubes down to the least child length in the sum.
Below each stopping cube $F$ of $v$ we select the maximal proper
subcubes $F'$ with $\av{v}_{F'}^\eta>2\av{v}_F^\eta$, and for $g$
we use $\av{g}_{B'}^w>2\av{g}_B^w$. Let $\pi_v D,\pi_g C$ be the
least stopping cubes containing $D,C$, respectively, allowing
equality. By maximality,
$$
 \av{v}_D^\eta\le2\av{v}_{\pi_v D}^\eta,\qquad
 \av{g}_C^w\le2\av{g}_{\pi_g C}^w.
$$
For $\av{v}_F^\eta>0$, summing over the stopping children gives
$$
 2\av{v}_F^\eta\sum_{F'}\eta(F')
 \le \sum_{F'}\int_{F'}v\,d\eta\le\av{v}_F^\eta\eta(F).
$$
A zero average gives no stopping children. Iterating, we find
$\sum_{F'\subseteq F}\eta(F')\le2\eta(F)$ over stopping cubes
including $F$, and likewise $\sum_{B'\subseteq B}w(B')\le2w(B)$.
By the scalar Carleson embedding in Subsection~\ref{elementary},
$$
 \sum_F (\av{v}_F^\eta)^2\eta(F)\le8\|v\|_{2,\eta}^2,\qquad
 \sum_B (\av{g}_B^w)^2w(B)\le8\|g\|_{2,w}^2 .
$$

\proofstep{Step 3. Summation over the stopping cubes.}
For the term indexed by $I,D,C$ put $F=\pi_vD$ and $B=\pi_gC$.
Suppose first that $F\subseteq B$. Then $B$ contains $I$, since
it contains $D$ and $C$. If $I\subseteq F$, then
$C\subseteq F\subseteq B$, so $B=\pi_g F$. If $F\subsetneq I$,
then $F=D$ and $B=\pi_g I=\pi_g\widehat F$, where $\widehat F$
is the dyadic parent. Thus each $F$ corresponds to at most two
cubes $B$.

For each $B$ let $\mathcal F_B$ consist of these $F$ and put
$v_B=\sup_{F\in\mathcal F_B}\av{v}_F^\eta\one_F$, taking the
empty supremum to be zero. By the preceding count,
$$
 \sum_B\|v_B\|_{2,\eta}^2
 \le\sum_B\sum_{F\in\mathcal F_B}(\av{v}_F^\eta)^2\eta(F)
 \le2\sum_F(\av{v}_F^\eta)^2\eta(F)\le16\|v\|_{2,\eta}^2 .
$$
As $\int_Dv\,d\eta\le2\int_D v_B\,d\eta$,
$\int_Cg\,dw\le2\av{g}_B^w w(C)$ and $I\subseteq B$, positivity
and the adjoint test bound this part by
\begin{align*}
 4\sum_B\av{g}_B^w\Lambda_B(v_B,\one_B)
 &\le C_c(\mathcal T+\mathcal A_2)\sum_B\av{g}_B^w\sqrt{w(B)}\|v_B\|_{2,\eta}
 \le C_c(\mathcal T+\mathcal A_2)\|g\|_{2,w}\|v\|_{2,\eta}.
\end{align*}

Suppose next that $B\subsetneq F$, so $I\subseteq F$. When
$I\subseteq B$ we have $D\subseteq B\subseteq F$, so
$F=\pi_v B$. Otherwise $B=C$ and $F=\pi_v I=\pi_v\widehat B$.
Let $\mathcal B_F$ consist of the cubes $B$ so paired with $F$
and put $g_F=\sup_{B\in\mathcal B_F}\av{g}_B^w\one_B$. Each $B$
occurs for at most two cubes $F$, giving
$$
 \sum_F\|g_F\|_{2,w}^2
 \le\sum_F\sum_{B\in\mathcal B_F}(\av{g}_B^w)^2w(B)
 \le2\sum_B(\av{g}_B^w)^2w(B)\le16\|g\|_{2,w}^2 .
$$
As $\int_Dv\,d\eta\le2\av{v}_F^\eta\eta(D)$ and
$\int_Cg\,dw\le2\int_Cg_F\,dw$, the forward test bounds this
part by
\begin{align*}
 4\sum_F\av{v}_F^\eta\Lambda_F(\one_F,g_F)
 &\le C_c(\mathcal T+\mathcal A_2)\sum_F\av{v}_F^\eta\sqrt{\eta(F)}\|g_F\|_{2,w}
 \le C_c(\mathcal T+\mathcal A_2)\|v\|_{2,\eta}\|g\|_{2,w}.
\end{align*}

Finally, if $F,B$ are disjoint, neither contains $I$, so $F=D$
and $B=C$. Since $D$ and $C$ share a parent, each occurs in at most
$C_n$ pairs. By \eqref{eq:childprod} and Cauchy--Schwarz their
contribution is at most
\begin{align*}
 &C_c\mathcal A_2\sum_{(D,C)}
  \av{v}_D^\eta\sqrt{\eta(D)}\,\av{g}_C^w\sqrt{w(C)}\\
 &\qquad\le C_c\mathcal A_2
  \Big(\sum_F(\av{v}_F^\eta)^2\eta(F)\Big)^{1/2}
  \Big(\sum_B(\av{g}_B^w)^2w(B)\Big)^{1/2}
 \le C_c\mathcal A_2\|v\|_{2,\eta}\|g\|_{2,w}.
\end{align*}

By monotone convergence,
$\langle\mathcal L v,g\rangle_w\le C_c(\mathcal T+\mathcal A_2)\|v\|_{2,\eta}\|g\|_{2,w}$
for all nonnegative $v,g$. Averaging over translations and letting
$\alpha\downarrow0$ with $v=f/t$ gives the estimate for $t_y$
when $f\ge0$. Interchanging $w$ and $\sigma$ and applying this
estimate to $g$, we deduce by symmetry of the region of integration
that
$$
 \iint_{\{0<r\le3L,\,r\ge cT_{xy}\}}
       \frac{t_x f(y)g(x)}{r^{n+1}}\,dw(x)\,d\sigma(y)
 \le C_c(\mathcal T+\mathcal A_2)\|g\|_{2,w}\|f\|_{2,\sigma}.
$$
Since $|P(f\sigma)|\le P(|f|\sigma)$, the two bounds imply
\eqref{eq:positivestrong} by duality.\qed

\section{The norm estimate for a smooth graph}\label{model}

We prove \eqref{eq:graphnorm} for $1\le d<n$ and
$0<a<b\le L$ under \eqref{eq:graph}. Theorem~\ref{abstract}
requires polynomial tests for each component and its adjoint.
Interchanging the measures in Lemma~\ref{signed}
does not suffice, since the adjoint kernel is
$$
 m_t(y,x)K_\tau(y-x)
 =-\chi\left(\frac{r}{\theta t_y}\right)K_\tau(x-y),
$$
whereas the cutoff in the second estimate of Lemma~\ref{signed}
depends on $t_x$.
We therefore pass to an antisymmetric kernel, estimating
the error by Proposition~\ref{prop:positive}.

Projecting vertically onto the graph as in
Figure~\ref{fig:graphkernel}(b), we set
$$
 Z=\Phi(u_x)-\Phi(u_y),\qquad s=|Z|,\qquad
 k_\tau(x,y)=K_\tau(Z)\chi(s/t_x)\chi(s/t_y).
$$
Here $k_\tau=0$ if $s=0$. For $s>0$ a cutoff with zero denominator
equals one. We write
$U_\sigma^\tau f(x)=\int k_\tau(x,y)f(y)\,d\sigma(y)$.
We still integrate over $\R^n$ against $\sigma$.
From $x-y=Z+(0,h_x-h_y)$ we see that whenever $k_\tau\ne0$,
\begin{equation}\label{eq:support}
 t_x,t_y\le s,\qquad
 s\le2|u_x-u_y|\le2r,\qquad r\le s+t_x+t_y\le3s .
\end{equation}
Thus $a/2\le r\le3b$ on the support.

\subsection{Comparison with the Riesz kernel}
With $c=(2+\theta^{-1})^{-1}$, we claim that
\begin{equation}\label{eq:model}
 |m_t(x,y)K_\tau(x-y)-k_\tau(x,y)|
 \le C_\theta P_{c,3L}(x,y).
\end{equation}
Indeed, $m_tK_\tau\ne0$ implies $r\le L$, $t_x\le\theta^{-1}r$
and $t_y\le t_x+2r$, while $k_\tau\ne0$ implies $r\le3L$ and
$T_{xy}\le2r$ by \eqref{eq:support}. We may assume
$0<r\le3L$ and $r\ge cT_{xy}$. For $0<r\le8T_{xy}$ we use
$$
 |m_tK_\tau|+|k_\tau|\le C_n r^{-n}
 \le C_n(t_x+t_y)r^{-n-1}.
$$
If $r>8T_{xy}$, then $|x-y-Z|\le t_x+t_y<r/4$,
$s\ge3r/4$ and $s>6T_{xy}$. Hence
$m_t(x,y)=\chi(s/t_x)=\chi(s/t_y)=1$.
By the derivative estimate following Theorem~\ref{abstract},
$$
 |K_\tau(x-y)-K_\tau(Z)|
 \le(t_x+t_y)\sup_{|\zeta-(x-y)|\le r/4}|\nabla K_\tau(\zeta)|
 \le C(t_x+t_y)r^{-n-1}.
$$
This proves \eqref{eq:model} also when $t_x=t_y=0$.
Hence by Proposition~\ref{prop:positive},
$$
 \|(T_{\sigma,t}^\tau-U_\sigma^\tau)f\|_{2,w}
 \le C_\theta\|P_{c,3L}(|f|\sigma)\|_{2,w}
 \le C(\mathcal T+\mathcal A_2)\|f\|_{2,\sigma}.
$$
Interchanging $\sigma,w$ gives the same bound for
$T_{w,t}^\tau-U_w^\tau$.

\subsection{The two kinds of polynomial tests}
With the transverse axes of Section~\ref{induction} we define
$\cP(D)$ as in Section~\ref{ordered} for $t(x)=|h_x|$.
If $\inf_D t\le\ell(D)$, we deduce from the last bound and
Lemma~\ref{signed} that for every $q\in\cP_n(u)$,
\begin{align*}
 \|U_\sigma^\tau(q(u)\one_D)\|_{2,w}
 &\le \|T_{\sigma,t}^\tau(q(u)\one_D)\|_{2,w}
              +C(\mathcal T+\mathcal A_2)\|q(u)\one_D\|_{2,\sigma}
 \le C(\mathcal T+\mathcal A_2)\|q(u)\one_D\|_{2,\sigma}.
\end{align*}
When $D$ is far, we must test on polynomials in all $n$ variables.
Since $t_y>\ell(D)$ for $y\in D$, it follows from
\eqref{eq:support} that $k_\tau(x,y)\ne0$ implies $r>\ell(D)/2$.
Writing $|\cdot|_\infty$ for the maximum norm in the transverse
coordinates, we have for $x\notin4D$ and $y\in D$,
$$
 r\ge |x-c_D|_\infty-\ell(D)/2
 \ge\tfrac34 |x-c_D|_\infty\ge c_n(\ell(D)+|x-c_D|).
$$
For $x\in4D$ we use $|k_\tau(x,y)|\le C\ell(D)^{-n}$
and $k_\tau(y,y)=0$. For $x\notin4D$ we combine this distance
estimate with $|k_\tau(x,y)|\le Cr^{-n}$. Thus
\begin{align*}
 \int_D\int_{\R^n}|k_\tau(x,y)|^2\,dw(x)d\sigma(y)
 &\le C\frac{M(4D)}{\ell(D)^{2n}}
   +C\sigma(D)\int_{(4D)^c}
          \frac{dw(x)}{(\ell(D)+|x-c_D|)^{2n}}
 \le C\mathcal A_2^{\,2} .
\end{align*}
Here we applied \eqref{eq:off} to $4D$ and the second tail estimate
to $D$. As noted after Lemma~\ref{tails}, for any axes the square
roots of the tail constants sum to at most $C_n \mathcal A_2$.
Thus by Cauchy--Schwarz,
$\|U_\sigma^\tau(f\one_D)\|_{2,w}\le C\mathcal A_2\|f\one_D\|_{2,\sigma}$
for every $f\in L^2(\sigma|_D)$ and hence for $f\in\cP_n(x)$.

We may interchange the measures in both cases. For the
$i$th component $U_{\sigma,i}^\tau$, antisymmetry gives
$(U_{\sigma,i}^\tau)^*=-U_{w,i}^\tau$ on compactly supported functions.
Hence the two testing constants in Theorem~\ref{abstract}
sum to at most $C(\mathcal T+\mathcal A_2)$.

\subsection{Taylor approximation on near and far cubes}
To estimate the Taylor remainder we first show that for $0\le j\le n+1$,
\begin{equation}\label{eq:derivative}
 |D_x^j k_\tau(x,y)|+|D_y^j k_\tau(x,y)|
 \le C_j' r^{-n-j},\qquad x\ne y.
\end{equation}

Since $a>0$, the kernel is identically zero in a
neighborhood of $Z=0$. Thus it suffices to consider
$(x,y)$ in the closure of the set where $k_\tau\ne0$.
For such $(x,y)$, we put
$$
 s_0=|\Phi(u_x)-\Phi(u_y)|.
$$
By \eqref{eq:support}, we have
$$
 a\le s_0\le b\le L,\qquad s_0/2\le r\le3s_0.
$$
For $\zeta=(\zeta_u,\zeta_v)\in\R^n$, let
$$
 Z'(\zeta)=\frac{\Phi(u_x+s_0\zeta_u)-\Phi(u_y)}{s_0},
 \qquad
 h'(\zeta)=\frac{h_{x+s_0\zeta}}{s_0}.
$$
Note that $|Z'(0)|=1$. By the slope estimate in
\eqref{eq:graph}, the first derivatives of $Z'$ and
$h'$ are bounded. For $2\le j\le n+1$, we have
\begin{align*}
 \|D^jZ'\|_\infty+\|D^jh'\|_\infty
 &\le2s_0^{j-1}\|D^j\varphi\|_\infty\\
 &\le2C_j(s_0/L)^{j-1}\le2C_j.
\end{align*}
Note also that for $1/2\le|z|\le2$, the function
$$
 (z,h)\mapsto\chi(|z|/|h|)
$$
is identically one if $|h|\le1/4$ and identically
zero if $|h|\ge2$. Thus all its derivatives are
bounded on this region.

On the other hand, we have
$$
 s_0^nK_\tau(s_0z)
 =\chi(s_0|z|/a)\chi(b/(s_0|z|))
 \frac{z}{|z|^{n+1}}.
$$
In estimating the derivatives of the first cutoff,
we only need to consider the case
$1\le s_0|z|/a\le2$, in which case $s_0/a\le4$.
Similarly, in estimating the derivatives of the
second cutoff, we may assume that $b/s_0\le4$.
It follows that on $1/2\le|z|\le2$, all the
derivatives of $s_0^nK_\tau(s_0z)$ up to order
$n+1$ are bounded independently of $a,b$ and $s_0$.

Writing
\begin{align*}
 s_0^nk_\tau(x+s_0\zeta,y)
 &=s_0^nK_\tau(s_0Z'(\zeta))
 \chi\left(\frac{|Z'(\zeta)|}{|h'(\zeta)|}\right)
 \chi\left(\frac{|Z'(\zeta)|}{t_y/s_0}\right),
\end{align*}
and taking derivatives with respect to $\zeta$
at $\zeta=0$, by the above estimates we obtain
$$
 s_0^{n+j}|D_x^jk_\tau(x,y)|\le C,
 \qquad 0\le j\le n+1.
$$
Since $r\le3s_0$, this proves the desired estimate
for the derivatives with respect to $x$ in
\eqref{eq:derivative}. The estimate for the
derivatives with respect to $y$ follows from the
antisymmetry of the kernel. The difference estimate
follows from the first derivative estimate by
integrating along a segment of length at most $r/2$.

We next verify \eqref{eq:third}. Let $J$ be a cube
of side length $l$, $x_0\in J$, and suppose that
$$
 R=\dist(y,J)\ge C_0l.
$$
Fix $x\in J$.
For each component of the kernel, we apply Taylor's
formula to the function
$$
 F(\lambda)=k_\tau(x_0+\lambda(x-x_0),y),
 \qquad 0\le\lambda\le1.
$$
Since $x_0+\lambda(x-x_0)\in J$, by
\eqref{eq:derivative} we have
\begin{align*}
 \left|F(1)-\sum_{j=0}^n\frac{F^{(j)}(0)}{j!}\right|
 &\le\frac1{n!}\int_0^1(1-\lambda)^n
 |F^{(n+1)}(\lambda)|\,d\lambda
 \le C\frac{l^{n+1}}{R^{2n+1}}.
\end{align*}
Note that the sum on the left hand side is a
polynomial in $x$ of degree at most $n$ and its
value at $x_0$ is $k_\tau(x_0,y)$. This proves
\eqref{eq:third} when $J$ is far from the graph.

When $J$ is near the graph, we need to show that
the polynomial can be taken in $\cP_n(u)$.
Since $\inf_Jt\le l$ and $t$ is $2$-Lipschitz,
we have
$$
 t_x\le(1+2\sqrt n)l,\qquad x\in J.
$$
If $k_\tau(x,y)=0$ for all $x\in J$, we take
the polynomial to be zero. Otherwise, there is
$x_1\in J$ such that $k_\tau(x_1,y)\ne0$.
By \eqref{eq:support},
$$
 s(x_1,y)\ge |x_1-y|/3\ge R/3.
$$
Since $s(\cdot,y)$ is $2$-Lipschitz, taking $C_0$
sufficiently large, for each $x\in J$ we have
$$
 s(x,y)\ge R/3-2\sqrt n\,l
 \ge R/4>2(1+2\sqrt n)l.
$$
Thus $\chi(s/t_x)=1$ in a neighborhood of $J$.
In particular, for $x\in J$, the kernel depends
on $x$ only through $u_x$. It follows that
$F^{(j)}(0)$ is a homogeneous polynomial of degree
$j$ in $u_x-u_{x_0}$. Thus the polynomial obtained
above belongs to $\cP_n(u)$, as desired.
Again, by antisymmetry, we have the corresponding
estimate in the second variable.

We explain why it is important here that the
polynomials depend only on the horizontal variables.
For a nonzero polynomial $q$ in $d$ variables,
let
$$
 Z_q=\{u\in\R^d:q(u)=0\}.
$$
As can be seen from Figure~\ref{fig:graphkernel}(b),
we have
$$
 \Gamma\cap(Z_q\times\R^{n-d})=\Phi(Z_q).
$$
Since $\dim Z_q\le d-1$, it follows that
$$
 \dim\Phi(Z_q)\le d-1.
$$
The same is true if we replace $q$ by any of its
first partial derivatives which is not identically
zero. Thus the set to which we apply the induction
hypothesis in Lemma~\ref{signed}, namely the union
of these sets and the intersections of the graph
with the face hyperplanes, has dimension at most
$d-1$. Note that both measures are still on $\R^n$.

We have now verified the kernel estimates needed
in Theorem~\ref{abstract}, with constants depending
only on $n,\chi$ and the constants in
\eqref{eq:graph}. By \eqref{eq:support}, we may
take the lower and upper truncation radii to be
$a/2$ and $3b$, respectively. Applying
Theorem~\ref{abstract} to each component of
$U_\sigma^\tau$, and using \eqref{eq:model}
and Proposition~\ref{prop:positive}, we obtain
\begin{align*}
 \|T_{\sigma,t}^\tau f\|_{2,w}
 &\le
 \left(\sum_{i=1}^n
 \|U_{\sigma,i}^\tau f\|_{2,w}^2\right)^{1/2}
 +C(\mathcal T+\mathcal A_2)\|f\|_{2,\sigma}
 \le C(\mathcal T+\mathcal A_2)\|f\|_{2,\sigma}.
\end{align*}
Interchanging $\sigma$ and $w$, we obtain the
other estimate in \eqref{eq:graphnorm}.

\section{From local graphs to the whole set}\label{patch}

We now return to the proof of Proposition~\ref{ind}.
Let $1\le d<n$ and let $S$ vary in a fixed
semialgebraic family of nonempty closed sets of
dimension at most $d$. Suppose that
\eqref{eq:ind} has been proved for every such
family of sets of dimension at most $d-1$.

We will choose a nonempty closed subset $E$ of $S$
of dimension at most $d-1$. Let
$$
 \delta(x)=\dist(x,S),\qquad e(x)=\dist(x,E).
$$
By the induction hypothesis, it suffices to estimate
the difference
\begin{align*}
 T_{\sigma,\delta}^\tau f(x)-T_{\sigma,e}^\tau f(x)
 =\int(m_\delta(x,y)-m_e(x,y))
 K_\tau(x-y)f(y)\,d\sigma(y).
\end{align*}
Note that the integral is over
$|x-y|\le2\theta e(x)$. The main contribution
comes from the case where $\delta(x)$ is small
compared with $e(x)$. In this case we will apply
\eqref{eq:graphnorm} to a graph containing a
nearest point of $S$ to $x$, with $L\sim e(x)$.

\subsection{A decomposition with derivative estimates}
\label{sec:decomposition}

We first show that, after removing a closed subset
of dimension at most $d-1$, the set $S$ can be
covered by finitely many graphs of small slope.
Moreover, on each graph we will obtain estimates
for the higher derivatives in terms of the distance
to the boundary of its domain. For this purpose,
we recall some facts about semialgebraic sets.

\subsubsection*{Semialgebraic sets and families.}

Recall that a subset of $\R^m$ is semialgebraic
if it is a finite Boolean combination of sets of
the form $\{P=0\}$ and $\{P>0\}$, where $P$ is
a real polynomial. A map is said to be semialgebraic
if its graph is semialgebraic.

Given a semialgebraic set
$\mathcal S\subseteq\R^p\times\R^n$, we consider
the family of sets
$$
 S_\xi=\{x\in\R^n:(\xi,x)\in\mathcal S\}.
$$
For example, the family of zero sets of polynomials
of bounded degree is such a family, where $\xi$
denotes the coefficients of the polynomials.
By the Tarski--Seidenberg theorem, a coordinate
projection of a semialgebraic set is again
semialgebraic. In particular, sets defined using
existential quantifiers, and hence also universal
quantifiers, are semialgebraic.

\subsubsection*{Cells.}

For a positive integer $k$, we define cells
inductively as follows. In $\R$, a cell is either
a point or an open interval, which may be unbounded.
Given a cell $C\subseteq\R^m$, we consider two
types of cells in $\R^{m+1}$, namely
$$
 \{(u,t):u\in C,\ t=f(u)\}
$$
and
$$
 \{(u,t):u\in C,\ f(u)<t<g(u)\},
$$
where $f$ and $g$ are semialgebraic functions of
class $C^k$ on $C$. In the second case we also
allow either endpoint to be infinite. The dimension
of a cell of the first type is $\dim C$, while
that of the second type is $\dim C+1$.

We call a coordinate free if it is introduced
in the second way. Note that the projection onto
the free coordinates identifies the cell with an
open set in $\R^l$, where $l$ is the dimension of
the cell. In particular, an $m$-dimensional cell
in $\R^m$ is open. For example, the set
$$
 \{(x,y):0<x<1,\ 0<y<x^2\}
$$
is a cell of dimension two, while the graph
$$
 \{(x,y):0<x<1,\ y=x^2\}
$$
is a cell of dimension one.

\subsubsection*{Cylindrical decomposition.}

Given finitely many semialgebraic sets, by the
$C^k$ cell decomposition theorem we can partition
the ambient space into finitely many cells such
that each of the given sets is a union of cells.
Moreover, for each $j$, the projections of any
two cells onto the first $j$ coordinates are either
equal or disjoint, and these projections form a
cell decomposition of $\R^j$.

When dealing with a semialgebraic family, we order
the coordinates so that the parameter coordinates
come first. Note that for each fixed $\xi$, a cell
in the ambient space gives at most one cell in the
spatial variables. Thus the number of cells needed
to decompose $S_\xi$ is bounded independently of
$\xi$.

We recall the following facts from \cite{BCR,DM}
(see in particular \cite[2.5(3), 4.2, 4.4 and
4.7]{DM}). The dimension of a nonempty semialgebraic
set is the largest dimension of the cells in any
cell decomposition of the set. We take
$\dim\varnothing=-\infty$. Semialgebraic bijections
preserve dimension, and the dimension of a finite
union of semialgebraic sets is the maximum of
their dimensions. Moreover, for any nonempty
semialgebraic set $A$,
$$
 \dim(\overline A\setminus A)<\dim A,\qquad
 \dim\overline A=\dim A.
$$
Note also that a discrete semialgebraic set is
finite, since all the cells in its decomposition
are points. Thus, for a fixed semialgebraic family,
the cardinalities of the finite fibers are
uniformly bounded. In what follows, we take
$k=n+2$.

\begin{lemma}\label{charts}
 Let $1\le d<n$ and let $S$ vary in a fixed
 semialgebraic family as in Proposition~\ref{ind}.
 Given $0<\epsilon\le1/2$, for each $S$ there
 exists a nonempty closed subset $E$ of $S$ of
 dimension at most $d-1$ such that $S\setminus E$
 can be covered by at most $N$ graphs contained
 in $S$.

 In suitable orthonormal coordinates, each graph
 is of the form $(u,\psi(u))$, where $u$ belongs
 to an open set $U\subseteq\R^d$ and $\psi$ is
 of class $C^{n+2}$. For $z=(u,\psi(u))$, let
 $\rho=\dist(u,U^c)$ and $e(z)=\dist(z,E)$.
 Then
 \begin{equation}\label{eq:scalegraph}
  \begin{split}
   e(z)&\le2\rho,\qquad |D\psi(u)|\le\epsilon,\\
   |D^j\psi(u)|&\le C_{n,j}\epsilon\rho^{1-j},
   \qquad 2\le j\le n+1.
  \end{split}
 \end{equation}
 Here we take $\rho=+\infty$ if $U=\R^d$.
 Moreover, the sets $E$ and the graphs belong to
 finitely many semialgebraic families which,
 together with $N$, depend only on the given
 family, $n$ and $\epsilon$.
\end{lemma}

\begin{proof}
\medskip
\noindent{\bf Step 1.}
We first apply the cylindrical $C^{n+2}$ cell
decomposition theorem to $\mathcal S$, with the
parameter coordinates $\xi$ coming first.
For each fixed $\xi$, we put aside the cells of
dimension less than $d$. Each of the remaining
cells, denoted by $M$, is a $d$-dimensional
$C^{n+2}$ manifold. We will choose suitable
coordinates so that the pieces of $M$ in these
coordinates are graphs of slope at most $\epsilon$.

By compactness of the Grassmannian, we can choose
finitely many $d$-dimensional subspaces
$V_1,\ldots,V_J$ such that every $d$-dimensional
subspace is the graph over one of the $V_j$'s
of a linear map of norm less than $\epsilon$.
Indeed, for each $V$, the graphs of linear maps
over $V$ of norm less than $\epsilon$ form an
open neighborhood of $V$ in the Grassmannian.

For each $z\in M$, we take the first $V_j$ such
that
$$
 |v-\pi_{V_j}v|<\epsilon|\pi_{V_j}v|,
 \qquad v\in T_zM\setminus\{0\},
$$
where $\pi_{V_j}$ denotes the orthogonal projection
onto $V_j$.

Note that the subsets of $M$ obtained in this
way are semialgebraic. To see this, we parametrize
$M$ using its free spatial coordinates. The tangent
space at each point is spanned by the first
derivatives of this parametrization. These
derivatives are semialgebraic, since the limits
defining them can be expressed using real
quantifiers, with $\xi$ fixed.

\medskip
\noindent{\bf Step 2.}
Fix one of the subspaces $V$ chosen in Step~1
and consider the corresponding subset of $M$.
At each point of this subset, the differential
of $\pi_V|_M$ is invertible. By the inverse
function theorem, $M$ is locally a graph over $V$.
In particular, for each $u\in V$, the points
of this subset projecting to $u$ form a discrete
semialgebraic set. By the facts recalled above,
the number of such points is uniformly bounded.

We now apply the cell decomposition theorem to
this subset, ordering the coordinates as
$(\xi,u,v)$, where $u\in V$ and $v\in V^\perp$.
Since for each fixed $(\xi,u)$ there are only
finitely many points in the fiber, none of the
vertical coordinates can be free. Thus, for a
spatial cell of dimension $d$, all the $d$
horizontal coordinates must be free.

It follows that each such cell is a graph
$$
 B=\{(u,\psi(u)):u\in U\},
$$
where $U$ is an open subset of $V$ and $\psi$
is of class $C^{n+2}$. Since
$$
 (h,D\psi(u)h)\in T_zM,\qquad z=(u,\psi(u)),
$$
by the choice of $V$ in Step~1 we have
$$
 |D\psi(u)h|\le\epsilon|h|.
$$
This gives the desired slope estimate. Again,
we put aside the cells of dimension less than $d$.

\medskip
\noindent{\bf Step 3.}
In order to obtain the higher derivative estimates
from the slope estimate, we further decompose the
domain of each graph so that the derivatives
$$
 \partial^\beta\psi_l,\qquad
 1\le l\le n-d,\quad 1\le|\beta|\le n+2,
$$
do not change sign on each of the resulting
domains.

Since these derivatives are semialgebraic, we
apply the cell decomposition theorem to their
positive sets, negative sets and zero sets, again
with the parameter coordinates coming first.
On each of the resulting open cells, each of the
above derivatives is either positive, negative
or identically zero. We keep the graphs over
these open cells and put aside the parts of the
graphs over cells of dimension less than $d$.
Note that only finitely many semialgebraic families
are involved in the above decompositions. Thus
the number of graphs is uniformly bounded.

\medskip
\noindent{\bf Step 4.}
For each fixed $\xi$, let $A$ run over the pieces
of $S$ which we have put aside in Steps~1--3,
and let $B$ run over the remaining graphs.
We choose a point $z_*\in S$ and put
$$
 E=\{z_*\}\cup\bigcup_A\overline A
 \cup\bigcup_B(\overline B\setminus B).
$$
Here we add the point $z_*$ to make sure that
$E$ is nonempty. We may regard $z_*$ as one
more parameter of the family.

Note that all the closures here are taken for
fixed $\xi$. For example, if $\mathcal A$ is
the semialgebraic family corresponding to $A$,
then
$$
 z\in\overline{A_\xi}
 \quad\Longleftrightarrow\quad
 (\forall r>0)(\exists x)
 \big((\xi,x)\in\mathcal A,\ |x-z|^2<r^2\big).
$$
Thus the closures also form semialgebraic families.

We next show that $E$ is closed. For each graph
$B$ over $U$, we have
$$
 \overline B\setminus B
 =\overline B\cap(U^c\times V^\perp).
$$
Indeed, by continuity of $\psi$, if a point in
$\overline B$ projects to a point in $U$, then
it belongs to $B$. Since $U$ is open, it follows
that $\overline B\setminus B$ is closed.
Moreover, since $S$ is closed, we have
$E\subseteq S$. By the dimension estimates
recalled above,
$$
 \dim\overline A=\dim A\le d-1,\qquad
 \dim(\overline B\setminus B)<\dim B=d.
$$
Thus $\dim E\le d-1$. By construction, the
remaining graphs cover $S\setminus E$.
Of course, if $\dim S<d$, we put aside all
the cells in Step~1, in which case $E=S$.

\medskip
\noindent{\bf Step 5.}
We now prove the estimates in
\eqref{eq:scalegraph}. Fix one of the graphs
and let $z=(u,\psi(u))$. Suppose first that
$\rho=\dist(u,U^c)<\infty$. We choose
$u'\in U^c$ such that $|u-u'|=\rho$.
For $0\le s<1$, let
$$
 u_s=u+s(u'-u).
$$
Since $B(u,\rho)\subseteq U$, we have
$u_s\in U$. By the slope estimate, for
$0\le s,t<1$,
$$
 |\psi(u_s)-\psi(u_t)|\le\epsilon\rho|s-t|.
$$
It follows that $\psi(u_s)$ converges to some
$v'$ as $s\to1$. Since $u'\in U^c$, we have
$$
 (u',v')\in\overline B\setminus B\subseteq E.
$$
Moreover, $|\psi(u)-v'|\le\epsilon\rho$. Hence
$$
 e(z)\le|z-(u',v')|
 \le\sqrt{1+\epsilon^2}\rho\le2\rho.
$$
If $\rho=\infty$, the estimate is trivial.

\medskip
\noindent{\bf Step 6.}
It remains to estimate the higher derivatives.
We will show by induction on $j$ that for
$u\in U$ and any finite $R$ with
$0<R\le\dist(u,U^c)$,
$$
 |\partial^\beta\psi_l(u)|
 \le C_{n,j}\epsilon R^{1-j},
 \qquad |\beta|=j.
$$
The case $j=1$ follows from the slope estimate.
Suppose that the assertion holds for $j-1$,
where $2\le j\le n+1$. Given $\beta$ with
$|\beta|=j$, we choose $i$ such that
$\beta_i\ge1$ and put
$$
 F=\partial^{\beta-e_i}\psi_l.
$$
By Step~3, both $\partial_iF$ and
$\partial_i^2F$ have constant sign on
$$
 \{u+se_i:-R/2\le s\le R/2\},
$$
since their orders are $j$ and $j+1$,
respectively. Thus $|\partial_iF|$ is
monotone along this segment.

We choose $u'$ to be one of the two endpoints
of the segment such that
$$
 |\partial_iF(v)|\ge|\partial_iF(u)|,
 \qquad v\in[u,u'].
$$
Note that $\dist(u',U^c)\ge R/2$. By the
fundamental theorem of calculus and the
induction hypothesis, we have
\begin{align*}
 \frac R2|\partial_iF(u)|
 \le\int_{[u,u']}|\partial_iF(v)|\,ds(v)
 =|F(u')-F(u)|
 \le2C_{n,j-1}\epsilon(R/2)^{2-j}.
\end{align*}
Dividing both sides by $R/2$, we obtain the
desired estimate for $\partial^\beta\psi_l(u)$.

Taking $R=\rho$ and summing over the components,
we obtain the last estimate in
\eqref{eq:scalegraph}. If $\rho=\infty$, we
let $R\to\infty$ in the above estimate and
conclude that all the derivatives of order at
least two vanish.
\end{proof}

\medskip
\noindent{\bf Extension of a graph on a ball.}
In order to apply \eqref{eq:graphnorm}, we need
to extend each of the local graphs to a graph
defined on the whole of $\R^d$.

Let $L>0$ and $u_0\in U$ be such that
$\dist(u_0,U^c)\ge8L$. We take a cutoff
function $\eta$ which is identically one on
$[0,1]$, identically zero on $[4,\infty)$,
and for $1<s<4$ is given by
$$
 \eta(s)=
 \frac{\displaystyle\int_s^4
 (v-1)^{n+2}(4-v)^{n+2}\,dv}
 {\displaystyle\int_1^4
 (v-1)^{n+2}(4-v)^{n+2}\,dv}.
$$
Note that $\eta$ is a polynomial on $(1,4)$
and all its derivatives of orders $1,\ldots,n+2$
vanish at the two endpoints. Thus $\eta$ is
semialgebraic and of class $C^{n+2}$.

Let
$$
 \eta_L(u)=\eta(|u-u_0|^2/L^2)
$$
and define
$$
 \varphi(u)=
 \begin{cases}
  \psi(u_0)+\eta_L(u)(\psi(u)-\psi(u_0)),
      &|u-u_0|<2L,\\
  \psi(u_0),&|u-u_0|\ge2L.
 \end{cases}
$$
Then $\varphi$ is a $C^{n+1}$ function on
$\R^d$ and $\varphi=\psi$ on $B(u_0,L)$.

For $|u-u_0|\le2L$, we have
$$
 \dist(u,U^c)\ge6L.
$$
Moreover, by the slope estimate,
$$
 |\psi(u)-\psi(u_0)|
 \le\epsilon|u-u_0|\le2\epsilon L.
$$
Combining these estimates with
\eqref{eq:scalegraph}, we obtain
$$
 |D^k(\psi-\psi(u_0))(u)|
 \le C_{n,k}\epsilon L^{1-k},
 \qquad 0\le k\le n+1.
$$
Since $\eta_L(u_0+Lh)=\eta(|h|^2)$, we have
$$
 \|D^i\eta_L\|_\infty\le C_{n,i}L^{-i}.
$$
Thus, by the product rule, for $1\le j\le n+1$,
\begin{align*}
 \|D^j\varphi\|_\infty
 &\le C_{n,j}\sum_{i=0}^j
 L^{-i}\epsilon L^{1-j+i}
 \le C'_{n,j}\epsilon L^{1-j}.
\end{align*}
We now take $\epsilon$ in Lemma~\ref{charts}
sufficiently small so that
$C'_{n,1}\epsilon\le\epsilon_n$, where
$\epsilon_n$ is as in \eqref{eq:graph}.
Note that this choice of $\epsilon$ depends
only on $n$.

Finally, we need to check that the extended
graphs also belong to finitely many semialgebraic
families. Since the condition
$\dist(u_0,U^c)\ge8L$ is equivalent to
$B(u_0,8L)\subseteq U$, the set of parameters
$(\xi,u_0,L)$ satisfying this condition is
semialgebraic. By the definition of $\varphi$,
it follows that the extensions of the graphs
in each family in Lemma~\ref{charts} form a
semialgebraic family. Thus the constant in
\eqref{eq:graphnorm} can be taken uniformly
over all these extensions and all
$0<a<b\le L$.

\subsection{The sum of the local estimates}

Recall that $E\subseteq S$, so that
$\delta(x)\le e(x)$. By the induction hypothesis
for $E$, we have
$$
 \|T_{\sigma,e}^\tau f\|_{2,w}
 \le C(\mathcal T+\mathcal A_2)\|f\|_{2,\sigma}.
$$
Thus it remains to estimate the operator with
kernel
\begin{equation}\label{eq:res}
 (m_\delta(x,y)-m_e(x,y))K_\tau(x-y).
\end{equation}
Let $r=|x-y|$. Note that if $e(x)=0$, then
$\delta(x)=0$ and both $m_\delta(x,y)$ and
$m_e(x,y)$ are one for $r>0$. If $e(x)>0$,
the difference can be nonzero only if
$$
 \theta\delta(x)\le r\le2\theta e(x).
$$
We first consider those $x$ for which
$\delta(x)\ge2^{-14}e(x)>0$. In this case
the absolute value of the kernel in
\eqref{eq:res} is bounded by
$$
 r^{-n}\one_{\{0<2^{-14}\theta e(x)
                    \le r\le2\theta e(x)\}}.
$$
Since $\theta\le2^{-14}$, by
\eqref{eq:variable} the norm of this part
is bounded by $C_\theta\mathcal A_2$.

In what follows we only need to consider
those $x$ for which
$$
 e(x)>0,\qquad \delta(x)<2^{-14}e(x).
$$

\medskip
\noindent{\bf Step 1.}
Let $z=z(x)$ be a nearest point of $S$ to $x$.
Since $|x-z|=\delta(x)<e(x)$, we have
$z\notin E$. We first explain how to choose
$z(x)$ measurably.

For each $x$, the set
$$
 \{z\in S:|x-z|^2\le|x-z'|^2
                  \text{ for every }z'\in S\}
$$
is nonempty and compact. Among all the points
in this set, we first take those with the
smallest first coordinate, then among these
points we take those with the smallest second
coordinate, and so on. After $n$ steps there
is exactly one point left, which we take to
be $z(x)$. Note that each of these conditions
can be expressed using real quantifiers.
Thus the graph of $x\mapsto z(x)$ is
semialgebraic. By the Tarski--Seidenberg theorem,
the inverse image of each open ball under
this map is semialgebraic, and hence the map
is Borel measurable.

Since $z\in S\setminus E$, there is at least
one graph in Lemma~\ref{charts} containing
$z$. We take the first such graph.

For each graph and each dyadic number $R>0$,
we choose a maximal $R/1024$-separated set
of points $z_i$ on the graph satisfying
$$
 R\le e(z_i)<2R.
$$
Since the balls $B(z_i,R/2048)$ are disjoint,
there are at most countably many such points.
By maximality, the balls $B(z_i,R/512)$ cover
the part of the graph where $R\le e<2R$.

For each graph and each $R$, we fix an
enumeration of the points $z_i$. Given $x$,
we choose the dyadic number $R$ such that
$R\le e(z(x))<2R$, and take the first point
$z_i$ on the chosen graph at this scale for
which
$$
 |z(x)-z_i|<R/512.
$$
In this way we obtain a collection of disjoint
sets $X_i$, where the index $i$ specifies the
graph, the scale $R$ and the point $z_i$.
Since the graphs and the map $x\mapsto z(x)$
are Borel measurable, the sets $X_i$ are
Borel sets.

For each $i$, we put
$$
 R_i=R,\qquad L_i=R_i/32.
$$
Writing $z_i=(u_i,\psi(u_i))$ in the coordinates
of the corresponding graph, by
\eqref{eq:scalegraph} we have
$$
 \dist(u_i,U^c)\ge e(z_i)/2
 \ge R_i/2\ge8L_i.
$$
Thus we can extend the graph as explained
above, with $u_0=u_i$ and $L=L_i$.
We denote the extended function by $\varphi_i$
and let
$$
 t_i(x)=|v_x-\varphi_i(u_x)|.
$$

We next compare $t_i(x)$ with $\delta(x)$
for $x\in X_i$. Since
$$
 |e(x)-e(z)|\le|x-z|=\delta(x)<2^{-14}e(x)
$$
and $R_i\le e(z)<2R_i$, we have
$$
 \frac{R_i}{1+2^{-14}}\le e(x)
 <\frac{2R_i}{1-2^{-14}}.
$$
Moreover,
\begin{align*}
 |x-z_i|
 \le|x-z|+|z-z_i|
 <2^{-14}e(x)+R_i/512
 <(3\cdot2^{-14}+1/512)R_i<R_i/256.
\end{align*}
In particular, both $u_x$ and $u_z$ belong
to $B(u_i,L_i)$. Since $\varphi_i=\psi$
on this ball, we have
$$
 (u_x,\varphi_i(u_x))\in S,\qquad
 (u_z,\varphi_i(u_z))=z.
$$
The first relation gives $\delta(x)\le t_i(x)$.
On the other hand, since $t_i(z)=0$ and $t_i$
is $2$-Lipschitz, we have
$$
 t_i(x)\le t_i(z)+2|x-z|=2\delta(x).
$$
Thus
\begin{equation}\label{eq:heightcompare}
 \delta(x)\le t_i(x)\le2\delta(x),
 \qquad x\in X_i.
\end{equation}
Note that this estimate does not depend on
which nearest point $z$ we choose.

\medskip
\noindent{\bf Step 2.}
In order to apply \eqref{eq:graphnorm} on
each $X_i$, we need to choose an upper
bound for the
truncation radius comparable to $R_i$.
Let
$$
 b_i=\min(b,16\theta R_i),\qquad \tau_i=(a,b_i).
$$
If $b_i\le a$, we take the corresponding
kernel and operator to be zero.

Recall that for $x\in X_i$, if
$m_\delta(x,y)\ne m_e(x,y)$, then
$$
 r\le2\theta e(x)\le6\theta R_i.
$$
If $b_i<b$, then
$$
 \frac br\ge\frac{b_i}r\ge\frac{16}{6}>2.
$$
Thus both upper cutoffs are one on the
region where $m_\delta-m_e\ne0$. If in
addition $b_i\le a$, then $r<a$ and the
lower cutoff is zero. Hence in
\eqref{eq:res} we may replace $b$ by $b_i$.

For $x\in X_i$, we write
\begin{equation}\label{eq:patchsum}
 \begin{split}
 (m_\delta-m_e)K_\tau
 &=m_{t_i}K_{\tau_i}
 +(m_\delta-m_{t_i})K_{\tau_i}
 -m_eK_{\tau_i}.
 \end{split}
\end{equation}
We first estimate the last two terms on
the right hand side.

By \eqref{eq:heightcompare}, if $\delta(x)=0$,
then $t_i(x)=0$ and the second term is zero.
Otherwise, this term can be nonzero only if
$$
 \theta\delta(x)\le r\le4\theta\delta(x).
$$
For the third term, note that its support
is contained in the region
$$
 \theta e(x)\le r\le16\theta R_i
 \le32\theta e(x).
$$
Since the sets $X_i$ are disjoint, summing
over $i$, the absolute values of the two
kernels are bounded, respectively, by
$$
 r^{-n}\one_{\{0<\theta\delta(x)
                    \le r\le4\theta\delta(x)\}}
$$
and
$$
 r^{-n}\one_{\{0<\theta e(x)
                    \le r\le32\theta e(x)\}}.
$$
Recall that both $\delta$ and $e$ are
$1$-Lipschitz. Since $32\theta\le1/8$,
by \eqref{eq:variable} the norms of the
corresponding operators are bounded by
$C_\theta\mathcal A_2$.

\medskip
\noindent{\bf Step 3.}
We now consider the first term on the
right hand side of \eqref{eq:patchsum}.
Note that
$$
 b_i\le16\theta R_i\le L_i.
$$
Thus we may apply \eqref{eq:graphnorm}
to the extended graph corresponding to $X_i$.

For $x\in X_i$, since $|x-z_i|<R_i/256$,
the integral defining
$T_{\sigma,t_i}^{\tau_i}f(x)$ is over
those $y$ for which
$$
 |y-z_i|\le|y-x|+|x-z_i|
 \le(16\theta+1/256)R_i<R_i/8.
$$
Let $Y_i=B(z_i,R_i/8)$. We will show
that the balls $Y_i$ have bounded overlap.

For $y\in Y_i$, since $e$ is $1$-Lipschitz
and $R_i\le e(z_i)<2R_i$, we have
$$
 \frac78R_i\le e(y)\le\frac{17}{8}R_i.
$$
In particular, $Y_i\cap E=\varnothing$.
Moreover, for each fixed $y\notin E$,
if $y\in Y_i$, then
$$
 \frac8{17}e(y)\le R_i\le\frac87e(y).
$$
Since the ratio of the two endpoints of
this interval is less than four, there
are at most two possible dyadic numbers
$R_i$.

For each fixed graph and each fixed $R$,
the points $z_i$ for which $y\in Y_i$
belong to $B(y,R/8)$. Recall that these
points are $R/1024$-separated. Thus the
balls $B(z_i,R/2048)$ are disjoint and
are contained in $B(y,R/4)$. Comparing
the volumes of the balls, we see that
there are at most $C_n$ such points.
Since there are at most $N$ graphs,
we conclude that
$$
 \sum_i\one_{Y_i}(y)\le C_nN.
$$
Note that we do not need any separation
condition between the graphs.

Since the sets $X_i$ are disjoint, by
\eqref{eq:graphnorm} and the above overlap
estimate, we have
\begin{align*}
 \left\|\sum_i\one_{X_i}
 T_{\sigma,t_i}^{\tau_i}(f\one_{Y_i})
 \right\|_{2,w}^2
 &=\sum_i\|\one_{X_i}
 T_{\sigma,t_i}^{\tau_i}(f\one_{Y_i})
 \|_{2,w}^2\\
 &\le C(\mathcal T+\mathcal A_2)^2
 \sum_i\|f\one_{Y_i}\|_{2,\sigma}^2\\
 &=C(\mathcal T+\mathcal A_2)^2
 \int|f(y)|^2\sum_i\one_{Y_i}(y)\,d\sigma(y)\\
 &\le C(\mathcal T+\mathcal A_2)^2
 \|f\|_{2,\sigma}^2.
\end{align*}
Here we first take the sum over finitely
many $i$ and then apply monotone convergence
to the sum of squares.

Combining this estimate with the estimates
in Step~2, the estimate for the part where
$\delta\ge2^{-14}e>0$, and the induction
hypothesis for $E$, we obtain
$$
 \|T_{\sigma,\delta}^\tau f\|_{2,w}
 \le C(\mathcal T+\mathcal A_2)\|f\|_{2,\sigma},
 \qquad 0<a<b<\infty.
$$
The constant is independent of $\xi,a$
and $b$. Interchanging $\sigma$ and $w$,
we obtain the other estimate in
\eqref{eq:ind}.

Recall that in the above proof we applied
the induction hypothesis only to the set
$B$ in Lemma~\ref{signed} and to the set
$E$ constructed in Lemma~\ref{charts},
both of which have dimension at most $d-1$.
This completes the proof of
Proposition~\ref{ind}.
\qed

\section{Proof of Theorem~\ref{thm:main}}
\label{conclusion}

\medskip
\noindent{\bf Sufficiency.}
Suppose that $\mathcal T<\infty$. By
Lemma~\ref{tails}, we have
$$
 \mathcal A_2\le C_{n,\chi}\mathcal T.
$$
By Theorem~\ref{abstract}, with the full
polynomial space on each cube, it suffices
to prove the two polynomial testing
estimates in \eqref{eq:polytest}.

Let $Q$ be a cube with the original axes
and let $p\in\Pn$ be a nonzero polynomial.
Denote by $\mathcal F(Q)$ the collection
of the hyperplanes containing the faces
of $Q$. We put
$$
 B=\bigcup_{F\in\mathcal F(Q)}F
 \cup\{p=0\}
 \cup\bigcup_{i:\,\partial_i p\not\equiv0}
 \{\partial_i p=0\}.
$$
We first consider the case $n=1$. In this
case $Q=[u,v]$ and $p(x)=\alpha x+\beta$.
Thus
$$
 B=
 \begin{cases}
  \{u,v\},&\alpha=0,\\
  \{u,v,-\beta/\alpha\},&\alpha\ne0.
 \end{cases}
$$
In particular, $\#B\le3$. Arguing as in
the proof of the case $d=0$ in
Section~\ref{induction}, we have
$$
 |T_{\sigma,\lambda_B}^\tau f(x)|
 \le(1+\theta^{-1})\sum_{z\in B}
 \int_{\R}L_z(x,y)|f(y)|\,d\sigma(y).
$$
By Lemma~\ref{rad}, it follows that
$$
 \|T_{\sigma,\lambda_B}^\tau f\|_{2,w}
 \le C\mathcal A_2\|f\|_{2,\sigma}.
$$
Similarly, we have the corresponding
estimate with $\sigma$ and $w$ interchanged.

For $n\ge2$, note that all the polynomials
defining $B$ are nonzero. Thus their zero
sets have dimension at most $n-1$.
Since $B$ contains the face hyperplanes
of $Q$, we have $\dim B=n-1$.

Moreover, the sets $B$ form a semialgebraic
family, where the parameters are the center
and side length of $Q$ and the
$\binom{2n}{n}$ coefficients of $p$.
Thus by Proposition~\ref{ind}, we obtain
the two estimates in \eqref{eq:ind}
uniformly over all these parameters.

We explain here why the constant depends
only on $n$ and $\chi$. Recall that in
Lemma~\ref{charts}, starting with a fixed
semialgebraic family, we obtain finitely
many families of graphs and a family of
exceptional sets $E$. For each of these
families of graphs, the sets $B$ appearing
in Lemma~\ref{signed} also form a
semialgebraic family. Since the dimensions
of both $B$ and $E$ decrease at each step
of the induction, only finitely many
semialgebraic families arise in the whole
argument. These families depend only on
$n$. Recall also that $\epsilon$ in
Section~\ref{patch} and $\theta$ in
Section~\ref{induction} were chosen
depending only on $n$.

We now apply Lemma~\ref{signed} with $d=n$,
$\Phi(u)=u$ and $t=0$. Since $m_t=1$
off the diagonal, by the estimates for
$B$ obtained above, for every $0<a<b<\infty$
we have
\begin{align*}
 \|T_\sigma^\tau(p\one_Q)\|_{2,w}
 &\le C_{n,\chi}(\mathcal T+\mathcal A_2)
 \|p\one_Q\|_{2,\sigma},\\
 \|T_w^\tau(p\one_Q)\|_{2,\sigma}
 &\le C_{n,\chi}(\mathcal T+\mathcal A_2)
 \|p\one_Q\|_{2,w}.
\end{align*}
Note that the positive operator estimates
in Section~\ref{pos} were needed only
for graphs of dimension $1\le d<n$.

As explained after Theorem~\ref{abstract},
when $d=n$ and $t=0$, the derivative
estimates for $K_\tau$ together with
Taylor's formula give \eqref{eq:third}.
Moreover, by the oddness of the kernel,
the adjoint of $T_{\sigma,i}^\tau$ is
$-T_{w,i}^\tau$. Thus the two polynomial
testing estimates above give
$$
 B_{T_{\sigma,i}^\tau}
 +B_{(T_{\sigma,i}^\tau)^*}
 \le C_{n,\chi}(\mathcal T+\mathcal A_2).
$$
Applying Theorem~\ref{abstract} to each
component of $T_\sigma^\tau$, we obtain
\begin{align*}
 \|T_\sigma^\tau f\|_{2,w}^2
 &=\sum_{i=1}^n
 \|T_{\sigma,i}^\tau f\|_{2,w}^2
 \le C_{n,\chi}(\mathcal T+\mathcal A_2)^2
 \|f\|_{2,\sigma}^2.
\end{align*}
Taking the supremum over all $0<a<b<\infty$,
and using Lemma~\ref{tails}, we conclude
that
$$
 \mathfrak N
 \le C_{n,\chi}(\mathcal T+\mathcal A_2)
 \le C'_{n,\chi}\mathcal T.
$$

\medskip
\noindent{\bf Necessity.}
Suppose that $\mathfrak N<\infty$. Then
for each cube $Q$ and each $\tau$, we have
$$
 \|\one_QT_\sigma^\tau\one_Q\|_{2,w}
 \le\mathfrak N\sqrt{\sigma(Q)}.
$$
For the dual testing estimate, by the
oddness of $K_\tau$ and Fubini's theorem,
we have
$$
 \int(T_\sigma^\tau f)\cdot e_i\,g\,dw
 =-\int f(T_w^\tau g)_i\,d\sigma
$$
for bounded functions $f,g$ of compact
support and each coordinate vector $e_i$.
Note that we may apply Fubini's theorem
here since $|K_\tau|\le a^{-n}$ and both
measures are locally finite. By density,
we obtain
$$
 (T_\sigma^\tau)^*(e_i g)=-(T_w^\tau g)_i.
$$
Taking $g=\one_Q$ and summing over
$i=1,\ldots,n$, we have
\begin{align*}
 \|\one_QT_w^\tau\one_Q\|_{2,\sigma}^2
 &=\sum_{i=1}^n
 \|\one_Q(T_\sigma^\tau)^*(e_i\one_Q)
 \|_{2,\sigma}^2
 \le n\mathfrak N^2w(Q).
\end{align*}
Thus $\mathcal T\le(1+\sqrt n)\mathfrak N$.
Together with Lemma~\ref{tails}, this proves
\eqref{eq:main}.
\qed

\begin{remark}
 We next explain why the result also holds
 for sharp truncations. Let $\mathfrak N_{\rm sh}$
 and $\mathcal T_{\rm sh}$ be the corresponding
 constants with the cutoff $\one_{\{a<r<b\}}$.

 Note that
 $$
  \chi(r/a)\chi(b/r)
  =\int_1^2\int_1^2
  \one_{\{as<r<b/t\}}\chi'(s)\chi'(t)\,ds\,dt.
 $$
 Here the integrand vanishes when $as\ge b/t$.
 Since $\chi'\ge0$ and $\int_1^2\chi'=1$,
 by Minkowski's inequality we have
 $$
  \mathcal T\le\mathcal T_{\rm sh},\qquad
  \mathfrak N\le\mathfrak N_{\rm sh}.
 $$
 For the second estimate, we first consider
 bounded functions of compact support and
 then use density.

 For the other direction, note that the
 two kernels agree except possibly on
 the region
 $$
  r\in[a,2a]\cup[b/2,b],
 $$
 and on this region the absolute value
 of their difference is bounded by $r^{-n}$.
 For $s=a$ or $s=b/2$, we use the two
 annuli $[s,2s)$ and $[2s,4s)$ to cover
 $[s,2s]$. Here we use two annuli since
 the measures may give positive mass to
 the sphere of radius $2s$. Applying
 \eqref{eq:ann} in both directions, we
 obtain
 $$
  \mathcal T_{\rm sh}\le\mathcal T+C_n\mathcal A_2,
  \qquad
  \mathfrak N_{\rm sh}\le\mathfrak N+C_n\mathcal A_2.
 $$
 It follows from Lemma~\ref{tails} and
 \eqref{eq:main} that
 $$
  \mathfrak N_{\rm sh}\sim\mathcal T_{\rm sh}
  \sim\mathcal T\sim\mathfrak N.
 $$
\end{remark}

\section{Further discussion}\label{sec:further}

\subsection{Fractional Riesz transforms}
\label{sec:fractional}

The arguments in this paper also apply to
fractional Riesz transforms. Let $0<\alpha<n$
and put $s=n-\alpha$. We define
$\mathfrak N_\alpha$ and $\mathcal T_\alpha$
as in Section~1, with $K$ replaced by
$$
 K^\alpha(z)=\frac{z}{|z|^{s+1}},
$$
and define $\mathcal A_{2,\alpha}$ by replacing
the exponent $2n$ by $2s$ in the two tails.
For arbitrary positive Radon measures $\sigma$
and $w$, which may have common atoms, we have
$$
 \mathfrak N_\alpha\sim\mathcal T_\alpha
 \sim\mathcal T_\alpha+\mathcal A_{2,\alpha}.
$$
The same result holds for sharp truncations.
The constants depend only on $n,\alpha$
and $\chi$.

Most of the arguments are the same as in
the case $\alpha=0$. Below we explain the
parts of the proof which need to be modified.

\medskip
\noindent{\bf The two tails.}
Let $Q$ be a cube with $\sigma(Q)>0$ and
put $l=\ell(Q)$. We write
$$
 F=\iint_{Q\times Q}|x-y|^2\,dw(x)\,d\sigma(y).
$$
Arguing as in Step~1 of Lemma~\ref{tails},
but keeping the second moment, we obtain
\begin{align*}
 (\sqrt n\,l)^{-s-1}F
 &\le\iint_{Q\times Q\cap\{x\ne y\}}
 |x-y|^{1-s}\,dw(x)\,d\sigma(y)
 \le\mathcal T_\alpha\sqrt F.
\end{align*}
Let $c$ be the barycenter of $\sigma|_Q$.
As in the proof of Lemma~\ref{tails}, we
use the identity $\int_Q(y-c)\,d\sigma(y)=0$.
We now
choose a subcube $Q'$ of $Q$ of side
length $l/2$ containing $Q\cap B(c,l/4)$.
By the variance identity and the above
estimate for $F$, we have
$$
 M(Q)-M(Q')\le16F/l^2
 \lesssim\mathcal T_\alpha^2l^{2s}.
$$
Iterating this estimate, since two distinct
points cannot belong to all the cubes in
the resulting sequence, we obtain
$$
 M(Q)\lesssim\mathcal T_\alpha^2l^{2s}.
$$
The proof of Step~2 of Lemma~\ref{tails}
then gives the two tail estimates with
exponent $2s$. The median argument in
that lemma can be applied in the same way.

\medskip
\noindent{\bf Polynomial testing.}
We still use polynomials of degree at most
$n$. In this case the remainder in Taylor's
formula is bounded by
$$
 C\frac{\ell(J)^{n+1}}{R^{s+n+1}}.
$$
Taking $\gamma=1/(s+n+1)$ in \eqref{eq:good},
we obtain the factor
$$
 \frac{\ell(Q)^n}{\ell(P)^{n+s}}
$$
in \eqref{eq:critical}. Thus in this case
we put
$$
 m_P=\sum_{P\subseteq I\subseteq O}
 \left(\frac{\ell(P)}{\ell(I)}\right)^{n+s}
 \sigma(I).
$$
Note that $n+s>2s$. Hence, by the two
tail estimates and the estimate for $M(P)$,
we have
$$
 m_Pw^\circ(P)
 \lesssim\mathcal T_\alpha^2\ell(P)^{2s}.
$$
It follows that the factor appearing in
both \eqref{eq:out} and \eqref{eq:in}
is still $2^{-2nk}$.

On the other hand, in this case we have
$$
 \sum_{C\in\ch(P)}m_C=\sigma(P)+2^{-s}m_P.
$$
Thus we call $P$ regular if
$$
 \rho_P=\frac{\sigma(P)}{m_P}
 \ge\frac{1-2^{-s}}2.
$$
If $P$ is not regular, then by
Cauchy--Schwarz,
\begin{align*}
 \sum_{C\in\ch(P)}\nu(C)
 =\sum_{C\in\ch(P)}\frac{\sigma(C)^2}{m_C}
 \ge\frac{\sigma(P)^2}
 {\sigma(P)+2^{-s}m_P}
 \ge\frac{2}{1+2^{-s}}\nu(P),
\end{align*}
where $\nu(P)=\rho_P\sigma(P)$.
Since $2/(1+2^{-s})>1$, we obtain
\eqref{eq:bad} with a constant depending
on $s$.

\medskip
\noindent{\bf The graph estimates.}
There is one more difficulty in the case
of fractional Riesz transforms. Recall
that in the estimates for the normal
component of the kernel, we now have
$r^{s+1}$ in the denominator instead of
$r^{n+1}$. Thus the sums over the
descendants of a cube in the proofs of
\eqref{eq:sourceheight} and
\eqref{eq:dyadicfor} may not converge
when $s\le d$ and $s+1\le n$,
respectively. We use the following
argument to estimate these two sums.

For each fixed $k$, we consider a finite
tree of columns $U_I=C_I$ or cubes $U_I=I$,
and let $F_I\subseteq U_I$ be pairwise
disjoint sets. Let $\pi$ be the restriction
of $w\times\mu$ to the complement of the
diagonal. For each $I$, we put
$$
 F_I^+=\bigcup_{J\subseteq I}F_J,\qquad
 p_I=\pi(U_I\times F_I),\qquad
 D_I=\pi(U_I\times F_I^+).
$$
For two distinct children $C,C'$ of $I$,
since $U_C$ and $U_{C'}$ are disjoint,
the rectangles $U_C\times F_{C'}^+$ and
$U_{C'}\times F_C^+$ do not meet the
diagonal. The sum of their $\pi$-measures
is
\begin{align*}
 w(U_C)\mu(F_{C'}^+)
 +w(U_{C'})\mu(F_C^+)
 \ge2\sqrt{w(U_C)\mu(F_C^+)
                  w(U_{C'})\mu(F_{C'}^+)}
 \ge2\sqrt{D_CD_{C'}}.
\end{align*}
Consequently,
\begin{align*}
 D_I
 &\ge p_I+\sum_{C\in\ch(I)}D_C
 +2\sum_{\substack{C,C'\in\ch(I)\\C<C'}}
 \sqrt{D_CD_{C'}}
 =p_I+\left(\sum_{C\in\ch(I)}\sqrt{D_C}\right)^2,
\end{align*}
where in the second sum each unordered
pair of distinct children occurs once.
In particular,
\begin{align*}
 p_I
 &\le D_I-\left(\sum_C\sqrt{D_C}\right)^2
 \le2\sqrt{D_I}
 \left(\sqrt{D_I}-\sum_C\sqrt{D_C}\right).
\end{align*}
Thus
$$
 \frac{p_I}{\sqrt{D_I}}
 \le2\left(\sqrt{D_I}-\sum_C\sqrt{D_C}\right).
$$
Here and below we take $0/0=0$.
Summing this estimate over the descendants
of $I$, we obtain
$$
 \sum_{J\subseteq I}\frac{p_J}{\sqrt{D_J}}
 \le2\sqrt{D_I}.
$$

Now let $b_I\ge0$ and put
$$
 B=\sup_I b_I\sqrt{D_I}.
$$
Expanding the square and using the fact
that any two intersecting cubes (or
columns) are nested, we have
\begin{align*}
 \left\|\sum_Ib_I\one_{U_I}(x)
 \mu(F_I\setminus\{x\})\right\|_{2,w}^2
 &\le2\sum_Ib_I\mu(F_I)
 \sum_{J\subseteq I}b_Jp_J\\
 &\le2B\sum_Ib_I\mu(F_I)
 \sum_{J\subseteq I}\frac{p_J}{\sqrt{D_J}}\\
 &\le4B\sum_Ib_I\mu(F_I)\sqrt{D_I}\\
 &\le4B^2\sum_I\mu(F_I).
\end{align*}

In the proof of \eqref{eq:sourceheight},
we apply the above estimate with
$$
 F_I=F_{I,k},\qquad \mu=\sigma,\qquad
 b_I=2^{-k}\ell(I)^{-s}.
$$
By the estimate for $M$, we have
$$
 B\lesssim2^{-k}\mathcal T_\alpha.
$$
For the sum in the proof of
\eqref{eq:dyadicfor}, we take
$$
 F_I=E_{I,k},\qquad d\mu=t^2\,d\sigma,
 \qquad b_I=\ell(I)^{-s-1}.
$$
Note that for $y\in F_I^+$, we have
$t_y\lesssim2^{-k}\ell(I)$. Thus in
this case we also have
$$
 B\lesssim2^{-k}\mathcal T_\alpha.
$$
Summing the resulting estimates over $k$
and applying monotone convergence, we
obtain the desired estimates in both
cases. The remaining arguments in the
induction on dimension are the same
as before.

\subsection{Applications and related questions}
\label{sec:applications}

\subsubsection*{Gradients of potentials.}

Let $n\ge2$ and let $E$ be the fundamental
solution of $-\Delta$ on $\R^n$. Since
$$
 \nabla E(z)=c_n\frac{z}{|z|^n},
$$
applying the result in the previous
subsection with $\alpha=1$, we see that
$$
 \sup_\tau\|(\nabla E)_\tau*(f\sigma)\|_{2,w}
 \le C\|f\|_{2,\sigma}
$$
holds if and only if $\mathcal T_1<\infty$.
Moreover, for the truncations considered
in Section~1, the best constant $C$ is
comparable to $\mathcal T_1$.

For example, if both measures are surface
measure on a hyperplane, the tangential
components of $\nabla E$ give the Riesz
transforms on the hyperplane. Note that
in this case the integral of $|z|^{1-n}$
over the unit ball in the hyperplane is
infinite. Thus one cannot obtain the
above estimate by simply estimating the
absolute value of the kernel.

It would be interesting to understand
whether the testing conditions for
fractional Riesz transforms can be
replaced by conditions involving positive
operators. More precisely, let $0<s<n$
be nonintegral and suppose that neither
$\sigma$ nor $w$ has atoms. Can the two
testing conditions for the kernel
$z/|z|^{s+1}$ be replaced by the two
tail conditions together with suitable
estimates for positive Wolff potentials?
For related results in the one-weight
case, we refer the reader to \cite{MPV}
when $0<s<1$ and to \cite{JNRT} when
$n-1<s<n$.

\subsubsection*{Two-phase harmonic measure.}

Let $\omega^+$ and $\omega^-$ be the
harmonic measures of two disjoint domains
in $\R^n$, respectively, with fixed
interior poles. Suppose that
$$
 \omega^+(B(x,r))\omega^-(B(x,r))
 \le Cr^{2(n-1)}.
$$
For the connection between this condition
and the Alt--Caffarelli--Friedman formula,
see \cite[Section~3]{AMTV}.

In order to prove the uniform boundedness
of the truncated operators from
$L^2(\omega^+)$ to $L^2(\omega^-)$,
it suffices to show that
$$
 \sup_\tau\int_{Q/2}
 \left|K_\tau^1*(\one_Q\omega^+)\right|^2
 \,d\omega^-
 \le C'\omega^+(Q)
$$
for every cube $Q$, and to prove the
corresponding estimate with $\omega^+$
and $\omega^-$ interchanged.

To see this, note that in Step~2 of
Lemma~\ref{tails}, the sets $E_{k,J}$
over which we integrate satisfy
$$
 E_{k,J}\subseteq B/2,\qquad
 E_{k,J}\subseteq J\subseteq(3J)/2.
$$
Moreover, in Step~4 of Lemma~\ref{signed},
we only integrate over $E_A\subseteq A/16$.
Thus in these parts of the proof we only
need the testing estimates on the smaller
cubes.

A related question is whether the same
result holds for elliptic measures, with
the kernel replaced by the gradient of
the fundamental solution of an elliptic
operator, say with H\"older continuous
coefficients. For related results in
the one-weight case, see \cite{MMPT}.

\bigskip
\bigskip
 
\noindent\textbf{Acknowledgements:}\par\nopagebreak[4]
\noindent Ji Li is supported by the Australian Research Council through grant
DP260100485.  Chun-Yen Shen is supported in part by the National Science
and Technology Council of Taiwan through grant 111-2115-M-002-010-MY5. 
Brett D. Wick is partially supported by the
National Science Foundation under grant DMS-2349868 and by the Australian
Research Council under grant DP260201083. 
Li and Wick would like to thank National
Taiwan University for its hospitality and support during
their visits to Taipei, and Shen
and Wick would also like to thank Macquarie
University for its hospitality and support during their
visits to Sydney during 2024--2026.

The authors acknowledge the use of ChatGPT (OpenAI, GPT-5.6 Pro, GPT-6 Pro) during the preparation
of this manuscript, primarily for discussing intermediate arguments, checking calculations, and
improving the exposition. All mathematical statements, proofs, and conclusions were independently
verified by the authors, who take full responsibility for the content of the paper.

\end{document}